\documentclass[reqno]{amsart}
\usepackage{setspace}
\usepackage{amsmath,amsthm,amssymb} 
\usepackage{color}
\usepackage{comment}
\usepackage[margin=1in]{geometry}
\usepackage{graphicx}
\usepackage{float}
\usepackage{mathrsfs}
\usepackage{yfonts}
\usepackage{enumitem}
\usepackage{lscape}
\usepackage{subfigure}
\usepackage{bm}
\usepackage{tikz}
\usetikzlibrary{arrows.meta,decorations.markings}
\usepackage[numbers,sort&compress]{natbib}

\numberwithin{figure}{section}
\numberwithin{equation}{section}
\newtheorem{rhp}{RH Problem}[section]
\newtheorem{thm}{Theorem}[section]
\newtheorem{cor}[thm]{Corollary}
\newtheorem{lem}{Lemma}[section]
\newtheorem{prop}{Proposition}[section]
\theoremstyle{remark}
\newtheorem{rmk}{\bf Remark}[section]
\newcommand{\RNum}[1]{\uppercase\expandafter{\romannumeral #1\relax}}

\usepackage{etoolbox}
\patchcmd{\section}{\scshape}{\Large\bfseries}{}{}

\patchcmd{\subsection}{\normalfont}{\normalfont\large}{}{}

\patchcmd{\subsubsection}{\itshape}{\normalsize\bfseries}{}{}

\begin{document}

\title{Painlev\'e IV and Laguerre Asymptotics for the Defocusing mKdV Equation in Transition Regions}

\author{Deng-Shan Wang}
\address{Deng-Shan Wang: Laboratory of Mathematics and Complex Systems
(Ministry of Education), School of Mathematical Sciences,
Beijing Normal University, Beijing 100875, China}
\email{dswang@bnu.edu.cn}

\author{Shuo Wang}
\address{Shuo Wang: Laboratory of Mathematics and Complex Systems
(Ministry of Education), School of Mathematical Sciences,
Beijing Normal University, Beijing 100875, China}
\email{shuoWang@mail.bnu.edu.cn}

\author{Ding Wen}
\address{Ding Wen: Institute for Research in Mathematics and Physics, UCLouvain, Chemin du Cyclotron 2, 1348 Louvain-La-Neuve, Belgium.}
\email{ding.wen@student.uclouvain.be}

\author{Shuai-Xia Xu}
\address{Shuai-Xia Xu: Institut Franco-Chinois de
l'Energie Nucl\'{e}aire, Sun Yat-sen University,
Guangzhou, 510275, China}
\email{xushx3@mail.sysu.edu.cn}


\date{\today}


\begin{abstract}
In this paper, we study the Cauchy problem for the
defocusing modified Korteweg--de Vries (mKdV) equation
with step initial data.
By applying the Deift--Zhou nonlinear steepest descent
method to the associated Riemann--Hilbert (RH) problem,
we derive uniform long-time asymptotic formulas for
the solution in two transition regions near the
edges of the dispersive shock wave.
In the first transition region, the leading oscillatory
correction to the left background is characterized by
a model RH problem associated with the fourth
Painlev\'e equation.
To this end, we derive the large-parameter asymptotics
of the corresponding Painlev\'e~IV solution.
In the second transition region, we construct local
parametrices using the Laguerre model to describe
the emergence of a train of asymptotic solitons
on the right background.
Finally, numerical simulations demonstrate good
agreement with the asymptotic results.
\end{abstract}
\maketitle

\setcounter{tocdepth}{1}

\tableofcontents

\section{Introduction}
We study the long-time asymptotics of the defocusing modified
Korteweg--de Vries (mKdV) equation
\begin{equation}
\label{eq:intro-mkdv}
    q_t - 6q^2 q_x + q_{xxx} = 0,
    \qquad x \in \mathbb{R}, \quad t > 0,
\end{equation}
with the step initial data
\begin{equation}
\label{eq:intro-step-data}
    q(x,0) =
    \begin{cases}
        q_l, & x < 0, \\
        q_r, & x > 0,
    \end{cases}
\end{equation}
where \(0 \leq q_l < q_r\) are the constant left and right background
states, respectively. We consider solutions satisfying
\begin{equation}
\label{eq:intro-integrability}
    \|q(\cdot,t)-q_l\|_{L^1((-\infty,0))}
    + \|q(\cdot,t)-q_r\|_{L^1((0,\infty))}
    < \infty,
    \qquad t \geq 0.
\end{equation}

The mKdV equation describes weakly nonlinear waves when
the coefficient of the quadratic nonlinearity vanishes.
For example, Kakutani and Yamasaki~\citep{Kakutani1978}
derived the mKdV equation for the slow mode of long waves
in a two-layer fluid at a critical ratio of the layer depths.
The defocusing mKdV equation also arises in
differential geometry.
In particular, it governs the evolution of the
curvature of spacelike curves under certain
arclength-preserving deformations in the
Minkowski plane~\citep{AlkanAnco2016,Park2019}.

For rapidly decaying initial data, Deift and Zhou~\citep{DZ1993}
developed the nonlinear steepest descent method for oscillatory
Riemann--Hilbert (RH) problems and applied it to the long-time
analysis of \eqref{eq:intro-mkdv}.

In the self-similar region \(x=O(t^{1/3})\),
Charlier and Lenells~\citep{CharlierLenells2020}
derived a full asymptotic expansion whose leading term
is expressed in terms of a solution of the second
Painlev\'e equation.
For initial data in weighted Sobolev spaces,
the long-time asymptotic behavior of the mKdV equation
was investigated by Chen and Liu~\citep{ChenLiu2022}.

For exact step initial data, the long-time
asymptotics are closely related to the
small-dispersion limit~\citep{Grava2016,Minakov2020}.
Indeed, setting
\[
    Q(x,t;\delta)
    :=q\left(\frac{x}{\delta},\frac{t}{\delta}\right),
    \qquad \delta>0,
\]
we obtain
\[
    Q_t-6Q^2Q_x+\delta^2Q_{xxx}=0,
\]
with the same step initial data
\eqref{eq:intro-step-data}.
Thus, the long-time asymptotics of
\eqref{eq:intro-mkdv}--\eqref{eq:intro-step-data}
are equivalent to the small-dispersion asymptotics
of the rescaled equation.

Long-time asymptotics for integrable equations
with step-like initial data have been extensively
studied for the Korteweg--de Vries (KdV)
equation~\citep{KdV1973,Khruslov1976,KdV2013}
and the focusing and defocusing nonlinear
Schr\"odinger (NLS)
equations~\citep{IMRN2011,Lenells2021,
Buckingham2007,Lenells2025,Jenkins2015}.
For the associated scattering theory,
see~\citep{CohenKappeler1985}.
For the focusing mKdV equation with step-like
initial data, previous studies have described
modulated oscillations and the formation of
asymptotic solitons~\citep{Minakov2020,
Minakov2010,Minakov2012,Kotlyarov1989}.
For nonnegative step initial data, the defocusing
mKdV equation \eqref{eq:intro-mkdv} generates
a rarefaction wave when \(q_l>q_r\) and a
dispersive shock wave when \(q_l<q_r\)
\citep{El-SIAM-2017}.

Wang and Wen~\citep{Wen2026} showed that the resulting
dispersive shock wave separates two plane-wave regions,
with its left and right edges located along the rays
\[
    x=(6q_l^2-12q_r^2)t
    \qquad\text{and}\qquad
    x=-(4q_l^2+2q_r^2)t,
\]
respectively.
For convenience, we denote the left plane-wave region,
the dispersive shock wave region, and the right plane-wave
region by Regions~I, II, and III, respectively.
For \(0<q_l<q_r\) and a sufficiently small fixed
\(\varepsilon_0>0\), these regions are defined by
\[
\begin{aligned}
    \mathrm{I}:\quad
    &x\leq
    \bigl(6q_l^2-12(q_r+\varepsilon_0)^2\bigr)t,
    \\[4pt]
    \mathrm{II}:\quad
    &\bigl(6q_l^2-12(q_r-\varepsilon_0)^2\bigr)t
    \leq x
    \leq-\bigl(4(q_l+\varepsilon_0)^2+2q_r^2\bigr)t,
    \\[4pt]
    \mathrm{III}:\quad
    &x\geq
    -\bigl(4(q_l-\varepsilon_0)^2+2q_r^2\bigr)t.
\end{aligned}
\]
With this notation, we summarize the asymptotic
formulas derived by ~\citep{Wen2026}
in the following theorem.

\begingroup

\begin{thm}
\label{thm:wang-wen}

Let \(q(x,t)\) be the solution of the Cauchy problem
\eqref{eq:intro-mkdv}--\eqref{eq:intro-step-data},
where \(0<q_l<q_r\). Fix a sufficiently small
\(\varepsilon_0>0\).

\begin{enumerate}
\renewcommand{\labelenumi}{\textup{(\arabic{enumi})}}

\item In  region $\mathrm{I}$, 
we have
\[
    q(x,t)=q_l+t^{-1/2}q_{\mathrm{pc}}(x,t)
    +O\!\left(t^{-1}\log t\right),
    \qquad t\to+\infty,
\]
where
\[
\begin{aligned}
q_{\mathrm{pc}}(x,t)
=
\sqrt{
    \frac{\nu_1(\xi)\sqrt{-\xi-q_l^2/2}}
         {3(-\xi+q_l^2/2)}
}
\cos\Biggl[
    16t\left(-\xi-\frac{q_l^2}{2}\right)^{3/2}
    -\nu_1(\xi)\log\left(
       \frac{192t(-\xi+q_l^2/2)^2}
            {\sqrt{-\xi-q_l^2/2}}
    \right)
    +\phi_1(\xi)
\Biggr],
\end{aligned}
\]
with
\[
\begin{gathered}
    \xi=\frac{x}{12t},
    \qquad
    \nu_1(\xi)=
    -\frac{1}{2\pi}
    \log\!\left(1-|r(z_l)|^2\right),
    \qquad
    z_l(\xi)=\sqrt{\frac{q_l^2}{2}-\xi},
    \\
    \phi_1(\xi):=
    \frac{\pi}{4}
    -\arg r(z_l)
    -\arg\Gamma(-i\nu_1(\xi))
    +\arg\chi_1^2(z_l).
\end{gathered}
\]
Here \(\chi_1(z_l)=\lim_{z\to z_l}\chi_1(z)\),
and \(r(z)\) and \(\chi_1(z)\) are given in
\textup{\citep[eqs.~(2.17) and~(4.21)]{Wen2026}},
respectively.
\item In region $\mathrm{II}$,
we have
\[
    q(x,t)=q_{\mathrm{dsw}}(x,t)+O(t^{-1}),
\]
where the modulated elliptic wave is given by
\begin{equation}
\label{eq:dsw-profile}
\begin{aligned}
q_{\mathrm{dsw}}(x,t)
&=q_l+z_d-q_r
+
\frac{
    2(q_r-z_d)(q_r-q_l)
    \operatorname{cn}^2\!\left(
        \sqrt{q_r^2-q_l^2}
        \,(x-x_0+\mathcal V t)
        \,\middle|\,m
    \right)
}{
    (q_r-q_l)-(q_r-z_d)
    \operatorname{sn}^2\!\left(
        \sqrt{q_r^2-q_l^2}
        \,(x-x_0+\mathcal V t)
        \,\middle|\,m
    \right)
}.
\end{aligned}
\end{equation}
with
\begin{equation}
\label{eq:dsw-parameters}
\begin{gathered}
    x_0=
    \frac{1}{\pi}
    \int_{q_l}^{z_d}
    \frac{
        \log\!\bigl(
            a_+(\zeta)a_-^*(\zeta)
        \bigr)\,\zeta
    }{
        \mathcal R_{d,+}(\zeta)
    }\,d\zeta,\qquad
    \mathcal V=2(q_l^2+q_r^2+z_d^2),
    \qquad
    m^2=
    \frac{q_r^2-z_d^2}{q_r^2-q_l^2}.
\end{gathered}
\end{equation}
Here \(z_d\) is determined by the Whitham equation in
\textup{\citep[eq.~(5.2)]{Wen2026}}, and
\(\mathcal R_{d,+}\) denotes the upper boundary value
of \(\mathcal R_d\) defined in
\textup{\citep[eq.~(5.1)]{Wen2026}}.
\item In region $\mathrm{III}$,
we have
\[
    q(x,t)=q_r+O(e^{-ct}),
\]
where \(c>0\) is a constant.

\end{enumerate}
\end{thm}
\endgroup
Theorem~\ref{thm:wang-wen} describes three distinct
asymptotic behaviors of the solution away from the
two edges of the dispersive shock wave.
However, the asymptotic behavior of the solution
near the two edges of the dispersive shock wave
remains to be studied, as pointed out by
Wang and Wen~\citep[Remark~1.2]{Wen2026}.
It is therefore natural to ask how the modulated
elliptic wave in Region~II connects to the plane
waves in Regions~I and~III.

Long-time asymptotics in transition regions have been
extensively studied for various integrable equations,
including the KdV equation, the mKdV hierarchy,
and an extended mKdV equation%
~\citep{DVZ1994,HuangZhang2022,Huang2027,LiuGuo2021},
the Camassa--Holm and modified Camassa--Holm
equations~\citep{BIS2010,XuYangFan2024,XuYangZhang2024},
the Sasa--Satsuma equation~\citep{HuangLenells2020},
the defocusing Hirota equation~\citep{XunJuFan2022},
the modified Boussinesq equation~\citep{WangZhu2025},
the compound Wadati--Konno--Ichikawa and short-pulse
equation~\citep{ZhangFan2026WKI},
and the defocusing NLS equation%
~\citep{WangFan2023,FanLiYangZhang2026}.
For step-like initial data, related results on
transition asymptotics have been obtained for the
focusing NLS equation%
~\citep{KotlyarovMinakov2019NLS,
BoutetLenellsShepelsky2025,Yang2026}
and the focusing mKdV equation%
~\citep{KotlyarovMinakov2015,Minakov2019}.

For the defocusing mKdV equation with limiting states
\(-1\) and \(1\), Zhang, Xu, and Fan~\citep{ZhangXuFan2025}
established soliton resolution and the asymptotic stability
of \(N\)-soliton solutions.
Xu, Zhang, and Fan~\citep{XuZhangFan2023} derived the
long-time asymptotics in the solitonless regions.
In the transition region near \(x=-6t\),
Wang, Xu, and Fan~\citep{WangXuFan2025} obtained the
long-time asymptotics in terms of a solution of the
second Painlev\'e equation.
For the decreasing step with \(q_l>q_r>0\),
Fan, Wang, and Zhang~\citep{FanWangZhang2026}
showed that the leading corrections to the background
states at both edges of the rarefaction wave are of
order \(t^{-2/3}\) and are characterized by a
Painlev\'e~XXXIV model.

The two edges of the dispersive shock wave exhibit
distinct limiting behaviors.
At the left edge, as \(z_d\to q_r\) and \(m\to0\),
the amplitude of the elliptic wave vanishes,
giving rise to small-amplitude oscillations
around the left background \(q_l\).
At the right edge, as \(z_d\to q_l\) and \(m\to1\),
the period tends to infinity, and the Jacobi elliptic
functions degenerate into hyperbolic functions,
suggesting the emergence of a train of asymptotic
solitons on the right background \(q_r\).
Motivated by these two distinct limiting behaviors,
we investigate the following two transition regions,
denoted by \(\mathcal{T}_{\mathrm{I}}\) and \(\mathcal{T}_{\mathrm{II}}\),
respectively.

\begin{enumerate}
\renewcommand{\labelenumi}{\textup{(\arabic{enumi})}}

\item
\textit{Transition region~\(\mathcal{T}_{\mathrm{I}}\).}
For \(0\leq q_l<q_r\) and any fixed \(B>0\),
we consider the region
\[
    \mathcal{T}_{\mathrm{I}}:=
    \left\{
        (x,t):
        \bigl|x-(6q_l^2-12q_r^2)t\bigr|
        \leq B\sqrt{t}
    \right\}.
\]
This region lies in the central part of the transition
zone between Regions~I and~II.

\item
\textit{Transition region~\(\mathcal{T}_{\mathrm{II}}\).}
For \(0<q_l<q_r\), we consider the region
\[
    \mathcal{T}_{\mathrm{II}}:=
    \left\{
        (x,t):
        |z_r-q_l|<\varepsilon_0
    \right\},
    \qquad
    z_r=\sqrt{-\frac{x}{4t}-\frac{q_r^2}{2}}.
\]
Equivalently, this region is characterized by
\[
    -4\varepsilon_0(2q_l-\varepsilon_0)t
    <-x-(4q_l^2+2q_r^2)t
    <4\varepsilon_0(2q_l+\varepsilon_0)t.
\]
\end{enumerate}

In $\mathcal T_{\mathrm I}$, we derive the leading
oscillatory correction to the left background $q_l$
in terms of a Painlev\'e IV model whose parameter
$\nu$ grows logarithmically with $t$.
Large-parameter asymptotics of rational and
special function solutions of the fourth
Painlev\'e equation have been studied in
\citep{BuckinghamMiller2022,MinChen2023,Barhoumi2024}.
To the best of our knowledge, the large-$\nu$
asymptotics of the particular Painlev\'e IV
solution arising in the present problem have
not been studied previously.

In $\mathcal T_{\mathrm{II}}$, we use the Laguerre
model to describe the emergence of a train of
asymptotic solitons on the right background $q_r$.

\subsection{Main results}\

We first consider the fourth Painlev\'e equation
arising in the analysis of transition region
\(\mathcal T_{\mathrm{I}}\),
\begin{equation}
\label{eq:intro-piv-equation}
    u''=\frac{(u')^2}{2u}
    +\frac{3}{2}u^3+4su^2
    +2(s^2+1+2i\nu)u-\frac{1}{2u},
\end{equation}
where \(\nu>0\) and primes denote differentiation
with respect to \(s\).
The following theorem gives the large-\(\nu\)
asymptotics of a particular solution of
\eqref{eq:intro-piv-equation}.

\begin{thm}
\label{thm:intro-piv-asymptotics}
Let \(u(s;\nu)\) be the solution of
\eqref{eq:intro-piv-equation} associated with
the Stokes data specified in
RH Problem~\ref{rhp:piv-lambda}.
Let \(K\) be a fixed compact subset of
\(e^{-\pi i/4}\mathbb R\).
Then, as \(\nu\to+\infty\),
\begin{equation}
\label{eq:intro-piv-asymptotics}
    u(s;\nu)=\frac{-1+i}{4\sqrt{\nu}}
    +O_K\!\left(\nu^{-3/2}\right),
\end{equation}
uniformly for \(s\in K\).
\end{thm}

\begin{cor}
\label{cor:intro-piv-complex-compacts}
Let \(u(s;\nu)\) be as in
Theorem~\ref{thm:intro-piv-asymptotics},
and let \(\hat{K}\subset\mathbb C\) be a fixed compact set.
For all sufficiently large \(\nu\),
\(u(s;\nu)\) is pole-free on \(\hat{K}\) and satisfies
\begin{equation}
\label{eq:intro-piv-complex-asymptotics}
    \sup_{s\in \hat{K}}
    \left|u(s;\nu)-\frac{-1+i}{4\sqrt{\nu}}\right|
    \leq C_{\hat{K}}\nu^{-3/2},
\end{equation}
where \(C_{\hat{K}}>0\) is independent of \(\nu\).
\end{cor}

\begin{thm}
\label{thm:intro-mkdv-transition}
Let \(q(x,t)\) be the solution of the Cauchy problem
\eqref{eq:intro-mkdv}--\eqref{eq:intro-step-data}, where
\(0\leq q_l<q_r\). For each fixed \(B>0\), as \(t\to\infty\),
\begin{equation}
\label{eq:intro-mkdv-asymptotics}
\begin{aligned}
q(x,t)
= q_l
 + \frac{2\sqrt{2}\,e^{-\pi\nu/2}|y_L(s;\nu)|}{w'(q_r)}
   \cos\!\left(
      \delta_r(x,t)-\frac{\pi}{4}+\arg y_L(s;\nu)
   \right) 
 + O\!\left(\frac{\nu^{1/4}}{\sqrt{t}}\right),
\end{aligned}
\end{equation}
uniformly for \((x,t)\in\mathcal{T}_{\mathrm{I}}\).
Here \(w(z)\) is the local conformal coordinate
defined in \eqref{eq:physical-conformal-map} and $s=-e^{-\pi i/4}w(z_l)/\sqrt{2}$.
The parameter \(\nu=\nu(x,t)>0\) is determined by
\eqref{eq:lens-vertices-nu} and grows logarithmically
with \(t\).
The function \(y_L\) and the phase shift \(\delta_r\)
in \eqref{eq:intro-mkdv-asymptotics} satisfy
\begin{equation}
\label{eq:intro-amplitude-phase}
\begin{aligned}
    y_L'(s;\nu)
    =-\bigl(u(s;\nu)+2s\bigr)y_L(s;\nu),\qquad
    e^{i\delta_r(x,t)}
    =\left(
        \frac{D_0(q_r)}
        {\widetilde{\mathcal D}_{l,\infty}}
    \right)^2,
    \qquad \delta_r(x,t)\in\mathbb R.
\end{aligned}
\end{equation}
Here the prime in \(y_L'\) denotes differentiation
with respect to \(s\), and \(u(s;\nu)\) is the
Painlev\'e~IV solution in
Theorem~\ref{thm:intro-piv-asymptotics}.
Moreover, \(y_L(s;\nu)=-2(\Phi_1(s;\nu))_{12}\),
with \(\Phi_1\) defined in
\eqref{eq:piv-lambda-infinity}.
The scalar function \(D_0(z)\) and the normalization
constant \(\widetilde{\mathcal D}_{l,\infty}\)
are defined in \eqref{eq:physical-D0} and
\eqref{eq:physical-tilde-D-infinity}, respectively.

\end{thm}


\begin{thm}
\label{thm:intro-mkdv-transition-ii}
Let \(q(x,t)\) be the solution of the Cauchy problem (1.1)--(1.2),
where \(0<q_l<q_r\). Fix a sufficiently small \(\varepsilon_0>0\)
and choose constants \(\varepsilon\), \(B_1\),
\(\beta_-\), \(\beta_+\), and \(\sigma_0\)
such that
\[
    0<\varepsilon<
    \frac{1}{4\sqrt{q_r^2-q_l^2}},
    \qquad
    B_1>\frac{5}{4\sqrt{q_r^2-q_l^2}},
    \qquad
    0<\beta_-<\beta_+,
    \qquad
    \frac23<\sigma_0<\frac34.
\]
Then, as \(t\to\infty\), the following asymptotic
formulas hold uniformly in the indicated subregions
of \(\mathcal{T}_{\mathrm{II}}\).

\begin{enumerate}
\renewcommand{\labelenumi}{\textup{(\arabic{enumi})}}
\item In the right background transition subregion
\[
    -4\varepsilon_0(2q_l-\varepsilon_0)t
    <-x-(4q_l^2+2q_r^2)t
    \leq
    \left(\frac{1}{4\sqrt{q_r^2-q_l^2}}-\varepsilon\right)\log t,
\]
we have
\begin{equation}
\label{eq:intro-trii-right-background}
    q(x,t)=q_r+
    O\!\left(t^{-1-2\varepsilon\sqrt{q_r^2-q_l^2}}\right).
\end{equation}

\item In the soliton transition subregion
\[
    \left(
        \frac{1}{4\sqrt{q_r^2-q_l^2}}-\varepsilon
    \right)\log t
    < -x-(4q_l^2+2q_r^2)t
    \leq B_1\log t,
\]
we have
\begin{equation}
\label{eq:transition-ii-soliton-train}
    q(x,t)
    =q_r-
    \sum_{n=0}^{N}
    \frac{2(q_r^2-q_l^2)}
    {q_r+q_l\cosh\bigl(\log(q_lu_n)\bigr)}
    +O(t^{-1}),
\end{equation}
where \(N\) is a fixed nonnegative integer satisfying
\(N>B_1\sqrt{q_r^2-q_l^2}-\tfrac54\).
The positive parameters $u_n$ are given by
\[
    u_n
    =
    \frac{ic_n}{q_l h_r(q_l)}
    \left(
        \frac{q_l}
        {2(q_r^2-q_l^2)\zeta_r'(q_l)}
    \right)^{2n+1},
    \qquad
    c_n=\frac{n!\Gamma(n+\tfrac32)}{2\pi i}.
\]
The functions \(\zeta_r\) and \(h_r\) are defined in
\eqref{eq:laguerre-conformal-map}
and \eqref{eq:hr-definition}, respectively.
\item In the mesoscopic transition subregion
\[
    B_1\log t<-x-(4q_l^2+2q_r^2)t
    \leq 12\beta_+t^{\sigma_0}\log t,
\]
we have
\begin{equation}
\label{eq:intro-trii-mesoscopic-laguerre}
    q(x,t)=q_r-
    \frac{2(q_r^2-q_l^2)}
         {q_r+q_l\cosh\!\bigl(\log(q_l\widehat u_n)\bigr)}
    +O\!\left(\frac{n}{t}+\frac{n^4}{t^3}\right).
\end{equation}
Here \(n=n(x,t)\) is the unique integer determined by Lemma~\ref{lem:mesoscopic-degree}.
For a sufficiently large fixed \(C>0\), it satisfies
\[
    1\leq n<\lceil Ct^{\sigma_0}\rceil,
    \qquad S_n\geq1>S_{n+1},
    \qquad S_n=
    H_r(q_l)\frac{n^{2n+1/2}}{t^{2n}e^{2n(Q_r+1)}}.
\]
The positive parameter \(\widehat u_n\) is determined by
\[
    \widehat u_n=
    \frac{i c_n  H_r(q_l)}
         {2 (q_r^2-q_l^2)\widehat\zeta_r'(q_l)t^{2n}e^{2nQ_r}},
    \qquad
    H_r(q_l)=\frac{1}{h_r(q_l)}
    \left(\frac{\zeta_r'(q_l)}{\widehat\zeta_r'(q_l)}\right)^{1/2}.
\]
Here $\widehat\zeta_r$ and $Q_r$ are determined by
\eqref{eq:modified-local-coordinate}--\eqref{eq:modified-scalar-correction}
together with the cancellation conditions at $q_l$,
and $H_r$ is defined by \eqref{eq:modified-H-r}.
\item In the elliptic wave transition subregion
\[
    12\beta_-t^{\sigma_0}
    \leq -x-(4q_l^2+2q_r^2)t
    <4\varepsilon_0(2q_l+\varepsilon_0)t,
\]
we have
\begin{equation}
\label{eq:intro-trii-airy}
    q(x,t)=q_{\mathrm{dsw}}(x,t)
    +O\!\left(t^{-\sigma_0}\log t\right),
\end{equation}
where \(q_{\mathrm{dsw}}(x,t)\) is the modulated
elliptic wave given by \eqref{eq:dsw-profile}
in Theorem~\ref{thm:wang-wen}.
\end{enumerate}
\end{thm}

It is interesting to observe that the limiting
minimum of the modulated elliptic wave agrees
with that of each individual soliton profile in
\eqref{eq:transition-ii-soliton-train}.
Indeed, for fixed $z_d$, the minimum of the
elliptic wave profile in \eqref{eq:dsw-profile}
is $q_l+z_d-q_r$, which tends to $2q_l-q_r$
as $z_d\to q_l$.
Each individual soliton profile attains the
same minimum value
\[
    q_r-\frac{2(q_r^2-q_l^2)}{q_r+q_l}
    =2q_l-q_r
\]
when $q_lu_n=1$.

\begin{figure}[htb]
	\centering
	\includegraphics[width=\linewidth]{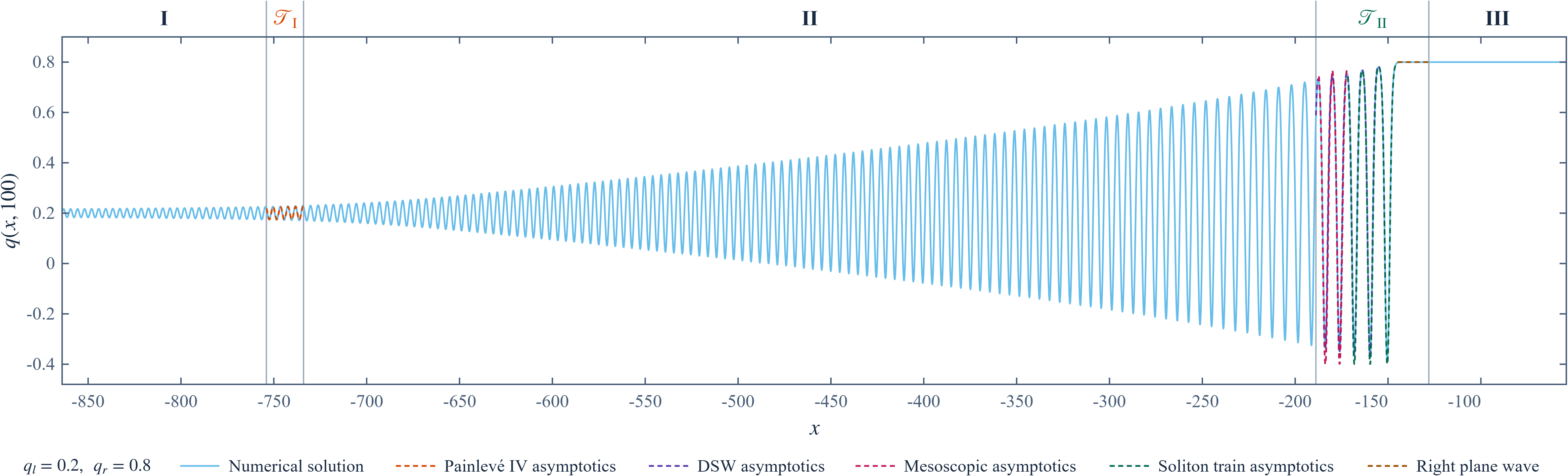}
    \caption{Comparison of the numerical solution (light blue solid line)
of the defocusing mKdV equation with the leading-order asymptotic
approximations (dashed lines) in the two transition regions at
$t=100$ for $q_l=0.2$ and $q_r=0.8$.
The vertical lines indicate the boundaries of the transition
regions $\mathcal{T}_{\mathrm{I}}$ and
$\mathcal{T}_{\mathrm{II}}$.}
\label{fig:mkdv-global-comparison}
\end{figure}

To illustrate the asymptotic results obtained above,
we compare the numerical solution of the defocusing
mKdV equation with the leading-order asymptotic
approximations at $t=100$ for $q_l=0.2$ and $q_r=0.8$.
We choose $B=1$, $\varepsilon_0=0.19$,
$\varepsilon=0.05$, $B_1=49/8$, $\beta_-=1/40$,
$\beta_+=1/32$, and $\sigma_0=0.7$.
Figure~\ref{fig:mkdv-global-comparison} shows the
overall wave profile across the three main regions
and the two transition regions. For the above
parameter values, the two transition regions are
given by
\[
\begin{aligned}
    \mathcal T_{\mathrm{I}}:\quad
    -754\leq x\leq -734,
    \mathcal T_{\mathrm{II}}:\quad
    -188.84<x<-128.04.
\end{aligned}
\]

\begin{figure}[htbp]
    \centering
    \includegraphics[height=0.23\linewidth]{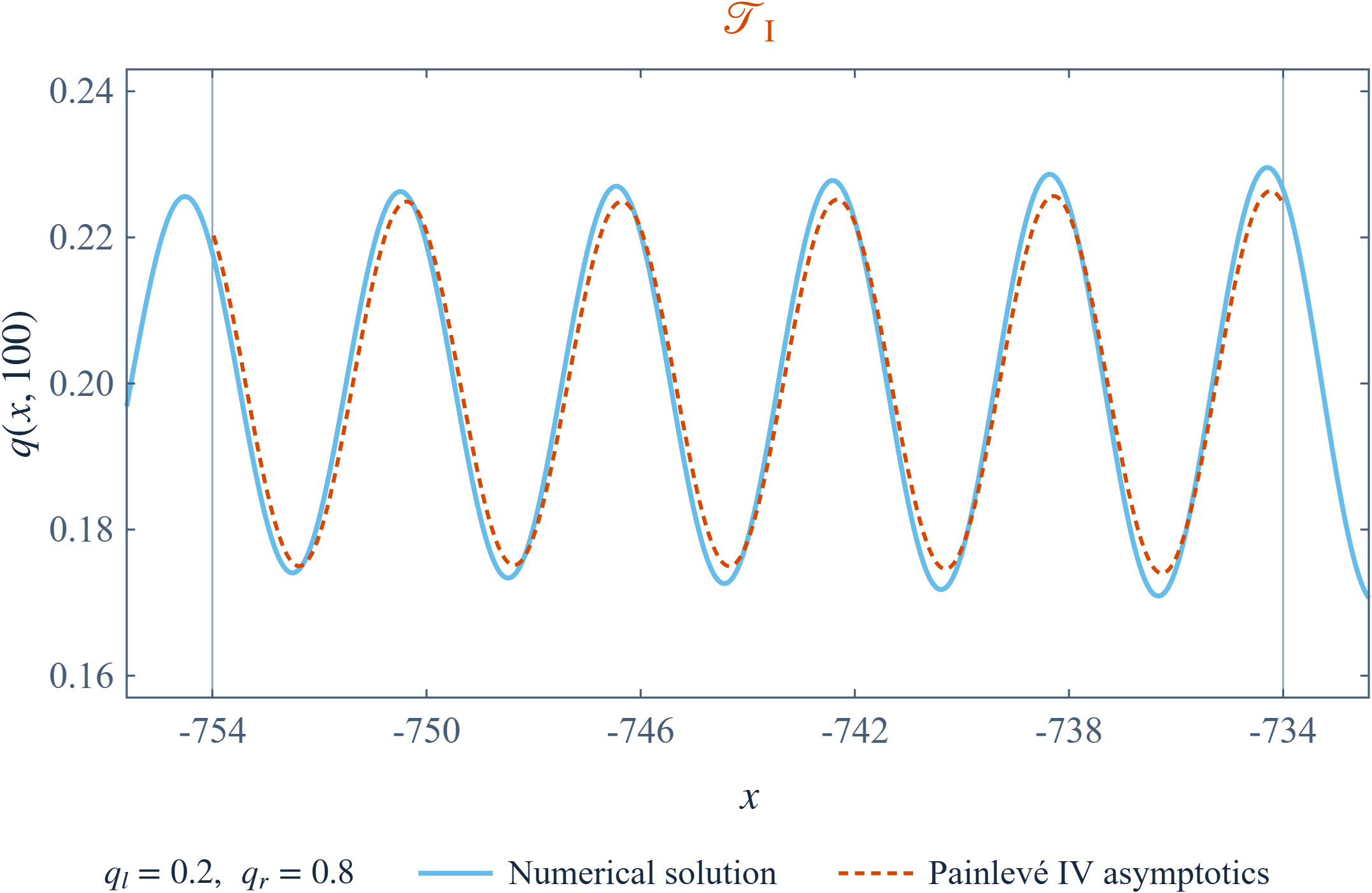}%
    \hfill
    \includegraphics[height=0.23\linewidth]{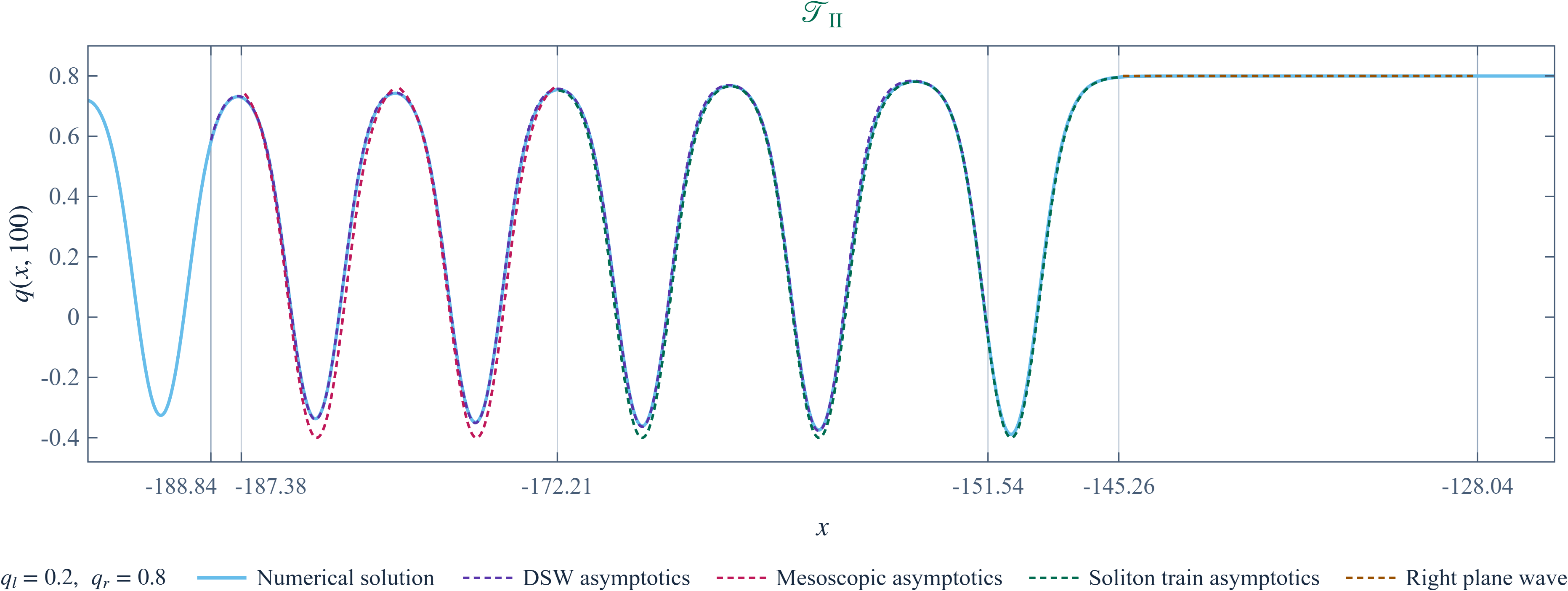}
    \caption{Enlarged views of the two transition regions
    in Figure~\ref{fig:mkdv-global-comparison} at $t=100$
    for $q_l=0.2$ and $q_r=0.8$.}
    \label{fig:mkdv-transition-comparison}
\end{figure}

Figure~\ref{fig:mkdv-transition-comparison} shows
enlarged views of the two transition regions.
In the left panel, the numerical solution is compared
with the Painlev\'e~IV approximation in
$\mathcal T_{\mathrm{I}}$.
In the right panel, we compare the numerical solution
with the corresponding asymptotic approximations
in the four subregions of $\mathcal T_{\mathrm{II}}$.
With the endpoints rounded to two decimal places,
these subregions are given by
\[
\begin{aligned}
    \text{Right plane wave transition subregion:}\quad
    &-145.26\leq x<-128.04,\\
    \text{Soliton transition subregion:}\quad
    &-172.21\leq x<-145.26,\\
    \text{Mesoscopic transition subregion:}\quad
    &-187.38\leq x<-172.21,\\
    \text{Elliptic wave transition subregion:}\quad
    &-188.84<x\leq -151.54.
\end{aligned}
\]

As shown in Figure~\ref{fig:mkdv-transition-comparison},
the leading-order asymptotic approximations agree well
with the numerical solution in both transition regions,
providing numerical evidence for the validity of
our asymptotic results.

\newpage
\noindent\textbf{Notation.}
Throughout this paper, we use the following notation.

\begin{itemize}[label=\(\bullet\), leftmargin=*, itemsep=0pt]

\item We use the Pauli matrices
\[
    \sigma_1 :=
    \begin{pmatrix}
        0 & 1 \\
        1 & 0
    \end{pmatrix},\qquad
    \sigma_2 := \begin{pmatrix}
    0 & -i \\
    i & 0
\end{pmatrix},
    \qquad
    \sigma_3 :=
    \begin{pmatrix}
        1 & 0 \\
        0 & -1
    \end{pmatrix}.
\]
For a \(2\times 2\) matrix \(A\), we also define
\[
    a^{\widehat{\sigma}_j}A
    := a^{\sigma_j} A a^{-\sigma_j},
    \qquad j=1,2,3.
\]
\item For $j\in\{l,r\}$, we define
\[
    \beta_j(z):=
    \left(\frac{z-q_j}{z+q_j}\right)^{1/4},
\]
where the branch is chosen to be analytic in
$\mathbb C\setminus[-q_j,q_j]$ and to satisfy
$\beta_j(z)\to1$ as $z\to\infty$. Set
\[
    \mathcal E_j(z):=
    \frac{1}{2}
    \begin{pmatrix}
        \beta_j(z)+\beta_j(z)^{-1}
        & i\bigl(\beta_j(z)-\beta_j(z)^{-1}\bigr)\\[4pt]
        -i\bigl(\beta_j(z)-\beta_j(z)^{-1}\bigr)
        & \beta_j(z)+\beta_j(z)^{-1}
    \end{pmatrix}.
\]
When $q_l=0$, we set $\mathcal E_l(z)\equiv I$.

\item For \(i,j\in\{1,2\}\), let \(E_{ij}\) denote the \(2\times2\) matrix whose \((i,j)\)-th entry is \(1\) and all other entries are \(0\).

\item For \(A=(a_{jk})\in\mathbb{C}^{2\times 2}\), we use the
Frobenius norm
\[
    \|A\| :=
    \left(\sum_{j,k=1}^{2}|a_{jk}|^2\right)^{1/2}.
\]

\item For \(X,Y\in\mathbb{C}^{2\times 2}\) with \(X\) invertible,
we write
\[
    X^{\mathrm{conj}}[Y] := XYX^{-1}.
\]

\item For a contour \(\Gamma\subset\mathbb{C}\), we define
\[
    \overline{\Gamma} := \{\overline{z} : z\in\Gamma\},
    \qquad
    -\Gamma := \{-z : z\in\Gamma\}.
\]

\item For a set \(U \subseteq \mathbb{C}\), we denote its boundary by
\(\partial U\) and its closure by \(\operatorname{cl}(U)\), where
\[
    \operatorname{cl}(U) = U \cup \partial U.
\]
\item For a complex-valued function \(f\), we denote its Schwarz
conjugate by
\[
    f^*(z):=\overline{f(\bar z)}.
\]
\end{itemize}

\section{Preliminaries}\label{section2}
In this paper, we study the long-time asymptotic behavior of  mKdV equation in the transition region. We  present some basic results in \citep{Wen2026}.
We first recall the symmetries of the scattering data used to relate
the jumps on the positive and negative real axes. For the sharp step
initial data, the scattering coefficient \(a\) and the reflection
coefficient \(r\) satisfy the following identities. For
\(z\in\mathbb C\setminus([-q_r,-q_l]\cup[q_l,q_r])\), we have
\begin{equation}
\label{eq:scattering-symmetries}
    a(z)=a(-z)=\overline{a(-\bar z)},\qquad
    r(z)=-r(-z)=\overline{r(-\bar z)}.
\end{equation}
For \(s\in(q_l,q_r)\), reflection across the origin interchanges
the upper and lower boundary values, giving
\begin{equation}
\label{eq:scattering-boundary-symmetries}
    a_\pm(-s)=a_\mp(s),\qquad
    r_\pm(-s)=-r_\mp(s).
\end{equation}

\begin{rhp}
\label{rhp:mkdv-original}
\normalfont
The $2\times2$ complex matrix-valued function
$\mathcal M(x,t;z)$ satisfies the following conditions.

\begin{enumerate}[label=\textup{(\arabic*)}, leftmargin=*]

\item
$\mathcal M(x,t;z)$ is holomorphic for
$z\in\mathbb C\setminus\mathbb R$.

\item
 $\mathcal M(x,t;z)$ satisfies the jump condition
\begin{equation}
  \mathcal M_+(x,t;z)
  =
  \mathcal M_-(x,t;z)\,\mathcal J(x,t;z),
  \label{eq:mkdv-original-jump}
\end{equation}
where
\begin{equation}
\mathcal J(x,t;z)=
\begin{cases}
\begin{pmatrix}
  1-r(z)r^*(z) & -r^*(z)e^{-2it\theta(\xi;z)}\\
  r(z)e^{2it\theta(\xi;z)} & 1
\end{pmatrix},
& z\in(-\infty,-q_r)\cup(q_r,\infty),
\\[12pt]
\begin{pmatrix}
  \bigl(a_+(z)a_-^*(z)\bigr)^{-1} & -e^{-2it\theta(\xi;z)}\\
  e^{2it\theta(\xi;z)} & 0
\end{pmatrix},
& z\in(-q_r,-q_l)\cup(q_l,q_r),
\\[12pt]
\begin{pmatrix}
  0 & -e^{-2it\theta(\xi;z)}\\
  e^{2it\theta(\xi;z)} & 0
\end{pmatrix},
& z\in(-q_l,q_l).
\end{cases}
\label{eq:mkdv-original-jump-matrix}
\end{equation}
Here $
    \xi:=\frac{x}{12t}, 
    \theta(\xi;z):=4z^3+12\xi z.$
\item
As $z\to\infty$ in $\mathbb C\setminus\mathbb R$,
\[
  \mathcal M(x,t;z)=I+O(z^{-1}).
\]

\item
we have the symmetries
\begin{equation}
  \mathcal M(z)
  =
  \overline{\mathcal M(-\bar z)}
  =
  \sigma_1\mathcal M(-z)\sigma_1
  =
  \sigma_1\overline{\mathcal M(\bar z)}\sigma_1.
  \label{eq:mkdv-original-symmetries}
\end{equation}
\end{enumerate}
\end{rhp}
Let $\mathcal M_{12}(x,t;z)$ denote the $(1,2)$ entry of
$\mathcal M(x,t;z)$. 
\begin{equation}
  q(x,t)
  =
  2i\lim_{z\to\infty}z\,\mathcal M_{12}(x,t;z),
  \qquad (x,t)\in\mathbb R\times\mathbb R_{\geq0}.
  \label{eq:mkdv-original-reconstruction}
\end{equation}

To open the lenses at $b_-$, $q_r$, and $b_+$, we use the following
factorizations of the real-axis jump matrices. We  write $a_+=a_+(z)$,
$a_-^*=a_-^*(z)$, and $r=r(z)$.

For $z\in(q_l,b_-)$, we have
\begin{equation}
\begin{pmatrix}
  (a_+a_-^*)^{-1} & -1\\
  1 & 0
\end{pmatrix}
=
\begin{pmatrix}
  1 & 0\\
  a_+a_-^* & 1
\end{pmatrix}
\begin{pmatrix}
  (a_+a_-^*)^{-1} & 0\\
  0 & a_+a_-^*
\end{pmatrix}
\begin{pmatrix}
  1 & -a_+a_-^*\\
  0 & 1
\end{pmatrix}.
\end{equation}

For $z\in(b_-,q_r)$, the same jump matrix is factored as
\begin{equation}
\begin{pmatrix}
  (a_+a_-^*)^{-1} & -1\\
  1 & 0
\end{pmatrix}
=
\begin{pmatrix}
  0 & -1\\
  1 & 0
\end{pmatrix}
\begin{pmatrix}
  1 & 0\\
  -(a_+a_-^*)^{-1} & 1
\end{pmatrix}.
\end{equation}

For $z\in(q_r,b_+)$, we use
\begin{equation}
\begin{pmatrix}
  1+r^2 & r\\
  r & 1
\end{pmatrix}
=
\begin{pmatrix}
  1 & 0\\
  r^{-1} & 1
\end{pmatrix}
\begin{pmatrix}
  0 & r\\
  -r^{-1} & 0
\end{pmatrix}
\begin{pmatrix}
  1 & 0\\
  \dfrac{1+r^2}{r} & 1
\end{pmatrix}.
\end{equation}

For $z\in(b_+,\infty)$, the same jump matrix admits the factorization
\begin{equation}
\begin{pmatrix}
  1+r^2 & r\\
  r & 1
\end{pmatrix}
=
\begin{pmatrix}
  1 & r\\
  0 & 1
\end{pmatrix}
\begin{pmatrix}
  1 & 0\\
  r & 1
\end{pmatrix}.
\end{equation}

On the central interval $(-q_l,q_l)$, the factorization compatible
with the central lens is
\begin{equation}
\begin{pmatrix}
  0 & -1\\
  1 & 0
\end{pmatrix}
=
\begin{pmatrix}
  1 & 0\\
  \dfrac{r}{1+r^2} & 1
\end{pmatrix}
\begin{pmatrix}
  0 & -1\\
  1 & 0
\end{pmatrix}
\begin{pmatrix}
  1 & \dfrac{r}{1+r^2}\\
  0 & 1
\end{pmatrix}.
\end{equation}
This interval is empty when $q_l=0$.
With the real axis oriented from left to right, the factorizations
on the remaining negative intervals follow from the symmetry
\[
  \mathcal J(-z)=\sigma_1 \mathcal J(z)^{-1}\sigma_1.
\]

\section{Large-$\nu$ asymptotics of a Painlev\'e~IV solution}\label{section5}
\subsection{The fourth Painlev\'e equation and its Lax pair}\

The fourth Painlev\'e equation (PIV) can be written as
\begin{equation}
\label{eq:piv-general}
    u''
    = \frac{(u')^2}{2u}
      +\frac{3}{2}u^3
      +4su^2
      +2\bigl(s^2+1-2\Theta_\infty\bigr)u
      -\frac{8\Theta_0^2}{u},
\end{equation}
where primes denote differentiation with respect to $s$.
The constants $\Theta_0$ and $\Theta_\infty$ are the monodromy
parameters at the origin and at infinity, respectively.

For the transition region considered here, we take
\[
    \Theta_0=\frac14,
    \qquad
    \Theta_\infty=-i\nu,
    \qquad \nu>0.
\]
With $\nu$ fixed, $u=u(s;\nu)$ satisfies
\begin{equation}
\label{eq:piv-special}
    u''
    = \frac{(u')^2}{2u}
      +\frac{3}{2}u^3
      +4su^2
      +2\bigl(s^2+1+2i\nu\bigr)u
      -\frac{1}{2u}.
\end{equation}

Following 
~\citep[eqs.~(11)--(15)]{Dai2009},
we write the Jimbo--Miwa Lax pair associated
with \eqref{eq:piv-special} as
\[
    \partial_w\Phi=A(w;s,\nu)\Phi,
    \qquad
    \partial_s\Phi=B(w;s,\nu)\Phi,
\]
where
\begin{equation}
\label{eq:piv-lax-matrices}
\begin{aligned}
    A(w;s,\nu)
    &=
    \left(w+s+\frac{\tfrac14-k}{w}\right)\sigma_3
    +y_L\left(1-\frac{u}{2w}\right)\sigma_+
    +\frac{2}{y_L}
    \left(
        k-\frac14+i\nu
        +\frac{k(k-\tfrac12)}{wu}
    \right)\sigma_-,
    \\[4pt]
    B(w;s,\nu)
    &=
    w\sigma_3+y_L\sigma_+
    +\frac{2}{y_L}\left(k-\frac14+i\nu\right)\sigma_-,
\end{aligned}
\end{equation}
with
\[
    \sigma_+=\begin{pmatrix}0&1\\0&0\end{pmatrix},
    \qquad
    \sigma_-=\begin{pmatrix}0&0\\1&0\end{pmatrix}.
\]
The auxiliary functions $y_L=y_L(s;\nu)$ and $k=k(s;\nu)$ satisfy
\[
    \frac{y_L'}{y_L}=-u-2s,
    \qquad
    k=\frac14\bigl(-u'+u^2+2su+1\bigr).
\]
By the compatibility condition,
\[
    \partial_s A-\partial_w B+[A,B]=0,
\]
we recover the fourth Painlev\'e equation~\eqref{eq:piv-special}.

We next introduce the Riemann--Hilbert problem whose Stokes data
select the Painlev\'e~IV solution arising in the transition region.
We use this formulation to determine the asymptotic behavior of
this solution as $\nu\to+\infty$.

\begin{rhp}
\label{rhp:piv-lambda}
The $2\times 2$ matrix-valued function $\Phi(w;s,\nu)$
has the following conditions:
\begin{enumerate}[label=(\arabic*), font=\upshape, leftmargin=*]

\item
$\Phi(w)$ is holomorphic in
$\mathbb C\setminus(\mathbb R\cup i\mathbb R)$.

\item
For $w\in(\mathbb R\cup i\mathbb R)\setminus\{0\}$, $\Phi(w)$ satisfies the jump condition
\[
    \Phi_+(w;s,\nu)=\Phi_-(w;s,\nu)\,J_\Phi(w),
\]
where
\begin{equation}
\label{eq:piv-lambda-jumps}
J_\Phi(w)=
\begin{cases}
    \begin{pmatrix}
        1   & 0 \\
        s_1 & 1
    \end{pmatrix},
    & w\in\mathbb R_+, \\[9pt]
    \begin{pmatrix}
        1 & e^{2\pi\nu} \\
        0 & 1
    \end{pmatrix},
    & w\in i\mathbb R_+, \\[9pt]
    \begin{pmatrix}
        1             & 0 \\
        -e^{-2\pi\nu} & 1
    \end{pmatrix},
    & w\in\mathbb R_-, \\[9pt]
    \begin{pmatrix}
        e^{2\pi\nu} & -s_1^{-1}e^{2\pi\nu} \\
        0           & e^{-2\pi\nu}
    \end{pmatrix},
    & w\in -i\mathbb R_+.
\end{cases}
\end{equation}
Here $\nu>0$ and $s_1\in\mathbb C$ are constants
independent of $w$ and $s$, with
\[
    s_1=-\frac{e^{-2\pi\nu}}{2}
    -i\sqrt{1-\frac{e^{-4\pi\nu}}{4}}.
\]
\item
As $w\to\infty$,
\begin{equation}
\label{eq:piv-lambda-infinity}
    \Phi(w;s,\nu)
    =
    \left(
        I+\frac{\Phi_1(s;\nu)}{w}+O(w^{-2})
    \right)
    e^{(w^2/2+sw)\sigma_3}\,w^{i\nu\sigma_3}.
\end{equation}

\item
As $w\to0$,
\[
    \Phi(w;s,\nu)=O\!\left(|w|^{-1/4}\right).
\]

\end{enumerate}
\end{rhp}

\begin{figure}[htbp]
\centering
\begin{tikzpicture}[
    ray/.style={
        line width=1pt,
        postaction={decorate},
        decoration={
            markings,
            mark=at position 0.64 with {
                \arrow{Triangle[length=6pt,width=5pt]}
            }
        }
    }
]
    \draw[ray] (0,0) -- ( 4.2,0) node[right=3pt] {$+\infty$};
    \draw[ray] (0,0) -- (-4.2,0) node[left=3pt]  {$-\infty$};
    \draw[ray] (0,0) -- (0, 2.6) node[above=3pt] {$+i\infty$};
    \draw[ray] (0,0) -- (0,-2.6) node[below=3pt] {$-i\infty$};

    \fill (0,0) circle (1.5pt);
    \node[below right=1pt] at (0,0) {$0$};
\end{tikzpicture}
\end{figure}

\subsection{Transformation of RH problem}\

In this section, we deform the Riemann--Hilbert problem for
Painlev\'e~IV into a form  suitable for the nonlinear steepest
descent method as $\nu\to\infty$.
\subsubsection{The first transformation}\

In the rotated spectral coordinate $w$, define
\begin{equation}
\label{eq:piv-w-transformation}
    \Phi^{(1)}(w;s,\nu)
    :=
    e^{-\pi\nu\sigma_3/4}
    \Phi\!\left(\frac{e^{-\pi i/4}}{\sqrt{2}}\,w;s,\nu\right).
\end{equation}
It is readily seen that $\Phi^{(1)}$ satisfies
the following RH problem.
\begin{rhp}
\label{rhp:piv-w}
The $2\times 2$ matrix-valued function $\Phi^{(1)}(w;s,\nu)$
satisfies the following conditions:
\begin{enumerate}[label=(\arabic*), font=\upshape, leftmargin=*]

\item
$\Phi^{(1)}(w)$ is analytic in
$\mathbb C\setminus
(e^{\pi i/4}\mathbb R\cup e^{3\pi i/4}\mathbb R)$.

\item
$\Phi^{(1)}(w)$ satisfies the jump condition
\[
    \Phi^{(1)}_+(w;s,\nu)
    =\Phi^{(1)}_-(w;s,\nu)\,J_{\Phi^{(1)}}(w),
\]
where
\begin{equation}
\label{eq:piv-w-jumps}
J_{\Phi^{(1)}}(w)=
\begin{cases}
    \begin{pmatrix}
        1   & 0 \\
        s_1 & 1
    \end{pmatrix},
    & \arg w=\dfrac{\pi}{4}, \\[9pt]
    \begin{pmatrix}
        1 & e^{2\pi\nu} \\
        0 & 1
    \end{pmatrix},
    & \arg w=\dfrac{3\pi}{4}, \\[9pt]
    \begin{pmatrix}
        1             & 0 \\
        -e^{-2\pi\nu} & 1
    \end{pmatrix},
    & \arg w=\dfrac{5\pi}{4}, \\[9pt]
    \begin{pmatrix}
        e^{2\pi\nu} & -s_1^{-1}e^{2\pi\nu} \\
        0           & e^{-2\pi\nu}
    \end{pmatrix},
    & \arg w=\dfrac{7\pi}{4}.
\end{cases}
\end{equation}

\item
As $w\to\infty$,
\begin{equation}
\label{eq:piv-w-infinity}
    \Phi^{(1)}(w;s,\nu)
    =
    \left(
        I+\frac{\Phi^{(1)}_1(s;\nu)}{w}+O(w^{-2})
    \right)
    \left(\frac{w}{\sqrt{2}}\right)^{i\nu\sigma_3}
    \exp\!\left[
        \left(
            -\frac{iw^2}{4}
            +\frac{e^{-\pi i/4}}{\sqrt{2}}sw
        \right)\sigma_3
    \right].
\end{equation}

\item
As $w\to 0$ ,
\begin{equation}
\label{eq:piv-w-origin}
    \Phi^{(1)}(w;s,\nu)=O\!\left(|w|^{-1/4}\right).
\end{equation}

\end{enumerate}
\end{rhp}

Comparing the first coefficients at infinity in
\eqref{eq:piv-w-transformation} gives
\begin{equation}
\label{eq:piv-w-first-coefficient}
    \Phi^{(1)}_1(s;\nu)
    =
    \sqrt{2}\,e^{\pi i/4}
    e^{-\pi\nu\sigma_3/4}
    \Phi_1(s;\nu)
    e^{\pi\nu\sigma_3/4}.
\end{equation}

\subsubsection{The second transformation}\

To combine the four jumps of $\Phi^{(1)}$ on the real $w$-axis, define
\begin{equation}
\label{eq:piv-real-transformation}
    \Phi^{(2)}(w;s,\nu)
    :=\Phi^{(1)}(w;s,\nu)\,G(w),
\end{equation}
where the  matrix $G(w)$ is given by
\begin{equation}
\label{eq:piv-sector-G}
G(w)=
\begin{cases}
    \begin{pmatrix}
        1   & 0 \\
        s_1 & 1
    \end{pmatrix},
    & 0<\arg w<\pi/4, \\[8pt]
    I,
    & \pi/4<\arg w<3\pi/4, \\[8pt]
    \begin{pmatrix}
        1 & -e^{2\pi\nu} \\
        0 & 1
    \end{pmatrix},
    & 3\pi/4<\arg w<\pi, \\[8pt]
    \begin{pmatrix}
        e^{2\pi\nu} & 0 \\
        -1          & e^{-2\pi\nu}
    \end{pmatrix},
    & -\pi<\arg w<-3\pi/4, \\[8pt]
    \begin{pmatrix}
        e^{2\pi\nu} & 0 \\
        0           & e^{-2\pi\nu}
    \end{pmatrix},
    & -3\pi/4<\arg w<-\pi/4, \\[8pt]
    \begin{pmatrix}
        1 & s_1^{-1} \\
        0 & 1
    \end{pmatrix},
    & -\pi/4<\arg w<0.
\end{cases}
\end{equation}

\begin{rhp}
\label{rhp:piv-real}
Find a $2\times 2$ matrix-valued function $\Phi^{(2)}(w;s,\nu)$
satisfying the following conditions.
\begin{enumerate}[label=(\arabic*), font=\upshape, leftmargin=*]

\item
$\Phi^{(2)}$ is analytic in
$\mathbb C\setminus\mathbb R$:

\item
For $w\in\mathbb R\setminus\{0\}$, we have
\begin{equation}
\label{eq:piv-real-jumps}
    \Phi^{(2)}_+(w;s,\nu)
    =
    \Phi^{(2)}_-(w;s,\nu)
    \begin{cases}
        \begin{pmatrix}
            e^{-2\pi\nu} & -1 \\
            1            & 0
        \end{pmatrix},
        & w<0, \\[9pt]
        \begin{pmatrix}
            0   & -s_1^{-1} \\
            s_1 & 1
        \end{pmatrix},
        & w>0.
    \end{cases}
\end{equation}

\item
As $w\to\infty$,
\begin{equation}
\label{eq:piv-real-infinity}
\begin{aligned}
    \Phi^{(2)}(w;s,\nu)\,G(w)^{-1} 
    =
    \left(
        I+\frac{\Phi^{(1)}_1(s;\nu)}{w}+O(w^{-2})
    \right)
    \left(\frac{w}{\sqrt{2}}\right)^{i\nu\sigma_3}
    \exp\!\left[
        \left(
            -\frac{iw^2}{4}
            +\frac{e^{-\pi i/4}}{\sqrt{2}}sw
        \right)\sigma_3
    \right].
\end{aligned}
\end{equation}

\item
As $w\to 0$ ,
\begin{equation}
\label{eq:piv-real-origin}
    \Phi^{(2)}(w;s,\nu)=O\!\left(|w|^{-1/4}\right).
\end{equation}

\end{enumerate}
\end{rhp}

\subsubsection{The third transformation and g function}\

To normalize $\Phi^{(2)}$ at infinity, we introduce the following
auxiliary phase function $g_b$.
\begin{equation}
\label{eq:gb-integral}
    g_b(w)
    =
    -\frac{i}{2}\int_{w_+}^{w} R_b(\zeta)\,d\zeta
    -\frac{s^2}{2}
    +\frac{i\nu}{2}\left(\log\frac{\nu}{2}-1\right),
\end{equation}
where
\begin{equation}
\label{eq:gb-turning-points}
    w_\pm=-\sqrt{2}\,e^{\pi i/4}s\pm2\sqrt{\nu},
    \qquad
    R_b(w)=\sqrt{(w-w_-)(w-w_+)}.
\end{equation}
We choose the branch of $R_b$ analytic in
$\mathbb C\setminus[w_-,w_+]$ such that $R_b(w)\sim w$ as
$w\to\infty$.
For fixed $s$ and $\nu>0$, the auxiliary phase $g_b$
has the following expansion as $w\to\infty$:
\begin{equation}
\label{eq:gb-expansion}
\begin{aligned}
    g_b(w)
    =
    -\frac{iw^2}{4}
    +\frac{e^{-\pi i/4}}{\sqrt{2}}sw
    +i\nu\log\!\left(\frac{w}{\sqrt{2}}\right)
    +\frac{i\nu\sqrt{2}\,e^{\pi i/4}s}{w}
    +\frac{\nu s^2-i\nu^2/2}{w^2}
    +O(w^{-3}).
\end{aligned}
\end{equation}

To fix the two turning points as $\nu\to\infty$, introduce the
scaled spectral variable
\begin{equation}
\label{eq:gb-scaled-variable}
    y=\frac{w+\sqrt{2}\,e^{\pi i/4}s}{2\sqrt{\nu}}.
\end{equation}
Under this change of variables, the turning points $w_-$ and $w_+$
are mapped to $-1$ and $1$, respectively, while $w=0$ is mapped to
\[
    y_0=\frac{e^{\pi i/4}s}{\sqrt{2\nu}}.
\]
For simplicity, we write \(g_b(y)\) for \(g_b(w)\). From the above definition, it is readily seen that
\begin{prop}
\label{prop:gb-properties}
Let $K\subset e^{-\pi i/4}\mathbb R$ be compact and let $s\in K$.

\begin{enumerate}[label=(\arabic*),font=\normalfont,leftmargin=*]
\item
For each $0<\delta<\pi$, there exist constants $A,C>0$,
depending only on $K$ and $\delta$, such that
\begin{equation}
\label{eq:gb-uniform-estimate}
    \left|
    g_b(w)
    -\left(
        -\frac{iw^2}{4}
        +\frac{e^{-\pi i/4}}{\sqrt{2}}sw
        +i\nu\log\!\left(\frac{w}{\sqrt{2}}\right)
    \right)
    \right|
    \le C\left(\frac{\nu}{|w|}
               +\frac{\nu^2}{|w|^2}\right)
\end{equation}
for $\nu\ge 1$, $|w|\ge A\sqrt{\nu}$, and
$|\arg w|\le\pi-\delta$, with the principal logarithm.

\item
$g_{b}(y)$ satisfies the jump conditions
\begin{align}
    g_{b,+}(y)+g_{b,-}(y)
    &= 2i\phi, \qquad -1<y<1,
    \label{eq:gb-boundary-sum}\\
    g_{b,+}(y)-g_{b,-}(y)
    &=
    \begin{cases}
        -2\pi\nu, & y<-1,\\
        0,        & y>1.
    \end{cases}
    \label{eq:gb-boundary-difference}
\end{align}
where the phase constant \(\phi\) is given by
\[
    \phi := \frac{\nu}{2}\left(\log\frac{\nu}{2}-1\right)
            + \frac{i s^2}{2}.
\]
\end{enumerate}
\end{prop}

\begin{figure}[htbp]
\centering
\scalebox{0.85}{%
\begin{tikzpicture}[x=2.4cm,y=2.4cm,inner sep=1pt]
  \definecolor{gbUL}{HTML}{BCDAEC}
  \definecolor{gbUM}{HTML}{E2EFF6}
  \definecolor{gbUR}{HTML}{F7D2B8}
  \definecolor{gbLL}{HTML}{F3C7A8}
  \definecolor{gbLM}{HTML}{FBEBDF}
  \definecolor{gbLR}{HTML}{CCE3EF}

  \def\gbcurve{(1,0)
    .. controls (.90377,.16667) and (.81890,.33333) .. (.74624,.5)
    .. controls (.67357,.66667) and (.61307,.83333) .. (.56251,1)
    .. controls (.51195,1.16667) and (.47115,1.33333) .. (.43695,1.5)
    .. controls (.40274,1.66667) and (.37508,1.83333) .. (.35153,2)}

  \fill[gbUM] (-2,0) rectangle (2,2);
  \fill[gbLM] (-2,-2) rectangle (2,0);
  \foreach \sx/\sy/\regioncolor/\linestyle in {
      1/1/gbUR/solid, 1/-1/gbLR/solid,
      -1/1/gbUL/dashed, -1/-1/gbLL/dashed}{
    \begin{scope}[xscale=\sx,yscale=\sy]
      \fill[\regioncolor] \gbcurve -- (2,2) -- (2,0) -- cycle;
      \draw[\linestyle,line width=1pt] \gbcurve;
    \end{scope}
  }

  \draw[dashed,line width=1pt] (-1,0) -- (-2,0);
  \draw[thin] (-1,0) -- (1,0);
  \draw[line width=1pt] (1,0) -- (2,0);
  \fill (-1,0) circle[radius=1.8pt] node[below left=2pt] {$-1$};
  \fill ( 1,0) circle[radius=1.8pt] node[below right=2pt] {$1$};

  \node[font=\large] at (0,2.22)
    {$F(y)=\operatorname{Re}\bigl[g_b(y)\bigr]$};
  \node at (-1.32, 1) {$F<-\pi\nu$};
  \node at (0, .62)   {$-\pi\nu<F<0$};
  \node at ( 1.32, 1) {$F>0$};
  \node at (-1.32,-1) {$F>\pi\nu$};
  \node at (0,-.62)   {$0<F<\pi\nu$};
  \node at ( 1.32,-1) {$F<0$};

  \draw[thin] (-2,-2) rectangle (2,2);
  \foreach \k in {-2,-1,0,1,2}{
    \node[below=2pt,font=\small] at (\k,-2) {$\k$};
    \node[left=2pt,font=\small]  at (-2,\k) {$\k$};
  }
  \foreach \k in {-1,0,1}{
    \draw[thin] (\k,-2) -- ++(0,.045) (\k,2) -- ++(0,-.045);
  }
  \foreach \k in {-1,1}{
    \draw[thin] (-2,\k) -- ++(.045,0) (2,\k) -- ++(-.045,0);
  }
  \node at (0,-2.35) {$\operatorname{Re}(y)$};
  \node[rotate=90] at (-2.39,0) {$\operatorname{Im}(y)$};
\end{tikzpicture}%
}
\caption{Sign chart of \(\operatorname{Re}[g_b(y)]\).}
\label{fig:gb-sign-chart}
\end{figure}

\begin{figure}[htbp]
\centering
\resizebox{0.94\linewidth}{!}{%
\begin{tikzpicture}[x=1cm,y=1cm,line width=0.55pt,
  directed/.style={postaction={decorate},
    decoration={markings,mark=at position #1 with
      {\arrow{Stealth[length=3.1pt,width=3.3pt]}}}}]
\draw[dashed,directed=0.40] (-6.350,0.000) .. controls (-5.100,0.000) and (-3.850,0.000) .. (-2.600,0.000);
\draw[directed=0.40] (-2.600,0.000) .. controls (-1.693,0.000) and (-0.787,0.000) .. (0.120,0.000);
\draw[directed=0.40] (0.120,0.000) .. controls (0.947,0.000) and (1.773,0.000) .. (2.600,0.000);
\draw[dashed,directed=0.40] (2.600,0.000) .. controls (3.850,0.000) and (5.100,0.000) .. (6.350,0.000);
\draw[directed=0.48] (-6.350,1.670) .. controls (-4.800,1.340) and (-3.530,0.720) .. (-2.600,0.000);
\draw[directed=0.48] (-6.350,-1.670) .. controls (-4.800,-1.340) and (-3.530,-0.720) .. (-2.600,0.000);
\draw[directed=0.48] (-2.600,0.000) .. controls (-1.760,1.670) and (-0.700,1.670) .. (0.120,0.000);
\draw[dashed,directed=0.48] (-2.600,0.000) .. controls (-1.760,-1.670) and (-0.700,-1.670) .. (0.120,0.000);
\draw[dashed,directed=0.53] (0.120,0.000) .. controls (0.880,1.670) and (1.860,1.670) .. (2.600,0.000);
\draw[directed=0.53] (0.120,0.000) .. controls (0.880,-1.670) and (1.860,-1.670) .. (2.600,0.000);
\draw[directed=0.53] (2.600,0.000) .. controls (3.550,0.720) and (4.800,1.340) .. (6.350,1.670);
\draw[directed=0.53] (2.600,0.000) .. controls (3.550,-0.720) and (4.800,-1.340) .. (6.350,-1.670);
\node at (-5.120,1.670) {$\Gamma_b^{(1)}$};
\node at (-5.120,0.450) {$\Omega_b^{(1)}$};
\node at (-5.120,-1.670) {$\overline{\Gamma_b^{(1)}}$};
\node at (-5.120,-0.450) {$\overline{\Omega_b^{(1)}}$};
\node at (-1.240,1.600) {$\Gamma_b^{(2)}$};
\node at (-1.240,0.570) {$\Omega_b^{(2)}$};
\node at (-1.240,-1.600) {$\overline{\Gamma_b^{(2)}}$};
\node at (-1.240,-0.570) {$\overline{\Omega_b^{(2)}}$};
\node at (1.360,1.600) {$\Gamma_b^{(3)}$};
\node at (1.360,0.570) {$\Omega_b^{(3)}$};
\node at (1.360,-1.600) {$\overline{\Gamma_b^{(3)}}$};
\node at (1.360,-0.570) {$\overline{\Omega_b^{(3)}}$};
\node at (5.120,1.670) {$\Gamma_b^{(4)}$};
\node at (5.120,0.450) {$\Omega_b^{(4)}$};
\node at (5.120,-1.670) {$\overline{\Gamma_b^{(4)}}$};
\node at (5.120,-0.450) {$\overline{\Omega_b^{(4)}}$};
\fill (-2.600,0.000) circle[radius=0.8pt];
\node at (-2.600,-0.550) {$-1$};
\fill (0.120,0.000) circle[radius=0.8pt];
\node at (0.120,-0.550) {$y_0$};
\fill (2.600,0.000) circle[radius=0.8pt];
\node at (2.600,-0.550) {$1$};
\node at (6.620,0.000) {$\mathbb{R}$};
\end{tikzpicture}}
\caption{Lens opening for $\Phi^{(3)}$ in the $y$-plane.
All contours are oriented from left to right.
Dashed arcs and intervals carry the identity jump.}
\label{fig:phi3-y-lenses}
\end{figure}
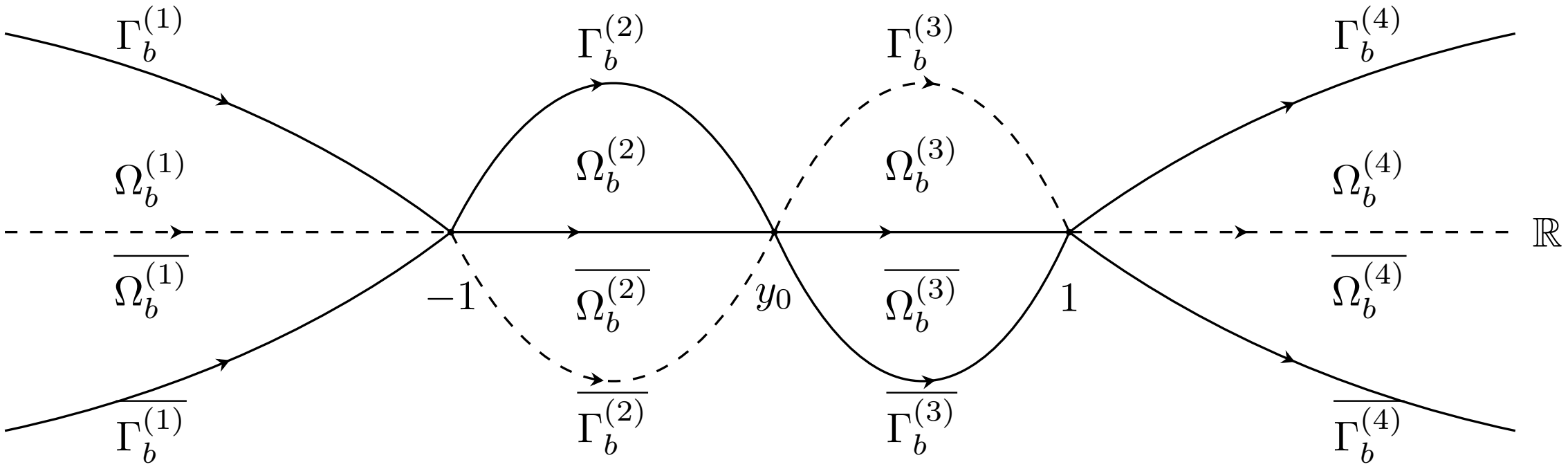

According to
Figure~\ref{fig:gb-sign-chart}, we open lenses about the real axis 
and define the transformed matrix directly in the $y$-plane by
\begin{equation}
\label{eq:phi3-definition}
    \Phi^{(3)}(y;s,\nu)
    := \Phi^{(2)}\bigl(w(y);s,\nu\bigr)\,
       \mathcal T_b(y)\,
       e^{-g_b(y)\sigma_3},
\end{equation}
where
\begin{equation}
\label{eq:Tb-definition}
    \mathcal T_b(y)=
    \begin{cases}
        \begin{pmatrix}
            1 & e^{2\pi\nu}\\
            0 & 1
        \end{pmatrix},
        & y\in\Omega_b^{(1)},\\[8pt]
        \begin{pmatrix}
            1 & 0\\
            e^{2\pi\nu} & 1
        \end{pmatrix},
        & y\in\overline{\Omega_b^{(1)}},\\[8pt]
        \begin{pmatrix}
            1 & 0\\
            e^{-2\pi\nu} & 1
        \end{pmatrix},
        & y\in\Omega_b^{(2)},\\[8pt]
        \begin{pmatrix}
            1 & 0\\
            -s_1 & 1
        \end{pmatrix},
        & y\in\overline{\Omega_b^{(3)}}\cup\Omega_b^{(4)},\\[8pt]
        \begin{pmatrix}
            1 & -s_1^{-1}\\
            0 & 1
        \end{pmatrix},
        & y\in\overline{\Omega_b^{(4)}},\\[8pt]
        I,
        & y\in\overline{\Omega_b^{(2)}}\cup\Omega_b^{(3)}
          \quad\text{or outside the lenses}.
    \end{cases}
\end{equation}
 The contours $\Gamma_b^{(j)}$ and regions $\Omega_b^{(j)}$ are defined by Figure~\ref{fig:phi3-y-lenses}. 
 
 We can get the following RH problem.

\begin{rhp}
\label{rhp:phi3-y}
The $2\times2$ matrix-valued function $\Phi^{(3)}(y;s,\nu)$
satisfies the following conditions:
\begin{enumerate}[label=(\arabic*),font=\normalfont,leftmargin=*]

\item
$\Phi^{(3)}$ is analytic in $\mathbb C\setminus\Gamma_b$, where
\[
    \Gamma_b
    = \mathbb R \cup
      \bigcup_{j=1}^{4}
      \left(\Gamma_b^{(j)}\cup\overline{\Gamma_b^{(j)}}\right).
\]

\item
For $y\in\Gamma_b\setminus\{-1,y_0,1\}$, $ \Phi^{(3)}(y;s,\nu)$ satisfies the jump conditions
\begin{equation}
\label{eq:phi3-y-jump-relation}
    \Phi^{(3)}_+(y;s,\nu)
    = \Phi^{(3)}_-(y;s,\nu)\,J_{\Phi^{(3)}}(y).
\end{equation}
On the real axis, we have
\begin{equation}
\label{eq:phi3-y-real-jumps}
    J_{\Phi^{(3)}}(y)
    =
    \begin{cases}
        \begin{pmatrix}
            0 & -e^{2i\phi}\\
            e^{-2i\phi} & 0
        \end{pmatrix},
        & -1<y<y_0,\\[8pt]
        \begin{pmatrix}
            0 & -s_1^{-1}e^{2i\phi}\\
            s_1e^{-2i\phi} & 0
        \end{pmatrix},
        & y_0<y<1,\\[8pt]
        I,
        & y\in(-\infty,-1)\cup(1,\infty).
    \end{cases}
\end{equation}
On the upper and lower lens , the jump matrices are
\begin{equation}
\label{eq:phi3-y-lens-jumps}
J_{\Phi^{(3)}}(y)
=
\begin{cases}
    \begin{pmatrix}
        1 & -e^{2g_b(y)+2\pi\nu} \\
        0 & 1
    \end{pmatrix},
    & y\in\Gamma_b^{(1)}, \\[8pt]
    \begin{pmatrix}
        1 & 0 \\
        e^{-2g_b(y)+2\pi\nu} & 1
    \end{pmatrix},
    & y\in\overline{\Gamma_b^{(1)}}, \\[8pt]
    \begin{pmatrix}
        1 & 0 \\
        -e^{-2g_b(y)-2\pi\nu} & 1
    \end{pmatrix},
    & y\in\Gamma_b^{(2)}, \\[8pt]
    \begin{pmatrix}
        1 & 0 \\
        -s_1 e^{-2g_b(y)} & 1
    \end{pmatrix},
    & y\in\overline{\Gamma_b^{(3)}}, \\[8pt]
    \begin{pmatrix}
        1 & 0 \\
        s_1 e^{-2g_b(y)} & 1
    \end{pmatrix},
    & y\in\Gamma_b^{(4)}, \\[8pt]
    \begin{pmatrix}
        1 & -s_1^{-1} e^{2g_b(y)} \\
        0 & 1
    \end{pmatrix},
    & y\in\overline{\Gamma_b^{(4)}}, \\[8pt]
    I,
    & y\in\overline{\Gamma_b^{(2)}}\cup\Gamma_b^{(3)}.
\end{cases}
\end{equation}
\item
As $y\to\infty$,
\begin{equation}
\label{eq:phi3-y-infinity}
    \Phi^{(3)}(y;s,\nu)
= I + \frac{\Phi_1^{(3)}(s;\nu)}{y}
  + O\!\left(y^{-2}\right),
\end{equation}

\item
As $y\to y_0$,
\begin{equation}
\label{eq:phi3-y-y0}
    \bigl\|\Phi^{(3)}(y;s,\nu)\bigr\|
    +\bigl\|\Phi^{(3)}(y;s,\nu)^{-1}\bigr\|
    =O\!\left(|y-y_0|^{-1/4}\right).
\end{equation}
At the turning points $y=\pm1$, both $\Phi^{(3)}$ and its inverse
are bounded.

\end{enumerate}
\end{rhp}

\subsection{The outer parametrix for $\mathcal{M}^{(\infty)}_{b}$}\

By ignoring the exponentially small terms in the jumps, we are led to the following RH problem for the outer parametrix
$\mathcal M_{b}^{(\infty)}(y;s,\nu)$.
\begin{rhp}
\label{rhp:phi3-y-outer}
The $2\times2$ matrix-valued function
$\mathcal M_{b}^{(\infty)}(y)$
satisfies the following conditions:
\begin{enumerate}[label=(\arabic*),font=\normalfont,leftmargin=*]

\item
$\mathcal M_{b}^{(\infty)}(y)$ is analytic in
$\mathbb C\setminus[-1,1]$.

\item
For $y\in(-1,y_0)\cup(y_0,1)$, $ \mathcal M_{b,+}^{(\infty)}(y)$ satisfies the jump condition
\begin{equation}
\label{eq:phi3-y-outer-jump-relation}
    \mathcal M_{b,+}^{(\infty)}(y)
    = \mathcal M_{b,-}^{(\infty)}(y)\,
      J_{\mathcal M_{b}^{(\infty)}}(y),
\end{equation}
where
\begin{equation}
\label{eq:phi3-y-outer-jumps}
    J_{\mathcal M_{b}^{(\infty)}}(y)
    =
    \begin{cases}
        \begin{pmatrix}
            0 & -e^{2i\phi}\\
            e^{-2i\phi} & 0
        \end{pmatrix},
        & -1<y<y_0,\\[8pt]
        \begin{pmatrix}
            0 & -s_1^{-1}e^{2i\phi}\\
            s_1e^{-2i\phi} & 0
        \end{pmatrix},
        & y_0<y<1.
    \end{cases}
\end{equation}

\item
As $y\to\infty$,
\begin{equation}
\label{eq:phi3-y-outer-infinity}
    \mathcal M_{b}^{(\infty)}(y)
    = I+O(y^{-1}).
\end{equation}

\item
The matrix and its inverse satisfy
\begin{equation}
\label{eq:phi3-y-outer-endpoints}
    \bigl\|\mathcal M_{b}^{(\infty)}(y)\bigr\|
    + \bigl\|\bigl(\mathcal M_{b}^{(\infty)}(y)\bigr)^{-1}\bigr\|
    =
    \begin{cases}
        O\!\left(|y+1|^{-1/4}\right),          & y\to-1,\\[3pt]
        O\!\left(|y-y_0|^{-\alpha(\nu)}\right), & y\to y_0,\\[3pt]
        O\!\left(|y-1|^{-1/4}\right),          & y\to1,
    \end{cases}
\end{equation}
where
\[
    \alpha(\nu)
    = \frac{1}{2\pi}
      \arccos\!\left(-\frac{e^{-2\pi\nu}}{2}\right).
\]
\end{enumerate}
\end{rhp}

To construct the outer model, we first introduce the scalar function
\[
    \beta(y)=\left(\frac{y-1}{y+1}\right)^{1/4},
    \qquad
    k_0=\sqrt{\frac{1-y_0}{1+y_0}},
    \qquad
    D(y)=\frac{\beta(y)^2-ik_0}{\beta(y)^2+ik_0},
\]
where \(\beta\) is analytic in \(\mathbb C\setminus[-1,1]\)
. Set $
    D_\infty=D(\infty)=e^{-i\arccos y_0}.$
It is easy to see that \(D^\alpha\) is analytic  in
\(\mathbb C\setminus[-1,1]\) and satisfies
\[
    D^\alpha_+(y)\,D^\alpha_-(y)
    =
    \begin{cases}
        1,                     & -1<y<y_0,\\
       s_1, & y_0<y<1.
    \end{cases}
\]

The above RH problem can be solved explicitly and the solution is given by
\begin{equation}
    \mathcal M_{b}^{(\infty)}(y;s,\nu)
    =
    e^{i\phi\sigma_3}
    D_\infty^{-\alpha\sigma_3}
    \frac{1}{2}
    \begin{pmatrix}
        \beta+\beta^{-1} & i(\beta-\beta^{-1})\\
        -i(\beta-\beta^{-1}) & \beta+\beta^{-1}
    \end{pmatrix}
    D(y)^{\alpha\sigma_3}
    e^{-i\phi\sigma_3}.
\end{equation}

\subsection{The local parametrices }\

Since the outer parametrix \(\mathcal M_b^{(\infty)}(y)\)
does not provide a uniform approximation to
\(\Phi^{(3)}(y)\) near \(y=1,-1\), and \(y_0\),
we construct three local parametrices
\(\mathcal M_b^{(1)}(y)\), \(\mathcal M_b^{(-1)}(y)\),
and \(\mathcal M_b^{(y_0)}(y)\) in neighborhoods of
these points, respectively.
\subsubsection{The local parametrices for $\mathcal M_{b}^{(1)}(y)$ and $\mathcal M_{b}^{(-1)}(y)$}\

Fix \(0<\rho<1/4\) and set
\[
 U^{(1)}=\{y\in\mathbb C:|y-1|<\rho\},\qquad
 U^{(-1)}=\{y\in\mathbb C:|y+1|<\rho\}.
\]
Define the local coordinates $\zeta^{(1)}$ and $\zeta^{(-1)}$ by
\begin{equation}
\begin{aligned}
    \frac{2}{3}\bigl(\zeta^{(1)}(y)\bigr)^{3/2}
    &= -\bigl[g_b(y)-g_b(1)\bigr],
    && y\in U^{(1)}\setminus\mathbb{R},\\
    \frac{2}{3}\bigl(\zeta^{(-1)}(y)\bigr)^{3/2}
    &= -\bigl[g_b(y)-g_{b,\pm}(-1)\bigr],
    && y\in U^{(-1)}\cap\mathbb{C}_{\pm}.
\end{aligned}
\end{equation}
Here $g_{b,\pm}(-1)$ denotes the limiting value of $g_b$ at $-1$
from the corresponding half-plane. 
The branches are chosen so that

\begin{equation}
\label{eq:airy-coordinate-expansions}
\begin{aligned}
    \zeta^{(1)}(y)
    &= 2e^{i\pi/3}\nu^{2/3}(y-1)
       \bigl(1+O(y-1)\bigr),
    && y\to 1,\\
    \zeta^{(-1)}(y)
    &= 2e^{-2\pi i/3}\nu^{2/3}(y+1)
       \bigl(1+O(y+1)\bigr),
    && y\to -1.
\end{aligned}
\end{equation}

In the disk $U^{(1)}$, define the right local parametrix by
\begin{equation}
\label{eq:P-right-local}
    \mathcal M_{b}^{(1)}(y)
    := \mathcal H^{(1)}(y)\,
      \mathcal M^{(\mathrm{Ai})}\bigl(\zeta^{(1)}(y)\bigr)\,
      e^{-i\phi\sigma_3}
      \bigl(-s_1^{-1}\bigr)^{-\sigma_3/2},
    \qquad y\in U^{(1)}\setminus\Gamma_b.
\end{equation}
In the disk $U^{(-1)}$, define the left local parametrix by
\begin{equation}
\label{eq:piv-left-local}
    \mathcal M_{b}^{(-1)}(y)
    := \mathcal H^{(-1)}(y)\,
      \mathcal M^{(\mathrm{Ai})}\bigl(\zeta^{(-1)}(y)\bigr)\,
      e^{-i\phi\sigma_3},
    \qquad y\in U^{(-1)}\setminus\Gamma_b.
\end{equation}
The analytic prefactors are given by
\begin{align}
    \mathcal H^{(1)}(y)
    &:= \mathcal M_{b}^{(\infty)}(y)\,
       e^{i\phi\sigma_3}
       \bigl(-s_1^{-1}\bigr)^{\sigma_3/2}
       C_A^{-1}\bigl(\zeta^{(1)}(y)\bigr)^{\sigma_3/4},
    \label{eq:piv-right-prefactor}\\
    \mathcal H^{(-1)}(y)
    &:= \mathcal M_{b}^{(\infty)}(y)\,
       e^{i\phi\sigma_3}
       C_A^{-1}\bigl(\zeta^{(-1)}(y)\bigr)^{\sigma_3/4},
    \label{eq:piv-left-prefactor}
\end{align}
where
\[
    C_A^{-1}
    = \sqrt{\pi}\,e^{i\pi/6}
      \begin{pmatrix}
          1  & -1\\
          -i & -i
      \end{pmatrix}.
\]
A direct calculation gives the following result
\begin{equation}
\label{eq:piv-airy-matching}
    \mathcal M_{b}^{(\pm1)}(y)
    \bigl(\mathcal M_{b}^{(\infty)}(y)\bigr)^{-1}
    = I+O(\nu^{-1}),
    \qquad \nu\to\infty,
\end{equation}
uniformly for $y\in\partial U^{(\pm1)}$ and for $s$ in a fixed
compact subset of $e^{-\pi i/4}\mathbb R$.

\subsubsection{The local parametrix for $\mathcal M_{b}^{(y_0)}(y)$ }\

 The PIV condition at \(w=0\)
prescribes the exponents \(\pm 1/4\) at \(y=y_0\).
Replacing \(\alpha\) by \(1/4\) in the powers of \(D_\infty\)
and \(D(y)\) in the outer model gives
\begin{equation}
    \left.\mathcal M_{b}^{(\infty)}(y)\right|_{\alpha=1/4}
    =
    e^{i\phi\sigma_3}
    D_\infty^{-\sigma_3/4}
    \frac{1}{2}
    \begin{pmatrix}
        \beta+\beta^{-1} & i(\beta-\beta^{-1})\\
        -i(\beta-\beta^{-1}) & \beta+\beta^{-1}
    \end{pmatrix}
    D(y)^{\sigma_3/4}
    e^{-i\phi\sigma_3}.
\end{equation}

The boundary values of \(D^{1/4}\) satisfy
\[
    (D^{1/4})_+(y)\,(D^{1/4})_-(y)
    =
    \begin{cases}
        1,  & -1<y<y_0,\\
        -i, & y_0<y<1.
    \end{cases}
\]
Set $
    U^{(y_0)}=\{y\in\mathbb C:|y-y_0|<\rho\}.$
For \(y\in(U^{(y_0)}\cap\mathbb C_\pm)\setminus\Gamma_b\),
define the local parametrix by
\begin{equation}
\begin{aligned}
\mathcal M_{b}^{(y_0)}(y)
={}&
\left.\mathcal M_{b}^{(\infty)}(y)\right|_{\alpha=1/4}
e^{g_b(y)\sigma_3}
\begin{cases}
\begin{pmatrix}
\dfrac{1+i s_1}{2} & \dfrac{i}{2} \\[4pt]
s_1+i & 1
\end{pmatrix}\mathcal T_b(y)e^{-g_b(y)\sigma_3},
& \Im y>0,
\\[12pt]
\begin{pmatrix}
1 & s_1^{-1}-i \\[4pt]
-\dfrac{i}{2} & \dfrac{1-i s_1^{-1}}{2}
\end{pmatrix}\mathcal T_b(y)e^{-g_b(y)\sigma_3},
& \Im y<0.
\end{cases}
\end{aligned}
\end{equation}
 The  matrix satisfies the jumps of
\(\Phi^{(3)}\) in \(U^{(y_0)}\). On the boundary of the disk,
we have
\begin{equation}
\label{eq:piv-infity-matching}
    \mathcal M_{b}^{(y_0)}(y)
    \bigl(\mathcal M_{b}^{(\infty)}(y)\bigr)^{-1}
    = I+O\!\left(e^{-\pi\nu/2}\right),
    \qquad y\in\partial U^{(y_0)},\quad \nu\to\infty,
\end{equation}
uniformly for \(s\) in a fixed compact subset of
\(e^{-\pi i/4}\mathbb R\).

\subsection{The error matrix.}\

Set
\[
\Gamma_b^{\mathrm{err}}
=
\Gamma_b
\cup \partial U^{(-1)}
\cup \partial U^{(y_0)}
\cup \partial U^{(1)}.
\]
For $y\in\mathbb C\setminus\Gamma_{b}^{\mathrm{err}}$, define
\begin{equation}
\label{eq:phi3-error-matrix}
    \mathcal M_{b}^{\mathrm{err}}(y)
    =
    \begin{cases}
        \Phi^{(3)}(y)
        \bigl(\mathcal M_{b}^{(-1)}(y)\bigr)^{-1},
        & y\in U^{(-1)},\\[6pt]
        \Phi^{(3)}(y)
        \bigl(\mathcal M_{b}^{(y_0)}(y)\bigr)^{-1},
        & y\in U^{(y_0)},\\[6pt]
        \Phi^{(3)}(y)
        \bigl(\mathcal M_{b}^{(1)}(y)\bigr)^{-1},
        & y\in U^{(1)},\\[6pt]
        \Phi^{(3)}(y)
        \bigl(\mathcal M_{b}^{(\infty)}(y)\bigr)^{-1},
        & y \in \mathbb{C}\setminus
\operatorname{cl}\bigl(U^{(-1)} \cup U^{(y_0)} \cup U^{(1)}\bigr).
    \end{cases}
\end{equation}
The error matrix
satisfies the jump relation
\[
    \mathcal M_{b,+}^{\mathrm{err}}(y)
    = \mathcal M_{b,-}^{\mathrm{err}}(y)\,
      \mathcal J_{b}^{\mathrm{err}}(y),
\]
where
\begin{equation}
\label{eq:phi3-error-jumps}
    \mathcal J_{b}^{\mathrm{err}}(y)
    =
    \begin{cases}
        \mathcal M_{b}^{(\infty)}(y)
        \bigl(\mathcal M_{b}^{(-1)}(y)\bigr)^{-1},
        & y\in\partial U^{(-1)},\\[6pt]
        \mathcal M_{b}^{(\infty)}(y)
        \bigl(\mathcal M_{b}^{(y_0)}(y)\bigr)^{-1},
        & y\in\partial U^{(y_0)},\\[6pt]
        \mathcal M_{b}^{(\infty)}(y)
        \bigl(\mathcal M_{b}^{(1)}(y)\bigr)^{-1},
        & y\in\partial U^{(1)},\\[6pt]
        \mathcal M_{b,-}^{(\infty)}(y)\,
        J_{\Phi^{(3)}}(y)\,
        \bigl(\mathcal M_{b,+}^{(\infty)}(y)\bigr)^{-1},
        & y \in \Gamma_b \setminus
\operatorname{cl}\bigl(U^{(-1)} \cup U^{(y_0)} \cup U^{(1)}\bigr).
    \end{cases}
\end{equation}
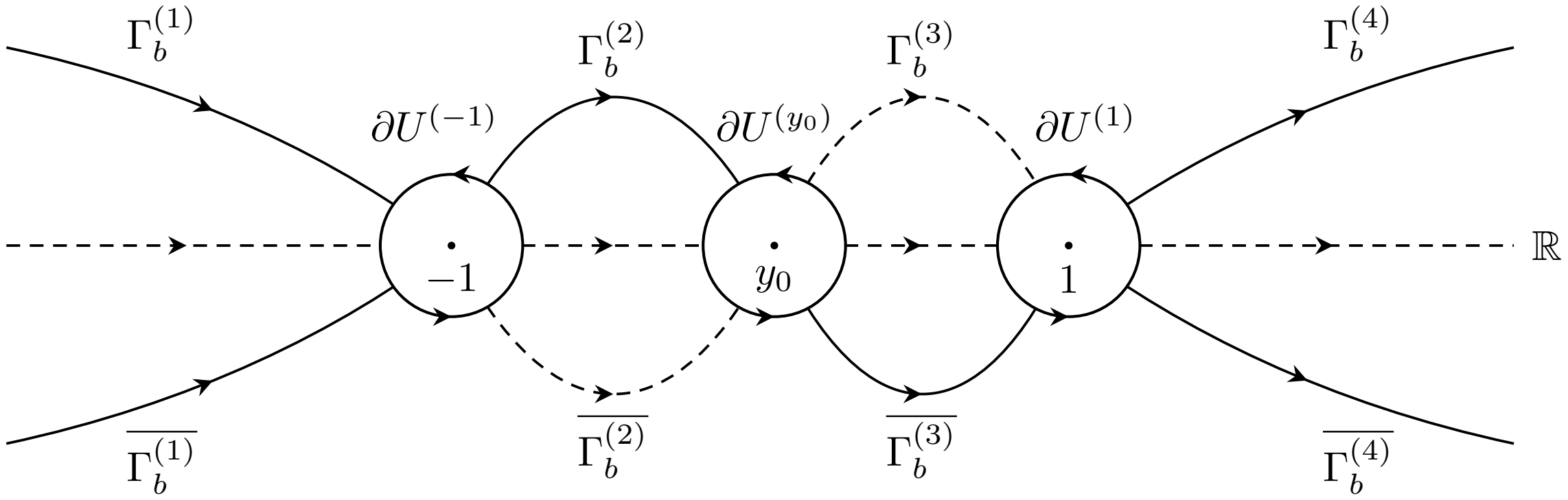
\begin{figure}[htbp]
\centering
\resizebox{0.94\linewidth}{!}{%
\begin{tikzpicture}[
    x=1cm,y=1cm,line width=.62pt,line join=round,
    flow/.style={postaction={decorate},
       decoration={markings,mark=at position #1 with
       {\arrow{Stealth[length=4.4pt,width=4.4pt]}}}},
    trivial/.style={dash pattern=on 3.3pt off 2.3pt},
    ring/.style={line width=.68pt,postaction={decorate},
       decoration={markings,
       mark=at position .25 with {\arrow{Stealth[length=4.4pt,width=4.4pt]}},
       mark=at position .75 with {\arrow{Stealth[length=4.4pt,width=4.4pt]}}}},
    every node/.style={inner sep=1pt}]
  \draw[trivial,flow=.405] (-6.35,0) -- (-2.60,0);
  \draw[trivial,flow=.50]  (-2.60,0) -- (0.12,0);
  \draw[trivial,flow=.50]  (0.12,0) -- (2.60,0);
  \draw[trivial,flow=.595] (2.60,0) -- (6.35,0);
  \node[right=3pt] at (6.35,0) {$\mathbb R$};

  \draw[flow=.44] (-6.35,1.67) .. controls (-4.80,1.34) and (-3.53,.72) .. (-2.60,0);
  \draw[flow=.44] (-6.35,-1.67) .. controls (-4.80,-1.34) and (-3.53,-.72) .. (-2.60,0);
  \draw[flow=.56] (2.60,0) .. controls (3.55,.72) and (4.80,1.34) .. (6.35,1.67);
  \draw[flow=.56] (2.60,0) .. controls (3.55,-.72) and (4.80,-1.34) .. (6.35,-1.67);

  \draw[flow=.50] (-2.60,0) .. controls (-1.76,1.67) and (-.70,1.67) .. (.12,0);
  \draw[trivial,flow=.50] (-2.60,0) .. controls (-1.76,-1.67) and (-.70,-1.67) .. (.12,0);
  \draw[trivial,flow=.50] (.12,0) .. controls (.88,1.67) and (1.86,1.67) .. (2.60,0);
  \draw[flow=.50] (.12,0) .. controls (.88,-1.67) and (1.86,-1.67) .. (2.60,0);

  \def\diskradius{.60}
  \foreach \xc/\centername in {-2.60/{-1},.12/{y_0},2.60/{1}}{
    \begin{scope}[shift={(\xc,0)}]
      \fill[white] (0,0) circle[radius=\diskradius cm];
      \draw[ring] (\diskradius,0) arc[start angle=0,end angle=360,radius=\diskradius cm];
      \fill (0,0) circle[radius=.92pt];
      \node at (0,-.285) {$\centername$};
      \node at ({.055*\xc},1.04) {$\partial U^{(\centername)}$};
    \end{scope}
  }
  \foreach \xc/\indexname in {-5.04/1,-1.24/2,1.36/3,5.04/4}{
    \pgfmathsetmacro{\extraheight}{abs(\xc)>4 ? .17 : .04}
    \node at (\xc,{1.62+\extraheight}) {$\Gamma_b^{(\indexname)}$};
    \node at (\xc,{-1.65-\extraheight}) {$\overline{\Gamma_b^{(\indexname)}}$};
  }
\end{tikzpicture}%
}
\caption{The error contour \(\Gamma_b^{\mathrm{err}}\) in the \(y\)-plane.}
\label{fig:phi3-error-contour}
\end{figure}

For each $p\in\{1,2,\infty\}$, by using \eqref{eq:piv-airy-matching} and \eqref{eq:piv-infity-matching}, we can get
\begin{align}
\bigl\|\mathcal J_{b}^{\mathrm{err}}-I
\bigr\|_{L^p(\partial U^{(-1)}\cup\partial U^{(1)})}
\le \frac{C}{\nu},\qquad
\bigl\|\mathcal J_{b}^{\mathrm{err}}-I
\bigr\|_{L^p(\partial U^{(y_0)})}
\le C e^{-\pi\nu/2}.
\label{eq:J-loc-err-center}
\end{align}

On the lens  outside the three disks, the exponential
decay of the jumps gives
\begin{equation}
\label{eq:J-loc-err-lenses}
\bigl\|\mathcal J_{b}^{\mathrm{err}} - I\bigr\|_{
  L^p\Bigl(\Gamma_b \setminus
  \operatorname{cl}\bigl(U^{(-1)} \cup U^{(y_0)} \cup U^{(1)}\bigr)\Bigr)}
\le C e^{-c\nu}.
\end{equation}
Combining these estimates, we obtain
\begin{equation}
\bigl\|\mathcal J_{b}^{\mathrm{err}}-I
\bigr\|_{L^p(\Gamma_b^{\mathrm{err}})}
\le \frac{C}{\nu},
\qquad \nu\to\infty,
\label{eq:J-loc-err-Lp}
\end{equation}
uniformly for $s$ in a fixed compact subset of
$e^{-\pi i/4}\mathbb R$.

Set \(\mu=\mathcal M_{b,-}^{\mathrm{err}}\) on
\(\Gamma_b^{\mathrm{err}}\). 
By the small-norm RH theorem and \eqref{eq:J-loc-err-Lp}, we have
\[
    \|\mu-I\|_{L^2}\le \frac{C}{\nu}.
\]
The Cauchy representation gives
\[
    \mathcal M_b^{\mathrm{err}}(y)
    = I+\frac{1}{2\pi i}
      \int_{\Gamma_b^{\mathrm{err}}}
      \frac{\mu(\xi)\bigl(\mathcal J_b^{\mathrm{err}}(\xi)-I\bigr)}
           {\xi-y}\,d\xi,
    \qquad y\in\mathbb C\setminus\Gamma_b^{\mathrm{err}}.
\]
Since
\[
    \bigl\|\mu(\mathcal J_b^{\mathrm{err}}-I)\bigr\|_{L^1}
    \le
    \bigl\|\mathcal J_b^{\mathrm{err}}-I\bigr\|_{L^1}
    +\|\mu-I\|_{L^2}
     \bigl\|\mathcal J_b^{\mathrm{err}}-I\bigr\|_{L^2}
    \le \frac{C}{\nu},
\]
it follows that, for every fixed \(\delta>0\),
\[
    \mathcal M_b^{\mathrm{err}}(y)
    = I+O_\delta(\nu^{-1}),
    \qquad \nu\to\infty,
\]
uniformly for \(\operatorname{dist}(y,\Gamma_b^{\mathrm{err}})
\ge\delta\).
The coefficient of \(y^{-1}\) in the expansion at infinity satisfies
\[
    \mathcal M_{b,1}^{\mathrm{err}}
    = -\frac{1}{2\pi i}
      \int_{\Gamma_b^{\mathrm{err}}}
      \mu(\xi)\bigl(\mathcal J_b^{\mathrm{err}}(\xi)-I\bigr)\,d\xi
    = O(\nu^{-1}).
\]

Comparing the coefficients of $1/y$ at infinity and using
$\mathcal M_{b,1}^{\mathrm{err}}=O(\nu^{-1})$, it follows that
\begin{equation}
\Phi_1^{(3)}
=
\mathcal M_{b,1}^{(\infty)}
+
\mathcal M_{b,1}^{\mathrm{err}}
=
\mathcal M_{b,1}^{(\infty)}
+O(\nu^{-1}),
\qquad \nu\to\infty.
\label{eq:phi3-first-coefficient}
\end{equation}

\begin{lem}
\label{lem:piv-model-estimates}
The following estimates hold uniformly for all sufficiently
large $\nu$. 

\begin{enumerate}[label=(\arabic*),font=\normalfont,leftmargin=*]

\item
On the circle $|y-y_0|=\rho/2$, we have
\begin{align}
  \bigl\|\Phi^{(3)}(y)\bigr\|
  +\bigl\|\Phi^{(3)}(y)^{-1}\bigr\|
  &\le C,
  \label{eq:phi3-inner-circle-bound}\\
  \bigl\|\Phi^{(2)}(w(y))\bigr\|
  +\bigl\|\Phi^{(2)}(w(y))^{-1}\bigr\|
  &\le C e^{|\Re g_b(y)|}
   \le C e^{3\pi\nu/4}.
  \label{eq:phi2-inner-circle-bound}
\end{align}

\item
For $i\in\{-1,1\}$, set $r=|y-i|$. Then
\begin{align}
  \bigl\|\Phi^{(3)}(y)\bigr\|
  +\bigl\|\Phi^{(3)}(y)^{-1}\bigr\|
  &\le C\bigl(r+\nu^{-2/3}\bigr)^{-1/4},
  \qquad 0<r\le\rho/2.\\
  \bigl\|
    \mathcal M_{b}^{(\infty)}(y)^{-1}
    \Phi^{(3)}(y)-I
  \bigr\|
  &\le \frac{C}{\nu r^{3/2}},\qquad \nu^{-2/3}\le r\le\rho/2
  \label{eq:phi3-airy-relative-bound}
\end{align}

\item
For $|y|\ge2$, we have
\begin{equation}
  \bigl\|
    \mathcal M_{b}^{(\infty)}(y)^{-1}
    \Phi^{(3)}(y)-I
  \bigr\|
  \le \frac{C}{\nu |y|}.
  \label{eq:phi3-far-field-bound}
\end{equation}
\item For $|y|\leq 2$ and
$\min\{|y+1|,|y-1|,|y-y_0|\}\geq \rho/2$,
we have
\[
  \bigl\|
    \mathcal M_{b}^{(\infty)}(y)^{-1}
    \Phi^{(3)}(y)-I
  \bigr\|
  \leq \frac{C_\rho}{\nu}.
\]
In particular,
\[
  \|\Phi^{(3)}(y)\|
  +\|\Phi^{(3)}(y)^{-1}\|
  \leq C_\rho.
\]

\end{enumerate}
\end{lem}

\begin{proof}
The Cauchy representation of the error
matrix therefore gives
\[
  \mathcal M_{b}^{\mathrm{err}}(y)
  =I+O(\nu^{-1})
\]
uniformly in these disks.

\smallskip
\noindent
\textup{(1)}
On $|y-y_0|=\rho/2$, the matrix
$\left.\mathcal M_{b}^{(\infty)}(y)
\right|_{\alpha=1/4}$ and its inverse are uniformly bounded.
For $\rho$ sufficiently small, the phase satisfies
\[
\begin{aligned}
    -\frac{3\pi\nu}{4}
    &\le \Re g_b(y) \le -\frac{\pi\nu}{4},
    && \Im y>0, \\[4pt]
    \frac{\pi\nu}{4}
    &\le \Re g_b(y) \le \frac{3\pi\nu}{4},
    && \Im y<0.
\end{aligned}
\]
Since $s_1+\mathrm{i}=O(e^{-2\pi\nu})$,  the local parametrix at $y_0$ gives
\[
  \mathcal M_{b}^{(y_0)}(y)
  =
  \left.\mathcal M_{b}^{(\infty)}(y)
  \right|_{\alpha=1/4}
  \bigl(I+O(e^{-c\nu})\bigr).
\] Hence \eqref{eq:phi3-inner-circle-bound}
follows from
\[
  \Phi^{(3)}(y)
  =\mathcal M_{b}^{\mathrm{err}}(y)
   \mathcal M_{b}^{(y_0)}(y).
\]
Using
\[
  \bigl\|e^{\pm g_b(y)\sigma_3}\bigr\|
  =
  \left(e^{2\Re g_b(y)}+e^{-2\Re g_b(y)}\right)^{1/2}
  \le \sqrt{2}\,e^{|\Re g_b(y)|},
\]
we prove \eqref{eq:phi2-inner-circle-bound}.

\smallskip
\noindent
\textup{(2)}
 For $|y-1|\le \rho/2$, the maximum principle gives
\begin{equation}
\label{eq:airy-right-prefactor-bound}
\begin{aligned}
\bigl\|\mathcal H^{(1)}(y)\bigr\|
 +\bigl\|\mathcal H^{(1)}(y)^{-1}\bigr\|
&\le
 \sup_{|\xi-1|=\rho/2}
 \Bigl[
 \Bigl\|
     \mathcal M_b^{(\infty)}(\xi)\,
     e^{i\phi\sigma_3}
     \bigl(-s_1^{-1}\bigr)^{\sigma_3/2}
     C_A^{-1}
     \bigl(\zeta^{(1)}(\xi)\bigr)^{\sigma_3/4}
 \Bigr\|\\
&\hspace{5.5em}
 +\Bigl\|
     \bigl(\zeta^{(1)}(\xi)\bigr)^{-\sigma_3/4}
     C_A
     \bigl(-s_1^{-1}\bigr)^{-\sigma_3/2}
     e^{-i\phi\sigma_3}
     \bigl(\mathcal M_b^{(\infty)}(\xi)\bigr)^{-1}
 \Bigr\|
 \Bigr]\\
&\quad\le
 C\sup_{|\xi-1|=\rho/2}
 \Bigl(
     |\zeta^{(1)}(\xi)|^{1/4}
     +|\zeta^{(1)}(\xi)|^{-1/4}
 \Bigr)\\
&\quad\le C\bigl(\nu^{1/6}+\nu^{-1/6}\bigr)
 \le C\nu^{1/6}.
\end{aligned}
\end{equation}
 For $0<r\le\nu^{-2/3}$,
\eqref{eq:airy-coordinate-expansions} gives
\[
    |\zeta^{(i)}(y)|\le C\nu^{2/3}r\le C.
\]
Hence the Airy matrix and its inverse are uniformly bounded.
Using the uniform bounds for the error matrix, the constant
diagonal factors and their inverses, we obtain
\begin{equation}
\label{eq:phi3-airy-inner-bound}
\begin{aligned}
\bigl\|\Phi^{(3)}(y)\bigr\|
 +\bigl\|\Phi^{(3)}(y)^{-1}\bigr\|
&=
 \bigl\|\mathcal M_b^{\mathrm{err}}(y)\,
        \mathcal M_b^{(i)}(y)\bigr\|
 +\bigl\|\mathcal M_b^{(i)}(y)^{-1}\,
         \mathcal M_b^{\mathrm{err}}(y)^{-1}\bigr\|\\
&\quad\le
 C\Bigl(
     \bigl\|\mathcal M_b^{(i)}(y)\bigr\|
     +\bigl\|\mathcal M_b^{(i)}(y)^{-1}\bigr\|
 \Bigr)\\
&\quad\le
 C\Bigl[
     \bigl\|\mathcal H^{(i)}(y)\bigr\|\,
     \bigl\|\mathcal M^{(\mathrm{Ai})}
             \bigl(\zeta^{(i)}(y)\bigr)\bigr\|
     +\bigl\|\mathcal M^{(\mathrm{Ai})}
              \bigl(\zeta^{(i)}(y)\bigr)^{-1}\bigr\|\,
      \bigl\|\mathcal H^{(i)}(y)^{-1}\bigr\|
 \Bigr]\\
&\quad\le
 C\Bigl(
     \bigl\|\mathcal H^{(i)}(y)\bigr\|
     +\bigl\|\mathcal H^{(i)}(y)^{-1}\bigr\|
 \Bigr)
 \le C\nu^{1/6}.
\end{aligned}
\end{equation}

Now let $\nu^{-2/3}\le r\le\rho/2$. The normalized Airy
expansion gives
\[
  \mathcal M_{b}^{(\infty)}(y)^{-1}
  \mathcal M_{b}^{(i)}(y)
  =I+O\!\left(\frac{1}{\nu r^{3/2}}\right).
\]
 Since
\[
  \bigl\|\mathcal M_{b}^{(\infty)}(y)\bigr\|
  +\bigl\|\mathcal M_{b}^{(\infty)}(y)^{-1}\bigr\|
  \le Cr^{-1/4},
\]
we obtain 
\begin{equation}
\label{eq:phi3-airy-relative-error}
\begin{aligned}
\Bigl\|
    \bigl(\mathcal M_b^{(\infty)}\bigr)^{-1}\Phi^{(3)}-I
 \Bigr\|
&=
 \Bigl\|
    \Bigl[I+
        \bigl(\mathcal M_b^{(\infty)}\bigr)^{-1}
        \bigl(\mathcal M_b^{\mathrm{err}}-I\bigr)
        \mathcal M_b^{(\infty)}
    \Bigr]
    \Bigl[
        \bigl(\mathcal M_b^{(\infty)}\bigr)^{-1}
        \mathcal M_b^{(i)}
    \Bigr]-I
 \Bigr\|\\
&\quad\le
 \Bigl\|
    \bigl(\mathcal M_b^{(\infty)}\bigr)^{-1}
    \mathcal M_b^{(i)}-I
 \Bigr\|\\
&\qquad+
 \Bigl\|\bigl(\mathcal M_b^{(\infty)}\bigr)^{-1}\Bigr\|\,
 \bigl\|\mathcal M_b^{\mathrm{err}}-I\bigr\|\,
 \bigl\|\mathcal M_b^{(\infty)}\bigr\|\,
 \Bigl\|
    \bigl(\mathcal M_b^{(\infty)}\bigr)^{-1}
    \mathcal M_b^{(i)}
 \Bigr\|\\
&\quad\le
 \frac{C}{\nu r^{3/2}}
 + C\,r^{-1/4}\nu^{-1}r^{-1/4}
   \left(1+\frac{1}{\nu r^{3/2}}\right)\\
&\quad\le
 \frac{C}{\nu r^{3/2}}+\frac{C}{\nu r^{1/2}}
 \le \frac{C}{\nu r^{3/2}}.
\end{aligned}
\end{equation}

\smallskip
\noindent
\textup{(3)}\enspace
For $|y|\geq 2$, following the contour deformation
argument in~\cite[proof of Corollary~7.9]{Deift1999},
we remove the identity jumps and suitably deform
the jump contour within the regions of exponential
decay so that
\[
    \operatorname{dist}(y,\Gamma_b^{\mathrm{err}})
    \geq c|y|,
\]
where $c>0$ is independent of $y$ and $\nu$. It follows that
\[
\begin{aligned}
    \bigl\|\mathcal M_b^{\mathrm{err}}(y)-I\bigr\|
    &\leq
    \frac{C}{|y|}
    \bigl\|\mu(\mathcal J_b^{\mathrm{err}}-I)
    \bigr\|_{L^1(\Gamma_b^{\mathrm{err}})}
    \\
    &\leq \frac{C}{\nu|y|}.
\end{aligned}
\]
Since $\mathcal M_b^{(\infty)}(y)$ and its inverse
are uniformly bounded for $|y|\geq 2$,
and restoring the original contour introduces
only a factor of the form
$I+O(e^{-c\nu|y|^2})$,
the desired estimate follows.

\par\smallskip\noindent
\textup{(4)}\enspace
For $|y|\leq 2$ and
$\min\{|y+1|,|y-1|,|y-y_0|\}\geq\rho/2$,
the same contour deformation argument as in
part~(3) allows us to assume that
\[
    \operatorname{dist}(y,\Gamma_b^{\mathrm{err}})
    \geq c_\rho>0.
\]
Thus, the Cauchy representation gives
\[
\begin{aligned}
    \bigl\|\mathcal M_b^{\mathrm{err}}(y)-I\bigr\|
    &\leq C_\rho
    \bigl\|\mu(\mathcal J_b^{\mathrm{err}}-I)
    \bigr\|_{L^1(\Gamma_b^{\mathrm{err}})}
    \\
    &\leq C_\rho\Bigl(
    \|\mathcal J_b^{\mathrm{err}}-I\|_{L^1}
    +\|\mu-I\|_{L^2}
    \|\mathcal J_b^{\mathrm{err}}-I\|_{L^2}
    \Bigr)
    \\
    &\leq C_\rho
    \left(\frac{1}{\nu}+\frac{1}{\nu^2}\right)
    \leq\frac{C_\rho}{\nu}.
\end{aligned}
\]
It follows that
\begin{equation}
\label{eq:phi3-left-interval-error}
\begin{aligned}
    \Bigl\|
    \bigl(\mathcal M_b^{(\infty)}(y)\bigr)^{-1}
    \Phi^{(3)}(y)-I
    \Bigr\|
    &\leq C_\rho
    \|\mathcal M_b^{\mathrm{err}}(y)-I\|
    +O(e^{-c_\rho\nu})
    \\
    &\leq\frac{C_\rho}{\nu}.
\end{aligned}
\end{equation}
and
\[
    \|\Phi^{(3)}(y)\|
    +\|\Phi^{(3)}(y)^{-1}\|
    \leq C_\rho.
\]

\end{proof}

\subsection{ reconstruction of the Painlev\'e IV solution}\

To determine the large-$\nu$ asymptotics of $u(s;\nu)$, we express
it in terms of the residue of the spectral equation at the origin
and the first coefficient in the expansion of $\Phi$ at infinity.
By the expression for $A$ in \eqref{eq:piv-lax-matrices}
and the identity $y_L=-2(\Phi_1)_{12}$, we obtain
\begin{equation}
\label{eq:piv-reconstruction}
    u(s;\nu)
    =\frac{
        \displaystyle\operatorname*{Res}_{w=0}
        \bigl[(\partial_w\Phi)\Phi^{-1}\bigr]_{12}
    }{(\Phi_1)_{12}},
    \qquad (\Phi_1)_{12}\ne0.
\end{equation}
Since
\[
    \frac{e^{-\pi i/4}}{\sqrt{2}}\,w(y)
    = e^{-\pi i/4}\sqrt{2\nu}\,(y-y_0),
\]
in each region where $G(w(y))$ and $\mathcal T_b(y)$ are constant,
we have
\begin{equation}
\label{eq:piv-log-derivative}
(\partial_w\Phi)\Phi^{-1}
=
\frac{e^{\pi i/4}}{\sqrt{2\nu}}\,
e^{\pi\nu\sigma_3/4}
\Bigl[
    \partial_y\!\bigl(\Phi^{(3)}(y)e^{g_b(y)\sigma_3}\bigr)
    \bigl(\Phi^{(3)}(y)e^{g_b(y)\sigma_3}\bigr)^{-1}
\Bigr]
e^{-\pi\nu\sigma_3/4}.
\end{equation}
Taking the residue and then the $(1,2)$ entry gives
\begin{equation}
\label{eq:piv-residue-transform}
\begin{aligned}
\operatorname*{Res}_{w=0}
 \bigl[(\partial_w\Phi)\Phi^{-1}\bigr]_{12}=
 e^{\pi\nu/2}\operatorname*{Res}_{y=y_0}
 \Bigl[
    \partial_y\Bigl(\Phi^{(3)}(y)e^{g_b(y)\sigma_3}\Bigr)
    \Bigl(\Phi^{(3)}(y)e^{g_b(y)\sigma_3}\Bigr)^{-1}
 \Bigr]_{12}.
\end{aligned}
\end{equation}

Comparing the $(1,2)$ entries of the first coefficients
in the expansions of $\Phi$ and $\Phi^{(3)}$ at infinity, we have
\[
    (\Phi_1)_{12}
    = e^{\pi\nu/2}e^{-\pi i/4}\sqrt{2\nu}\,
      \bigl(\Phi_1^{(3)}\bigr)_{12}.
\]
Substituting this identity and \eqref{eq:piv-residue-transform}
into \eqref{eq:piv-reconstruction}, it follows that
\begin{equation}
\label{eq:piv-reconstruction-phi3}
    u(s;\nu)
    = \frac{e^{\pi i/4}}{\sqrt{2\nu}}\,
      \frac{
        \displaystyle\operatorname*{Res}_{y=y_0}
        \Bigl[
            \partial_y\Bigl(\Phi^{(3)}(y)e^{g_b(y)\sigma_3}\Bigr)
            \Bigl(\Phi^{(3)}(y)e^{g_b(y)\sigma_3}\Bigr)^{-1}
        \Bigr]_{12}
      }{\bigl(\Phi_1^{(3)}\bigr)_{12}}.
\end{equation}

We first evaluate the denominator. Since
\[
    \frac{i}{2}\bigl(\beta(y)-\beta(y)^{-1}\bigr)
    = -\frac{i}{2y}+O(y^{-2}),
    \qquad y\to\infty,
\]
the  outer model and the error estimate at infinity give
\begin{equation}
\label{eq:piv-phi3-denominator}
\begin{aligned}
    \bigl(\Phi_1^{(3)}\bigr)_{12}
    = \bigl(\mathcal M_{b,1}^{(\infty)}\bigr)_{12}
       +O(\nu^{-1})
    = -\frac{i}{2}e^{2i\phi}D_\infty^{-2\alpha(\nu)}
       +O(\nu^{-1}),
    \qquad \nu\to\infty.
\end{aligned}
\end{equation}

To evaluate the numerator in \eqref{eq:piv-reconstruction-phi3},
we approach $y_0$ from the upper half-plane. Since the upper
branch of $D(y)$ has a simple zero at $y_0$, we have
\[
    \operatorname*{Res}_{y=y_0}
    \left[
        \bigl(\partial_y D(y)^{\sigma_3/4}\bigr)
        D(y)^{-\sigma_3/4}
    \right]
    = \frac{\sigma_3}{4}.
\]
Conjugating this residue by the analytic prefactor and using
\[
    -\frac{i}{2}
    \bigl(\beta_+(y_0)^2-\beta_+(y_0)^{-2}\bigr)
    = \frac{1}{\sqrt{1-y_0^2}},
    \qquad
    \mathcal M_b^{\mathrm{err}}(y_0)=I+O(\nu^{-1}),
\]
we obtain
\begin{equation}
\label{eq:piv-phi3-numerator}
\begin{aligned}
\operatorname*{Res}_{y=y_0}
 \Bigl[
     \partial_y\Bigl(\Phi^{(3)}(y)e^{g_b(y)\sigma_3}\Bigr)
     \Bigl(\Phi^{(3)}(y)e^{g_b(y)\sigma_3}\Bigr)^{-1}
 \Bigr]_{12}=
 \frac{e^{2i\phi}D_\infty^{-1/2}}{4\sqrt{1-y_0^2}}
 +O(\nu^{-1}).
\end{aligned}
\end{equation}

Substituting \eqref{eq:piv-phi3-denominator} and
\eqref{eq:piv-phi3-numerator} into \eqref{eq:piv-reconstruction-phi3}
and using
$y_0=O(\nu^{-1/2})$ and $\alpha(\nu)=\tfrac14+O(e^{-2\pi\nu})$,
we have

\begin{equation}
\label{eq:piv-large-nu}
u(s;\nu)
    = \frac{-1+i}{4\sqrt{\nu}}\,
      \frac{D_\infty^{\,2\alpha(\nu)-1/2}}{\sqrt{1-y_0^2}}
      +O(\nu^{-3/2})
=\frac{-1+i}{4\sqrt{\nu}}+O(\nu^{-3/2}),
    \qquad \nu\to\infty,
\end{equation}
uniformly for $s$ in a fixed compact subset of $e^{-\pi i/4}\mathbb R$.

\begin{rmk}
For bounded $s$, the leading term
$u_0=(-1+i)/(4\sqrt{\nu})$ in \eqref{eq:piv-large-nu} satisfies the dominant balance
in the fourth Painlev\'e equation. Indeed, the two terms of order
$\sqrt{\nu}$ cancel:
\[
4i\nu u_0-\frac{1}{2u_0}
=-(1+i)\sqrt{\nu}+(1+i)\sqrt{\nu}=0.
\]
\end{rmk}

\section{Asymptotic analysis in region $\mathcal{T}_{\mathrm{I}}$}\
In this section, we derive the long-time asymptotics of $q(x,t)$
uniformly in the transition region
\[
    \mathcal T_{\mathrm{I}}
    =\left\{(x,t):
    \bigl|x-(6q_l^2-12q_r^2)t\bigr|
    \leq B\sqrt{t}\right\},
\]
where $B>0$ is an arbitrary fixed constant.
In this region, the stationary points approach the spectral endpoints
$\pm q_r$ within a distance of $O(t^{-1/2})$. We use the Painlev\'e~IV
model from the preceding section to construct local parametrices near
these endpoints and determine the leading correction to the background
value $q_l$.
\subsection{The opening of lenses}\

Let \(z_l>0\) be the stationary point determined by
\[
z_l^2:=\frac{q_l^2}{2}-\frac{x}{12t}.
\]
Define the  phase function by
\begin{equation}
\label{eq:physical-gl}
g_l(z)=
\left(4z^2+\frac{x}{t}+2q_l^2\right)\mathcal R_l(z).
\end{equation}
with $\mathcal R_l(z):=\sqrt{z^2-q_l^2}\sim z$ as $z\to\infty$.
As $z \to q_r$, the phase function $g_l$ admits the expansion
\begin{equation}
\begin{aligned}
g_l(z)-g_l(q_r)
=
\frac{12q_r(q_r^2-z_l^2)}{\sqrt{q_r^2-q_l^2}}\,(z-q_r)
+
\left[
  \frac{12q_r^2}{\sqrt{q_r^2-q_l^2}}
  -
  \frac{6q_l^2(q_r^2-z_l^2)}{(q_r^2-q_l^2)^{3/2}}
\right](z-q_r)^2
+ O\!\left(|z-q_r|^3\right).
\end{aligned}
\end{equation}
we introduce the following conformal map:
\begin{equation}
\label{eq:physical-conformal-map}
\begin{aligned}
w(z)=4\sqrt{t}\,\Bigl[
    \bigl(\mathcal R_l(z)-\mathcal R_l(z_l)\bigr)
     \sqrt{\mathcal R_l(z)+2\mathcal R_l(z_l)} 
    -\bigl(\mathcal R_l(q_r)-\mathcal R_l(z_l)\bigr)
     \sqrt{\mathcal R_l(q_r)+2\mathcal R_l(z_l)}
\Bigr].
\end{aligned}
\end{equation}
In this coordinate, the phase satisfies the exact identity
\begin{equation}
-it\bigl[g_l(z)-g_l(q_r)\bigr]
=
-i\left(
  \frac{w(z)^2}{4}
  -\frac{w(z_l)\,w(z)}{2}
\right).
\end{equation}
where $w_\pm$ are  two turning points of
the auxiliary phase $g_b$. Using the local inverse of $w$ near
$q_r$, define the lens vertices $b_\pm$ and the parameter $\nu>0$
by
\begin{equation}
  b_\pm := w^{-1}(w_\pm),
  \qquad
  e^{-2\pi\nu}
  = \frac{1}{a_+(b_-)\,a_-^*(b_-)}.
  \label{eq:lens-vertices-nu}
\end{equation}
\begin{rmk}
    The map \(z\mapsto w(z)\), followed by the rescaling
\[
y(z)=y_0+\frac{w(z)}{2\sqrt{\nu}},
\]
establishes a local conformal map between the physical \(z\)-plane and the \(y\)-plane of the Painlevé IV model. In particular, \(z=q_r\) corresponds to \(w=0\) and hence to \(y=y_0\). This map allows us to express the local jump contours in the model coordinate \(y\).

\end{rmk} 
To transform $\mathcal M$ to a model RH problem, we introduce a scalar function $D_l(z)$ with
\begin{equation}
\label{eq:local-phi2-physical-scalar}
\begin{aligned}
\mathcal D_l(z)=\exp\Bigg\{
\frac{\mathcal R_l(z)}{2\pi i}\Bigg[
\left(\int_{q_l}^{b_-}+\int_{-b_-}^{-q_l}\right)
\frac{\log\!\left[(a_+(u)a_-^*(u))^{-1}\right]}
     {(u-z)\mathcal R_l(u)}\,\mathrm{d}u
-2\pi\nu
\left(\int_{b_-}^{q_r}+\int_{-q_r}^{-b_-}\right)
\frac{\mathrm{d}u}{(u-z)\mathcal R_l(u)}
\Bigg]\Bigg\},
\end{aligned}
\end{equation}
which admits the following proposition immediately.

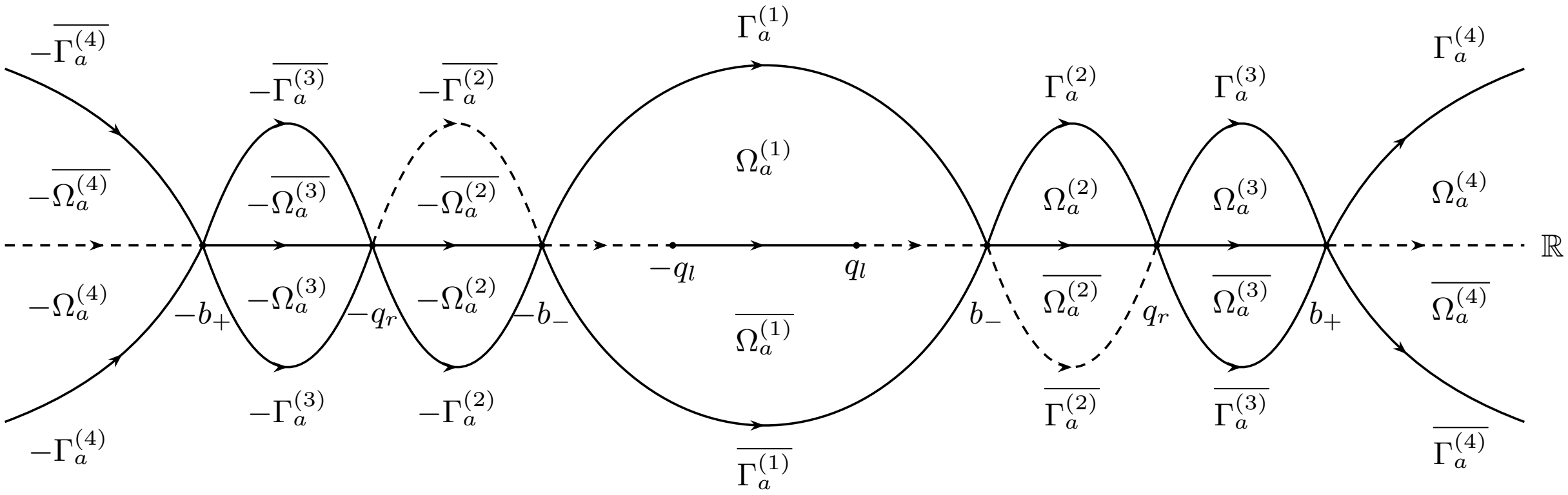
\begin{figure}[htbp]
\centering
\resizebox{\linewidth}{!}{%
\begin{tikzpicture}[
    x=1bp,y=1bp,font=\small,
    every node/.style={inner sep=0pt,outer sep=0pt},
    lip/.style={
        line width=.65bp,
        decoration={markings,mark=at position .5 with
            {\arrow{Stealth[length=4bp,width=2.9bp]}}},
        postaction={decorate}
    },
    idlip/.style={lip,dash pattern=on 2.8bp off 2.2bp}
]

\foreach \xa/\xb in {-215/-159,-63/-26,26/63,159/215}
    \draw[idlip] (\xa,0) -- (\xb,0);

\foreach \xa/\xb in {-159/-111,-111/-63,-26/26,63/111,111/159}
    \draw[lip] (\xa,0) -- (\xb,0);

\node at (223,0) {$\mathbb R$};

\foreach \sgn in {-1,1}{
    \draw[lip] (-215,{50*\sgn})
        .. controls (-191,{41*\sgn}) and (-172,{27*\sgn})
        .. (-159,0);

    \draw[lip] (-63,0)
        .. controls (-37,{68*\sgn}) and (37,{68*\sgn})
        .. (63,0);

    \draw[lip] (159,0)
        .. controls (172,{27*\sgn}) and (191,{41*\sgn})
        .. (215,{50*\sgn});
}

\foreach \xa/\xb/\toplip/\botlip in {
    -159/-111/lip/lip,
    -111/-63/idlip/lip,
    63/111/lip/idlip,
    111/159/lip/lip}{
    \draw[\toplip] (\xa,0)
        .. controls ({\xa+16},46) and ({\xb-16},46)
        .. (\xb,0);

    \draw[\botlip] (\xa,0)
        .. controls ({\xa+16},-46) and ({\xb-16},-46)
        .. (\xb,0);
}

\foreach \xx/\yy/\lab in {
    -159/-20/{-b_+},
    -111/-20/{-q_r},
    -63/-20/{-b_-},
    -26/-7/{-q_l},
    26/-7/{q_l},
    63/-20/{b_-},
    111/-20/{q_r},
    159/-20/{b_+}}{
    \fill (\xx,0) circle[radius=.95bp];
    \node at (\xx,\yy) {$\lab$};
}

\node at (0, 63) {$\Gamma_a^{(1)}$};
\node at (0,-63) {$\overline{\Gamma_a^{(1)}}$};

\node at (0, 25) {$\Omega_a^{(1)}$};
\node at (0,-25) {$\overline{\Omega_a^{(1)}}$};

\foreach \j/\xx/\arcY/\regY in {
    2/87/46/14,
    3/135/46/14,
    4/197/57/16}{

    \node at ( \xx, \arcY)
        {$\Gamma_a^{(\j)}$};
    \node at ( \xx,-\arcY)
        {$\overline{\Gamma_a^{(\j)}}$};
    \node at (-\xx, \arcY)
        {$-\overline{\Gamma_a^{(\j)}}$};
    \node at (-\xx,-\arcY)
        {$-\Gamma_a^{(\j)}$};

    \node at ( \xx, \regY)
        {$\Omega_a^{(\j)}$};
    \node at ( \xx,-\regY)
        {$\overline{\Omega_a^{(\j)}}$};
    \node at (-\xx, \regY)
        {$-\overline{\Omega_a^{(\j)}}$};
    \node at (-\xx,-\regY)
        {$-\Omega_a^{(\j)}$};
}

\end{tikzpicture}%
}
\caption{Jump contour $\Gamma_a$ and the corresponding
lens regions for the RH problem for $\mathcal M_a$
in the $z$-plane when $q_l>0$.
The dashed lines indicate portions of the contour
where the jump matrix is the identity.}
\label{fig:physical-global-lens-contour}
\end{figure}

\begin{prop}\label{prop:Dl-properties}
The function $\mathcal D_l(z)$  has the
following properties.

\begin{enumerate}[label=\textup{(\alph*)}, leftmargin=*, nosep]

\item
$\mathcal D_l(z)$ is holomorphic and nonzero for
$z\in\mathbb C\setminus[-q_r,q_r]$.

\item
$\mathcal D_l(z)$ satisfies the following jump conditions:
\begin{equation}
\left\{
\begin{aligned}
  &\mathcal D_{l,+}(z)
  =
  \mathcal D_{l,-}(z)
  \bigl(a_+(z)a_-^*(z)\bigr)^{-1},
  && z\in(-b_-,-q_l)\cup(q_l,b_-),\\[4pt]
  &\mathcal D_{l,+}(z)
  =e^{-2\pi\nu}\mathcal D_{l,-}(z),
  && z\in(-q_r,-b_-)\cup(b_-,q_r),\\[4pt]
  &\mathcal D_{l,+}(z)\mathcal D_{l,-}(z)
  =1,
  && z\in(-q_l,q_l).
\end{aligned}
\right.
\label{eq:Dl-jump-conditions}
\end{equation}

\item
For $z\in\mathbb C\setminus[-q_r,q_r]$,
$\mathcal D_l(z)$ satisfies the symmetries
\[
  \mathcal D_l(-z)=\frac{1}{\mathcal D_l(z)},
  \qquad
  \overline{\mathcal D_l(\bar z)}
  =\frac{1}{\mathcal D_l(z)}.
\]

\item
$\mathcal D_l(z)=1+O(z^{-1})$ as $z\to\infty$.

\end{enumerate}
\end{prop}
We open the lenses in the $z$-plane as in the analysis
of the Painlev\'e~IV model RH problem in the preceding
section. The resulting jump contour $\Gamma_a$ and
the corresponding lens regions are shown in
Figure~\ref{fig:physical-global-lens-contour}
for $q_l>0$.
We now denote
\begin{equation}
\label{eq:opened-physical-matrix}
\mathcal M_a(z)
=\mathcal M(z)\,
 e^{it[g_l(z)-\theta(z)]\sigma_3}\,
 \mathcal G_l(z)\,
 \mathcal D_l(z)^{-\sigma_3},
\qquad z\in\mathbb C\setminus  \mathbb R,
\end{equation}
where
\begin{equation}
\label{eq:physical-Gl}
\mathcal G_l(z)=
\begin{cases}
\begin{pmatrix}
1 & a_+a_-^* e^{-2it g_l}\\
0 & 1
\end{pmatrix},
& z\in\Omega_a^{(1)},\\[8pt]
\begin{pmatrix}
1 & 0\\
a_+a_-^* e^{2it g_l} & 1
\end{pmatrix},
& z\in\overline{\Omega_a^{(1)}},\\[8pt]
\begin{pmatrix}
1 & 0\\
(a_+a_-^*)^{-1}e^{2it g_l} & 1
\end{pmatrix},
& z\in\Omega_a^{(2)},\\[8pt]
\begin{pmatrix}
1 & 0\\
-\dfrac{1+r^2}{r}\,e^{2it g_l} & 1
\end{pmatrix},
& z\in\Omega_a^{(3)},\\[8pt]
\begin{pmatrix}
1 & 0\\
r^{-1}e^{2it g_l} & 1
\end{pmatrix},
& z\in\overline{\Omega_a^{(3)}},\\[8pt]
\begin{pmatrix}
1 & 0\\
-r e^{2it g_l} & 1
\end{pmatrix},
& z\in \Omega_a^{(4)},\\[8pt]
\begin{pmatrix}
1 & r e^{-2it g_l}\\
0 & 1
\end{pmatrix},
& z\in\overline{\Omega_a^{(4)}},\\[8pt]
I,
& z\in\overline{\Omega_a^{(2)}}
  \ \text{or outside the lenses}.
\end{cases}
\end{equation}
The values of $\mathcal G_l$ in the remaining
lens regions are determined by the symmetry
\[
    \mathcal G_l(-z)
    =\sigma_1\mathcal G_l(z)\sigma_1,
    \qquad
    z\in\Omega_a^{(j)}
    \cup\overline{\Omega_a^{(j)}},
    \quad j=2,3,4.
\]
Then $\mathcal M_a(z)$ satisfies the following
RH problem.

\begin{rhp}
\label{rhp:physical-opened-a}
Find a $2\times 2$ matrix-valued function
$\mathcal M_a(z)$ satisfies the following conditions:

\begin{enumerate}[
  label=(\arabic*),
  font=\normalfont,
  leftmargin=*,
  itemsep=\smallskipamount
]

\item

$\mathcal M_{a}(z)$ is holomorphic in
$\mathbb C\setminus \Gamma_a$, where
\begin{equation}
 \Gamma_a
 =
 \mathbb R\cup
 \bigcup_{j=1}^{4}
 \left(
   \Gamma_a^{(j)}
   \cup\overline{\Gamma_a^{(j)}}
   \cup(-\Gamma_a^{(j)})
   \cup(-\overline{\Gamma_a^{(j)}})
 \right).
 \label{eq:physical-global-contour}
\end{equation}

\item
For $z \in \Gamma_a$, $\mathcal M_{a}(z)$ satisfies the jump condition 
\begin{align*}
    \mathcal M_{a,+}(z)
  = \mathcal M_{a,-}(z)\,\mathcal J_a(z).
\end{align*}
On the real axis, the jump matrix is given by
\begin{equation}
  \mathcal J_a(z)
  =
  \begin{cases}
    I,
    & q_l<|z|<b_- \ \text{or}\ |z|>b_+, \\[6pt]
    \begin{pmatrix}
      0 & -1 \\
      1 & 0
    \end{pmatrix},
    & |z|<q_l, \\[10pt]
    \begin{pmatrix}
      0
      & -\mathcal D_{l,-}\mathcal D_{l,+}\,e^{-2it g_l} \\
      (\mathcal D_{l,-}\mathcal D_{l,+})^{-1}e^{2it g_l}
      & 0
    \end{pmatrix},
    & b_-<|z|<q_r, \\[10pt]
    \begin{pmatrix}
      0 & r(z)\mathcal D_l^{2}e^{-2it g_l} \\
      -r(z)^{-1}\mathcal D_l^{-2}e^{2it g_l} & 0
    \end{pmatrix},
    & q_r<z<b_+, \\[10pt]
    \begin{pmatrix}
      0 & r(-z)^{-1}\mathcal D_l^{2}e^{-2it g_l} \\
      -r(-z)\mathcal D_l^{-2}e^{2it g_l} & 0
    \end{pmatrix},
    & -b_+<z<-q_r.
  \end{cases}
  \label{eq:physical-a-real-jumps}
\end{equation}
On the remaining jump contours, the jump matrix $\mathcal J_a(z)$
is given by
\begin{equation}
\label{eq:physical-lens-jumps}
\mathcal J_a(z)=
\begin{cases}
    \begin{pmatrix}
        1 & -a_+a_-^*\,\mathcal D_l^2 e^{-2it g_l}\\
        0 & 1
    \end{pmatrix},
    & z\in\Gamma_a^{(1)},\\[5pt]
    \begin{pmatrix}
        1 & 0\\
        -(a_+a_-^*)^{-1}\mathcal D_l^{-2}e^{2it g_l} & 1
    \end{pmatrix},
    & z\in\Gamma_a^{(2)},\\[5pt]
    \begin{pmatrix}
        1 & 0\\
        \dfrac{1+r^2}{r}\,\mathcal D_l^{-2}e^{2it g_l} & 1
    \end{pmatrix},
    & z\in\Gamma_a^{(3)},\\[5pt]
    \begin{pmatrix}
        1 & 0\\
        r\,\mathcal D_l^{-2}e^{2it g_l} & 1
    \end{pmatrix},
    & z\in\Gamma_a^{(4)},\\[9pt]
    \begin{pmatrix}
        1 & 0\\
        a_+a_-^*\,\mathcal D_l^{-2}e^{2it g_l} & 1
    \end{pmatrix},
    & z\in\overline{\Gamma_a^{(1)}},\\[5pt]
    I,
    & z\in\overline{\Gamma_a^{(2)}},\\[5pt]
    \begin{pmatrix}
        1 & 0\\
        r^{-1}\mathcal D_l^{-2}e^{2it g_l} & 1
    \end{pmatrix},
    & z\in\overline{\Gamma_a^{(3)}},\\[5pt]
    \begin{pmatrix}
        1 & r\,\mathcal D_l^2 e^{-2it g_l}\\
        0 & 1
    \end{pmatrix},
    & z\in\overline{\Gamma_a^{(4)}}.
\end{cases}
\end{equation}

\item
As $z\to\infty$,
\begin{equation}
\label{eq:physical-lens-infinity}
    \mathcal M_a(z)
    = I+\frac{\mathcal M_{a,1}}{z}+O(z^{-2}).
\end{equation}

\item
As $z\to\pm q_r$,
\begin{equation}
\label{eq:physical-lens-qr-endpoints}
    \|\mathcal M_a(z)\|
    +\|\mathcal M_a(z)^{-1}\|
    = O\!\left(|z\mp q_r|^{-1/4}\right).
\end{equation}
For $z\in\mathbb C\setminus\Gamma_a$,
$\mathcal M_a$ satisfies the symmetry relation
\begin{equation}
\label{eq:physical-lens-symmetry}
    \mathcal M_a(z)=\sigma_1\mathcal M_a(-z)\sigma_1.
\end{equation}

\end{enumerate}
\end{rhp}

\begin{rmk}
We open the lenses in the physical $z$-plane according to the
lens-opening construction used for the Painlev\'e~IV model RH problem
in the preceding section.
\end{rmk}

\subsection{Local parametrix }\

To construct the local parametrix, we
define
\begin{equation}
  C_0(z)
  :=
  \frac{1}{2\pi i}
  \int_{q_l}^{b_-}
  \log\!\left(
    \frac{e^{2\pi\nu}}{a_+(u)a_-^*(u)}
  \right)
  \frac{w'(u)}{w(u)-w(z)}\,du.
\end{equation}
Set
\begin{equation}
\label{eq:physical-D0}
    D_0(z)
    :=
    \mathcal D_l(z)
    \left(\frac{w(z)}{\sqrt{2}}\right)^{-i\nu}
    e^{-it g_l(q_r)-C_0(z)}.
\end{equation}
With \(\rho\) as in the Painlev\'e IV model, let
\begin{align*}
  \mathcal U_l^+
  :=\{z\in\mathbb C:|z-q_r|<\frac{\nu^{7/4}}{w'(q_r)}\},\quad
  \mathcal U_0
  := \left\{z\in\mathcal U_l^+ :
       |y(z)-y_0|<\frac{\rho}{2}\right\}.
\end{align*}
By symmetry, we define the left neighborhood by
\[
    \mathcal U_l^- := -\mathcal U_l^+
    = \left\{z\in\mathbb C :
      |z+q_r| < \frac{\nu^{7/4}}{w'(q_r)}\right\}.
\]

Let $s=-e^{-\pi i/4}w(z_l)/\sqrt{2}$. Recall that
$\Phi^{(2)}$ and $\mathcal T_b$ were defined in the
preceding section by \eqref{eq:piv-real-transformation}
and \eqref{eq:Tb-definition}, respectively.
With the jump contour shown in
Figure~\ref{fig:right-local-contour},
we define the right local parametrix by
\begin{equation}
\begin{aligned}
  P^{(r)}(z)
  =
  \mathcal E_l(z)D_0(z)^{\sigma_3}\mathcal Q_l(z)
  \Phi^{(2)}\bigl(w(z);s,\nu\bigr)
  \begin{cases}
    \mathcal C_l(z)e^{it g_l(z)\sigma_3}\mathcal G_l(z) \mathcal D_l(z)^{-\sigma_3},
      & z\in \mathcal U_0,\\[2pt]
    \mathcal \mathcal T_b(y(z))e^{it g_l(z)\sigma_3} \mathcal D_l(z)^{-\sigma_3},
      & z\in\mathcal U_l^+\setminus \operatorname{cl}(\mathcal U_0),
  \end{cases}
\end{aligned}
\end{equation}
where 
\begin{equation}
\label{eq:zc-physical-gauges}
\mathcal C_l(z)=
\begin{cases}
\begin{pmatrix}
1 & 0\\
r(z)-s_1 & 1
\end{pmatrix},
& \Im z>0,\\[8pt]
\begin{pmatrix}
1 & -s_1^{-1}-r(z)\\
0 & 1
\end{pmatrix},
& \Im z<0.
\end{cases}
\end{equation}
The matrix factor $\mathcal Q_l(z)$, defined in
\eqref{eq:physical-Ql-definition}, is chosen so that
the leading term of the error jump matrix on
$(q_l,b_-)\cap\mathcal U_l^+$ is the identity matrix.

By symmetry, the left local parametrix is given by
\begin{equation}
\label{eq:left-local-phi2}
    P^{(l)}(z)=\sigma_1P^{(r)}(-z)\sigma_1,
    \qquad z\in\mathcal U_l^-.
\end{equation}

\ifdefined\tikzpicture
  \let\endLocalContourFile\relax
\else
  \documentclass[reqno]{amsart}
  \usepackage{amssymb,tikz}
  \usetikzlibrary{arrows.meta,decorations.markings}
  \numberwithin{figure}{section}
  \begin{document}
  \setcounter{section}{5}\setcounter{figure}{1}
  \def\endLocalContourFile{\end{document}}
\fi

\begin{figure}[htbp]
\centering
\begin{tikzpicture}[
  x=1bp,y=1bp, line width=.67bp,
  every node/.style={font=\normalsize,inner sep=0pt},
  unit/.style={dash pattern=on 2.65bp off 2.2bp},
  outer/.style={dash pattern=on 6bp off 3.2bp},
  flow/.style={postaction={decorate},decoration={markings,
    mark=at position #1 with {\arrow{Stealth[length=4.75bp,width=3.4bp]}}}}
]
\coordinate (bm) at (-66,0);
\coordinate (qr) at (0,0);
\coordinate (bp) at (66,0);

\draw[outer,flow=.36] (130,0)
  arc[start angle=0,end angle=360,radius=130bp];
\draw[flow=.42] (28,0)
  arc[start angle=0,end angle=360,radius=28bp];
\node at (92,110) {$\partial\mathcal U_l^+$};
\node at (0,38)   {$\partial \mathcal U_0$};

\draw[unit,flow=.54] (-130,0) -- (bm);
\draw[flow=.32] (bm) -- (qr);
\draw[flow=.75] (qr) -- (bp);
\draw[unit,flow=.54] (bp) -- (130,0);
\node at (139,0) {$\mathbb R$};

\foreach \h in {1,-1}{
  \draw[flow=.52] (-115.107,{60.418*\h})
    .. controls (-94.956,{49.496*\h}) and (-77.225,{29.357*\h}) .. (bm);
  \draw[flow=.52] (bp)
    .. controls (78.895,{26.781*\h}) and (96.083,{44.261*\h})
    .. (117.048,{56.567*\h});
}

\draw[flow=.52] (bm) .. controls (-44,63.25) and (-22,63.25) .. (qr);
\draw[unit,flow=.52] (bm) .. controls (-44,-63.25) and (-22,-63.25) .. (qr);
\draw[flow=.52] (qr) .. controls (22,63.25) and (44,63.25) .. (bp);
\draw[flow=.52] (qr) .. controls (22,-63.25) and (44,-63.25) .. (bp);

\foreach \x/\j in {-84/1,-33/2,33/3,84/4}{
  \node at (\x,61)  {$\Gamma_a^{(\j)}$};
  \node at (\x,-61) {$\overline{\Gamma_a^{(\j)}}$};
}
\foreach \pt/\lab in {bm/b_-,qr/q_r,bp/b_+}{
  \fill (\pt) circle[radius=1.22bp];
  \node at ([yshift=-18bp]\pt) {$\lab$};
}
\end{tikzpicture}
\caption{The jump contour for the right local parametrix \(P^{(r)}\)
near \(q_r\) in the \(z\)-plane. }
\label{fig:right-local-contour}
\end{figure}
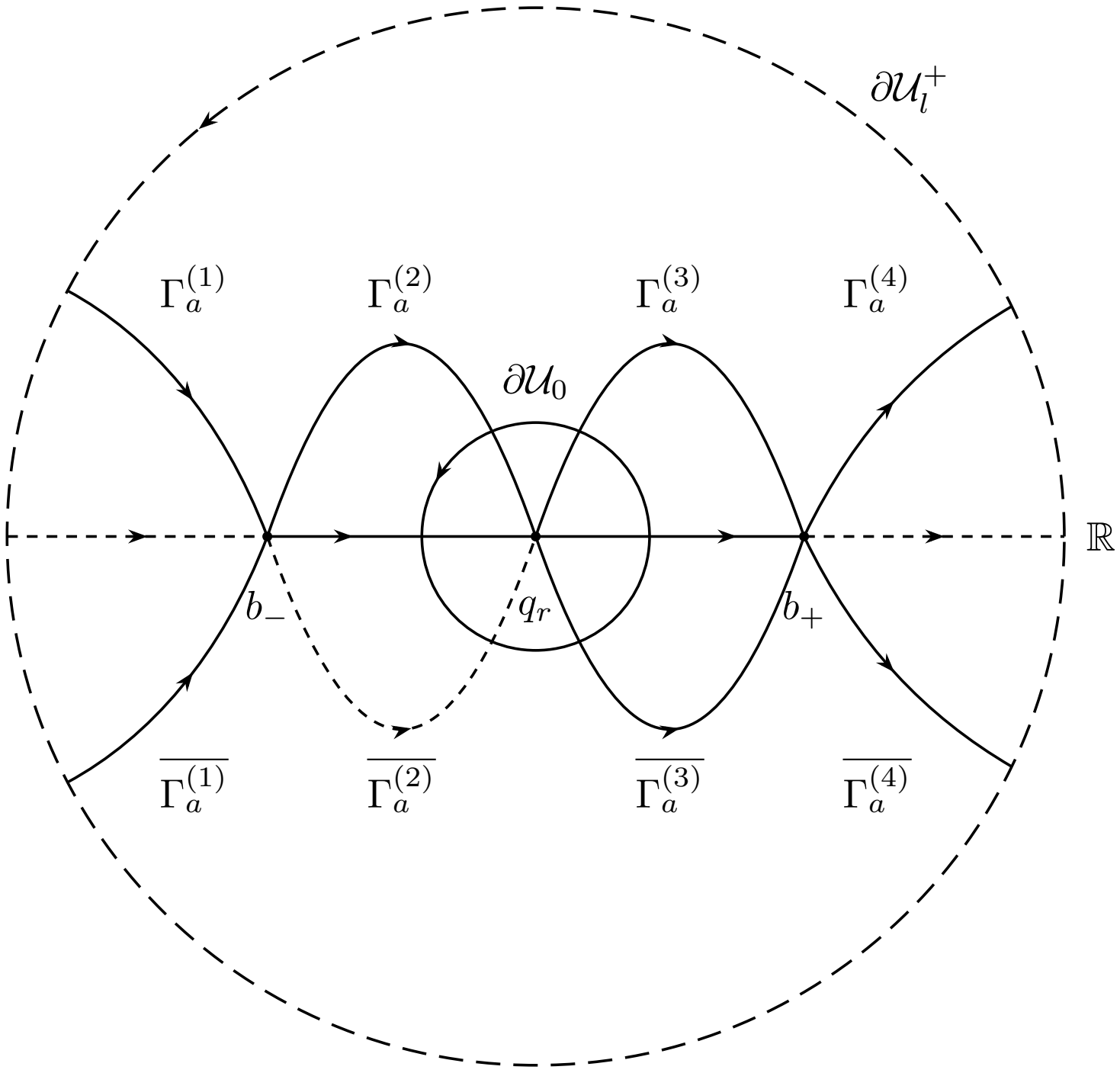
\endLocalContourFile

\begin{rmk}
The scalar factor $D_0$ provides an analytic diagonal prefactor
for the local parametrix $P^{(r)}$. Indeed, 
$(w(z)/\sqrt{2})^{-i\nu}$ and  $e^{-C_0(z)}$
cancel the local jumps of $\mathcal D_l(z)$. Thus $D_0$ is analytic
and nonzero throughout $\mathcal U_l^+$.
In the matching calculation, the factor $e^{-it g_l(q_r)}$ combines
with $e^{it g_l(z)}$ to give $e^{it[g_l(z)-g_l(q_r)]}$, which cancels
the leading oscillatory part of the Painlev\'e~IV exponential $e^{g_b}$
on the matching circle.
\end{rmk}

\subsection{The small-norm RHP  }\

Define the error matrix by
\[
\mathcal{M}_l^{\mathrm{err}}(z)
=
\begin{cases}
\mathcal {M}_a(z)[P^{(r)}(z)]^{-1},
   & z\in\mathcal U_l^+,\\[3pt]
\mathcal {M}_a(z)[P^{(l)}(z)]^{-1},
   & z\in\mathcal U_l^-,\\[3pt]
\mathcal {M}_a(z)\mathcal E_l(z)^{-1},
   & z\notin\operatorname{cl}\bigl(\mathcal U_l^+ \cup \mathcal U_l^-\bigr).
\end{cases}
\]

\begin{rhp}
\label{rhp:physical-error}
The $2\times2$ matrix-valued function
$\mathcal M_l^{\mathrm{err}}(z)$
satisfies the following conditions:
\begin{enumerate}[label=(\arabic*),font=\normalfont,leftmargin=*]

\item
$\mathcal M_l^{\mathrm{err}}$ is analytic in
$\mathbb C\setminus\Gamma_{l}^{err}$, where
\begin{equation}
\label{eq:physical-error-contour}
\begin{aligned}
    \Gamma_l^{\mathrm{err}}
    :=\partial\mathcal \mathcal U_l^+ \cup \partial\mathcal U_l^-
          \cup \partial \mathcal U_0 \cup (-\partial \mathcal U_0) \cup \Gamma_a.
\end{aligned}
\end{equation}
The jump contour $\Gamma_l^{\mathrm{err}}$ for $q_l>0$
is shown in Figure~\ref{fig:physical-error-contour}.
\item
For $z \in \Gamma_l^{\mathrm{err}}$, $\mathcal M_l^{\mathrm{err}}$ satisfies the jump condition
\[
    \mathcal M_{l,+}^{\mathrm{err}}(z)
    = \mathcal M_{l,-}^{\mathrm{err}}(z)\,
      \mathcal J_l^{\mathrm{err}}(z),
\]
where
\begin{equation}
\label{eq:physical-error-jumps}
    \mathcal J_l^{\mathrm{err}}(z)
    =
    \begin{cases}
        P_-^{(r)}(z)\,\mathcal J_a(z)\,
        \bigl[P_+^{(r)}(z)\bigr]^{-1},
        & z\in\Gamma_a\cap\mathcal U_l^+,\\[6pt]
        P_-^{(l)}(z)\,\mathcal J_a(z)\,
        \bigl[P_+^{(l)}(z)\bigr]^{-1},
        & z\in\Gamma_a\cap\mathcal U_l^-,\\[6pt]
        P_{\mathrm{out}}^{(r)}(z)\,
        \bigl[P_{\mathrm{in}}^{(r)}(z)\bigr]^{-1},
        & z\in\partial \mathcal U_0,\\[6pt]
        P_{\mathrm{out}}^{(l)}(z)\,
        \bigl[P_{\mathrm{in}}^{(l)}(z)\bigr]^{-1},
        & z\in-\partial \mathcal U_0,\\[6pt]
        \mathcal E_l(z)\,\bigl[P^{(r)}(z)\bigr]^{-1},
        & z\in\partial\mathcal U_l^+,\\[6pt]
        \mathcal E_l(z)\,\bigl[P^{(l)}(z)\bigr]^{-1},
        & z\in\partial\mathcal U_l^-,\\[6pt]
        \mathcal E_{l,-}(z)\,\mathcal J_a(z)\,
        \bigl[\mathcal E_{l,+}(z)\bigr]^{-1},
        & z\in\Gamma_a\setminus
          \operatorname{cl}\bigl(\mathcal U_l^+\cup\mathcal U_l^-\bigr).
    \end{cases}
\end{equation}
Here $P_{\mathrm{out}}^{(r)}(z)$ and $P_{\mathrm{in}}^{(r)}(z)$
denote the boundary values of $P^{(r)}$ on $\partial \mathcal U_0$ taken from \(\mathcal U_l^+\setminus\operatorname{cl}(\mathcal U_0)\) and $\mathcal U_0$. The same convention applies to $P^{(l)}$ on $-\partial \mathcal U_0$.

\item
As $z\to\infty$,
\[
    \mathcal M_l^{\mathrm{err}}(z)
    = I+\frac{\mathcal M_{l,1}^{\mathrm{err}}}{z}
      +O(z^{-2}).
\]

\item
The singularities of $\mathcal M_l^{\mathrm{err}}$
at $z=\pm q_r$ are removable.

\end{enumerate}
\end{rhp}

\ifdefined\tikzpicture
  \let\endErrorFigure\relax
\else
  \documentclass{amsart}
  \usepackage{amssymb,graphicx,tikz}
  \begin{document}
  \def\endErrorFigure{\end{document}}
\fi
\usetikzlibrary{arrows.meta,decorations.markings}
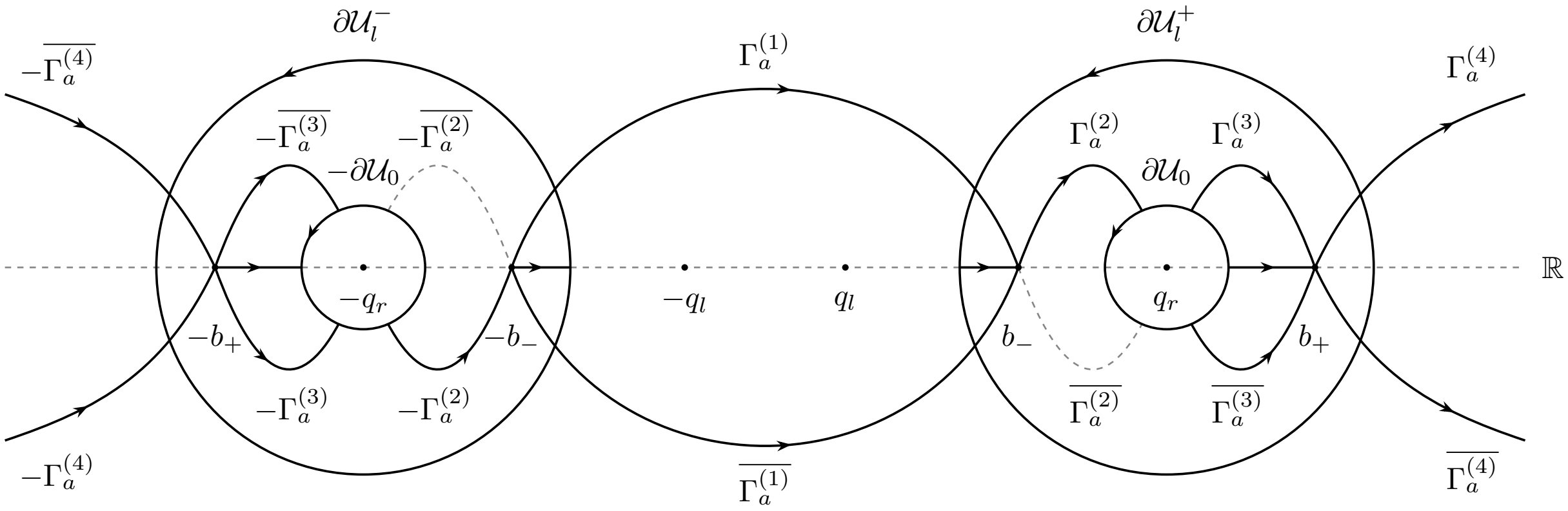
\begin{figure}[htbp]
\centering
\resizebox{\linewidth}{!}{%
\begin{tikzpicture}[x=1bp,y=1bp,line width=.76bp,
  every node/.style={font=\normalsize,inner sep=0pt},
  guide/.style={black!48,line width=.54bp,dash pattern=on 2bp off 2bp},
  flow/.style={postaction={decorate},decoration={markings,
    mark=at position #1 with {\arrow{Stealth[length=4.7bp,width=3.4bp]}}}}]
\draw[guide] (-246,0) -- (-178,0);
\draw[flow=.54] (-178,0) -- (-150,0);
\draw[guide] (-150,0) -- (-82,0);
\draw[flow=.54] (-82,0) -- (-63,0);
\draw[guide] (-63,0) -- (63,0);
\draw[flow=.54] (63,0) -- (82,0);
\draw[guide] (82,0) -- (150,0);
\draw[flow=.54] (150,0) -- (178,0);
\draw[guide] (178,0) -- (246,0);
\draw[flow=.54] (-82,0) .. controls (-54,-77) and (54,-77) .. (82,0);
\node at (0,-70) {$\overline{\Gamma_a^{(1)}}$};
\draw[flow=.54] (-82,0) .. controls (-54,77) and (54,77) .. (82,0);
\node at (0,70) {$\Gamma_a^{(1)}$};
\draw[flow=.32] (-246,-56) .. controls (-216,-46) and (-194,-34) .. (-178,0);
\node at (-229,-66) {$-\Gamma_a^{(4)}$};
\draw[flow=.54] (-178,0) .. controls (-164.666,-36.6679) and (-151.332,-42.7782) .. (-137.999,-18.3309);
\node at (-153,-44.5) {$-\Gamma_a^{(3)}$};
\draw[flow=.54] (-122.001,-18.3309) .. controls (-108.668,-42.7782) and (-95.3338,-36.6679) .. (-82,0);
\node at (-107,-44.5) {$-\Gamma_a^{(2)}$};
\draw[flow=.32] (-246,56) .. controls (-216,46) and (-194,34) .. (-178,0);
\node at (-229,66) {$-\overline{\Gamma_a^{(4)}}$};
\draw[flow=.54] (-178,0) .. controls (-164.666,36.6679) and (-151.332,42.7782) .. (-137.999,18.3309);
\node at (-153,44.5) {$-\overline{\Gamma_a^{(3)}}$};
\draw[guide] (-122.001,18.3309) .. controls (-108.668,42.7782) and (-95.3338,36.6679) .. (-82,0);
\node at (-107,44.5) {$-\overline{\Gamma_a^{(2)}}$};
\draw[flow=0.314751] (-63,0) arc[start angle=0,end angle=360,radius=67bp];
\draw[flow=0.425915] (-110,0) arc[start angle=0,end angle=360,radius=20bp];
\node at (-130,79) {$\partial\mathcal U_l^-$};
\node at (-130,31) {$-\partial \mathcal U_0$};
\fill (-26,0) circle[radius=1.05bp];
\node at (-26,-11) {$-q_l$};
\fill (-82,0) circle[radius=1.05bp];
\node at (-82,-23) {$-b_-$};
\fill (-130,0) circle[radius=1.05bp];
\node at (-130,-11) {$-q_r$};
\fill (-178,0) circle[radius=1.05bp];
\node at (-178,-23) {$-b_+$};
\draw[flow=.73] (178,0) .. controls (194,-34) and (216,-46) .. (246,-56);
\node at (229,-66) {$\overline{\Gamma_a^{(4)}}$};
\draw[guide] (82,0) .. controls (95.3338,-36.6679) and (108.668,-42.7782) .. (122.001,-18.3309);
\node at (107,-44.5) {$\overline{\Gamma_a^{(2)}}$};
\draw[flow=.54] (137.999,-18.3309) .. controls (151.332,-42.7782) and (164.666,-36.6679) .. (178,0);
\node at (153,-44.5) {$\overline{\Gamma_a^{(3)}}$};
\draw[flow=.73] (178,0) .. controls (194,34) and (216,46) .. (246,56);
\node at (229,66) {$\Gamma_a^{(4)}$};
\draw[flow=.54] (82,0) .. controls (95.3338,36.6679) and (108.668,42.7782) .. (122.001,18.3309);
\node at (107,44.5) {$\Gamma_a^{(2)}$};
\draw[flow=.54] (137.999,18.3309) .. controls (151.332,42.7782) and (164.666,36.6679) .. (178,0);
\node at (153,44.5) {$\Gamma_a^{(3)}$};
\draw[flow=0.314751] (197,0) arc[start angle=0,end angle=360,radius=67bp];
\draw[flow=0.425915] (150,0) arc[start angle=0,end angle=360,radius=20bp];
\node at (130,79) {$\partial\mathcal U_l^+$};
\node at (130,31) {$\partial \mathcal U_0$};
\fill (26,0) circle[radius=1.05bp];
\node at (26,-11) {$q_l$};
\fill (82,0) circle[radius=1.05bp];
\node at (82,-23) {$b_-$};
\fill (130,0) circle[radius=1.05bp];
\node at (130,-11) {$q_r$};
\fill (178,0) circle[radius=1.05bp];
\node at (178,-23) {$b_+$};
\node at (255,0) {$\mathbb R$};
\end{tikzpicture}%
}
\caption{The jump contour $\Gamma_l^{\mathrm{err}}$ of
$\mathcal M_l^{\mathrm{err}}$ in the $z$-plane for $q_l>0$.}
\label{fig:physical-error-contour}
\end{figure}
\endErrorFigure

\subsection{Error estimates }

\subsubsection{Error estimates on
$(q_l,b_-)\cap\mathcal U_l^+$}\

We determine $\mathcal Q_l$ from the jump on
$(q_l,b_-)\cap\mathcal U_l^+$. The estimates in Lemma~\ref{lem:piv-model-estimates} show that
$\mathcal M_b^{(\infty)}(y)$ approximates $\Phi_-^{(3)}(y)$
as $\nu\to\infty$, uniformly for $y\le -1-\delta$
for any fixed $\delta>0$.
 This invokes us to write
\[
\Phi_-^{(3)}(y)
=\mathcal M_b^{(\infty)}(y)\bigl(I+\Delta_-(y)\bigr),
\]
where $\Delta_-(y)$ denotes the relative error. Using
\[
\Phi_\pm^{(2)}(w(z);s,\nu)\,\mathcal T_{b,\pm}(y)
=
\Phi_\pm^{(3)}(y)\,
e^{g_{b,\pm}(y)\sigma_3},
\]
together with
\[
g_{b,-}(y)-g_{b,+}(y)=2\pi\nu,
\qquad
\frac{\mathcal D_{l,+}(z)}{\mathcal D_{l,-}(z)}
=\frac{1}{a_+(z)a_-^*(z)},
\]
we obtain
\begin{equation}
\label{eq:physical-connector-jump}
\begin{aligned}
\mathcal J_l^{\mathrm{err}}(z)
&=P_-^{(r)}(z)\bigl[P_+^{(r)}(z)\bigr]^{-1}\\[4pt]
&=\bigl(\mathcal E_l D_0^{\sigma_3}\mathcal Q_{l,-}\bigr)^{\mathrm{conj}}
  \Biggl[
    \Phi^{(3)}(y)
    \left(\frac{e^{2\pi\nu}}{a_+a_-^*}\right)^{\sigma_3}
    \bigl(\Phi^{(3)}(y)\bigr)^{-1}
    \bigl(\mathcal Q_{l,-}^{-1}\mathcal Q_{l,+}\bigr)^{-1}
  \Biggr]\\[4pt]
&=\bigl(\mathcal E_l D_0^{\sigma_3}\mathcal Q_{l,-}\bigr)^{\mathrm{conj}}
  \Biggl[
    \mathcal M_b^{(\infty)}(y)
    \bigl(I+\Delta_-(y)\bigr)
    \left(\frac{e^{2\pi\nu}}{a_+a_-^*}\right)^{\sigma_3}\\
&\hspace{3.5cm}\times
    \bigl(I+\Delta_-(y)\bigr)^{-1}
    \bigl(\mathcal M_b^{(\infty)}(y)\bigr)^{-1}
    \bigl(\mathcal Q_{l,-}^{-1}\mathcal Q_{l,+}\bigr)^{-1}
  \Biggr].
\end{aligned}
\end{equation}
For the error jump matrix $\mathcal J_l^{\mathrm{err}}(z)$ to
approach $I$ as $t\to\infty$, we require the leading term
in \eqref{eq:physical-connector-jump}  equal to $I$.
Setting $\Delta_-(y)=0$ in that term gives the jump condition
\begin{equation}
\label{eq:physical-Ql-jump}
\begin{aligned}
\mathcal Q_{l,-}(z)^{-1}\mathcal Q_{l,+}(z)
=\mathcal M_b^{(\infty)}(y)
  \left(\frac{e^{2\pi\nu}}{a_+(z)a_-^*(z)}\right)^{\sigma_3}
  \bigl(\mathcal M_b^{(\infty)}(y)\bigr)^{-1},
\qquad z\in(q_l,b_-)\cap\mathcal U_l^+.
\end{aligned}
\end{equation}
On $(b_-,q_r)$, the error jump is
\[
    \mathcal J_l^{\mathrm{err}}(z)
    =P_-^{(r)}(z)\mathcal J_a(z)
    \bigl[P_+^{(r)}(z)\bigr]^{-1}.
\]
To ensure that $\mathcal J_l^{\mathrm{err}}(z)=I$,
we require
$\mathcal Q_{l,+}(z)=\mathcal Q_{l,-}(z)$.
To construct $\mathcal Q_l(z)$ satisfying these
jump conditions, we introduce the scalar function
\[
    \widetilde{\mathcal D}_l(z)
    :=\exp\left\{
    \frac{R_b(w(z))}{2\pi i}
    \int_{q_l}^{b_-}
    \log\left(
    \frac{e^{2\pi\nu}}{a_+(u)a_-^*(u)}
    \right)
    \frac{w'(u)\,du}
    {(w(u)-w(z))R_b(w(u))}
    \right\}.
\]
This function satisfies the following jump conditions.
\[
\begin{aligned}
\frac{\widetilde{\mathcal D}_{l,+}(z)}
     {\widetilde{\mathcal D}_{l,-}(z)}
&=\frac{e^{2\pi\nu}}{a_+(z)a_-^*(z)},
&& q_l<z<b_-,\\[4pt]
\widetilde{\mathcal D}_{l,+}(z)
\widetilde{\mathcal D}_{l,-}(z)
&=1,
&& b_-<z<b_+.
\end{aligned}
\]
Set
\begin{equation}
\label{eq:physical-Ql-definition}
\mathcal Q_l(z)
:=
\widetilde{\mathcal D}_{l,\infty}^{-\sigma_3}
\mathcal M_b^{(\infty)}(y(z))
\widetilde{\mathcal D}_l(z)^{\sigma_3}
\bigl(\mathcal M_b^{(\infty)}(y(z))\bigr)^{-1}.
\end{equation}
where
\begin{equation}
\label{eq:physical-tilde-D-infinity}
    \widetilde{\mathcal D}_{l,\infty}
    =
    \exp\left\{
    -\frac{1}{2\pi i}
    \int_{q_l}^{b_-}
    \log\left(
        \frac{e^{2\pi\nu}}{a_+(u)a_-^*(u)}
    \right)
    \frac{w'(u)\,du}{R_b(w(u))}
    \right\}.
\end{equation}
 It is readily seen $\mathcal Q_l(z)$ satisfies the  condition 
and $\mathcal Q_l$ tends to $I$ as $w\to\infty$.

We next establish the estimates on $(q_l,b_-)\cap\mathcal U_l^+$
Substituting \eqref{eq:physical-Ql-jump} and \eqref{eq:physical-Ql-definition}
into \eqref{eq:physical-connector-jump} gives
\begin{equation}
\label{eq:physical-connector-error}
\begin{aligned}
\mathcal J_l^{\mathrm{err}}(z)
=\left(
  \mathcal E_l
  \left(\frac{D_0}{\widetilde{\mathcal D}_{l,\infty}}\right)^{\sigma_3}
  \mathcal M_b^{(\infty)}(y)
  \widetilde{\mathcal D}_{l,-}^{\sigma_3}
\right)^{\mathrm{conj}} 
 \Biggl[
  \bigl(I+\Delta_-(y)\bigr)
  \Biggl(
    I+
    \left[
      \left(\frac{e^{2\pi\nu}}{a_+a_-^*}\right)^{\sigma_3}
    \right]^{\mathrm{conj}}
    \bigl[\Delta_-(y)\bigr]
  \Biggr)^{-1}
\Biggr].
\end{aligned}
\end{equation}
Set
$A_\pm
:=\widetilde{\mathcal D}_{l,\pm}^{\sigma_3}
  \Delta_-(y)
  \widetilde{\mathcal D}_{l,\pm}^{-\sigma_3}.$
Using
$\widetilde{\mathcal D}_{l,+}/\widetilde{\mathcal D}_{l,-}
=e^{2\pi\nu}/(a_+a_-^*)$
, we obtain
\begin{equation}
\label{eq:physical-connector-norm}
\begin{aligned}
\bigl\|\mathcal J_l^{\mathrm{err}}(z)-I\bigr\|
&=
\left\|
  \left(
    \mathcal E_l
    \left(\frac{D_0}{\widetilde{\mathcal D}_{l,\infty}}\right)^{\sigma_3}
    \mathcal M_b^{(\infty)}(y)
  \right)^{\mathrm{conj}}
  \left[(I+A_-)(I+A_+)^{-1}-I\right]
\right\|\\[5pt]
&=
\left\|
  \left(
    \mathcal E_l
    \left(\frac{D_0}{\widetilde{\mathcal D}_{l,\infty}}\right)^{\sigma_3}
    \mathcal M_b^{(\infty)}(y)
  \right)^{\mathrm{conj}}
  \left[(A_--A_+)(I+A_+)^{-1}\right]
\right\|\\[5pt]
&\le C
  \bigl\|\mathcal M_b^{(\infty)}(y)\bigr\|
  \bigl\|\bigl(\mathcal M_b^{(\infty)}(y)\bigr)^{-1}\bigr\|
  \|A_--A_+\|\,\|(I+A_+)^{-1}\|.
\end{aligned}
\end{equation}
By the Plemelj formulas and
\eqref{eq:lens-vertices-nu}, we have
\[
\begin{aligned}
    |\widetilde{\mathcal D}_{l,+}|^2
    =|\widetilde{\mathcal D}_{l,-}|^{-2}
    =\frac{e^{2\pi\nu}}{a_+(z)a_-^*(z)}
   =\sqrt{\frac{q_r-z}{q_r-b_-}}
      \bigl(1+O(b_--z)\bigr),
\end{aligned}
\]
where the last equality follows from the endpoint
behavior of the scattering coefficients at $q_r$.
Since $y(b_-)=-1$ and $y(q_r)=y_0$, the conformal
map \eqref{eq:physical-conformal-map} gives
\[
    \frac{b_--z}{q_r-b_-}=O(-1-y).
\]
Consequently,
\[
    |\widetilde{\mathcal D}_{l,\pm}|^{\pm2}
    =O\!\left(|y|^{1/2}\right),
    \qquad y<-1.
\]
It follows from Lemma~\ref{lem:piv-model-estimates}
that
\[
    \|A_+\|
    \leq C|y|^{1/2}\|\Delta_-(y)\|
    =O(1),
    \qquad y\leq-1-\nu^{-2/3}.
\]
Since $\det(I+A_+)=1$, $(I+A_+)^{-1}$
is also uniformly bounded.
Moreover, as $y\to-1^-$, we have
\[
    \frac{\widetilde{\mathcal D}_{l,+}}
         {\widetilde{\mathcal D}_{l,-}}
    =1+O(-1-y),
    \qquad
    \|A_--A_+\|
    \leq C(-1-y)\|\Delta_-(y)\|.
\]
Combining the above estimates with
\eqref{eq:physical-connector-norm}
and using \eqref{eq:phi3-far-field-bound},
\eqref{eq:phi3-left-interval-error},
\eqref{eq:phi3-airy-relative-bound},
and \eqref{eq:phi3-y-outer-endpoints},
we obtain
\[
\bigl\|\mathcal J_l^{\mathrm{err}}(z)-I\bigr\|
\le
\begin{cases}
\dfrac{C}{\nu\sqrt{|y|}},
& y\le -2,\\[7pt]
\dfrac{C}{\nu},
& -2<y\le -1-\rho/2,\\[7pt]
\dfrac{C}{\nu(-1-y)},
& -1-\rho/2<y\le -1-\nu^{-2/3}.
\end{cases}
\]
For $-1-\nu^{-2/3}<y<-1$, we apply the bound  and
Lemma~\ref{lem:piv-model-estimates}(2)
directly to \eqref{eq:physical-connector-jump}
. It follows that
\[
\begin{aligned}
\bigl\|\mathcal J_l^{\mathrm{err}}(z)-I\bigr\|
&\le C(-1-y)
\left[(-1-y+\nu^{-2/3})^{-1/2}+(-1-y)^{-1/2}\right]\\
&\le C\sqrt{-1-y}
\le C\nu^{-1/3}.
\end{aligned}
\]
Combining these estimates, we obtain
\begin{equation}
\label{eq:physical-connector-Linf}
\bigl\|\mathcal J_l^{\mathrm{err}}-I\bigr\|_{
  L^\infty((q_l,b_-)\cap\mathcal U_l^+)}
\le C\nu^{-1/3}.
\end{equation}

\subsubsection{Error estimates on
$\Gamma_a\cap\mathcal U_l^+$ and $\Gamma_a\cap\mathcal U_l^-$}\

 Set
\[
\mathcal B_l(z)
:=\mathcal E_l(z)D_0(z)^{\sigma_3}
  \mathcal Q_l(z)\Phi_-^{(3)}(y).
\]
It follows from \eqref{eq:physical-lens-jumps},
\eqref{eq:phi3-y-lens-jumps}, and
\eqref{eq:physical-error-jumps} that
\begin{equation}
\label{eq:physical-lens-error-explicit}
\mathcal B_l(z)^{-1}\mathcal J_l^{\mathrm{err}}(z)\mathcal B_l(z)
=
\begin{cases}
\begin{pmatrix}
  1 & \bigl(e^{2\pi\nu}-a_+a_-^*\bigr)e^{2g_b}\\
  0 & 1
\end{pmatrix},
& z\in\Gamma_a^{(1)},\\[8pt]
\begin{pmatrix}
  1 & 0\\
  \bigl(a_+a_-^*-e^{2\pi\nu}\bigr)e^{-2g_b} & 1
\end{pmatrix},
& z\in\overline{\Gamma_a^{(1)}},\\[8pt]
\begin{pmatrix}
  1 & 0\\
  \bigl(e^{-2\pi\nu}-(a_+a_-^*)^{-1}\bigr)e^{-2g_b} & 1
\end{pmatrix},
& z\in\Gamma_a^{(2)},\\[8pt]
\begin{pmatrix}
  1 & 0\\[3pt]
  \dfrac{1+r(z)^2}{r(z)}\,e^{-2g_b} & 1
\end{pmatrix},
& z\in\Gamma_a^{(3)},\\[8pt]
\begin{pmatrix}
  1 & 0\\
  \bigl(r(z)^{-1}+s_1\bigr)e^{-2g_b} & 1
\end{pmatrix},
& z\in\overline{\Gamma_a^{(3)}},\\[8pt]
\begin{pmatrix}
  1 & 0\\
  \bigl(r(z)-s_1\bigr)e^{-2g_b} & 1
\end{pmatrix},
& z\in\Gamma_a^{(4)},\\[8pt]
\begin{pmatrix}
  1 & \bigl(r(z)+s_1^{-1}\bigr)e^{2g_b}\\
  0 & 1
\end{pmatrix},
& z\in\overline{\Gamma_a^{(4)}}.
\end{cases}
\end{equation}

Near $b_-$, the choice of $\nu$ and the  scattering
estimates give $
e^{-2\pi\nu}a_+(z)a_-^*(z)=1+O(|y+1|).$
Combining this with the phase estimates on the lens
meeting at $b_-$, we obtain from
\eqref{eq:physical-lens-error-explicit}
\[
\bigl\|
  \mathcal B_l^{-1}\mathcal J_l^{\mathrm{err}}\mathcal B_l-I
\bigr\|
\le C|y+1|\,e^{-c\nu|y+1|^{3/2}}.
\]
Since $\mathcal E_l D_0^{\sigma_3}\mathcal Q_l$ and its inverse
are uniformly bounded near $b_-$, the definition of
$\mathcal B_l$ and part~(2) of
Lemma~\ref{lem:piv-model-estimates} give
\begin{equation}
\label{eq:physical-lens-error-bminus}
\begin{aligned}
\bigl\|\mathcal J_l^{\mathrm{err}}(z)-I\bigr\|
&\le C\|\mathcal B_l(z)\|\,\|\mathcal B_l(z)^{-1}\|\,
      |y+1|\,e^{-c\nu|y+1|^{3/2}}\\[4pt]
&\le
  \frac{C|y+1|}{\bigl(|y+1|+\nu^{-2/3}\bigr)^{1/2}}
  e^{-c\nu|y+1|^{3/2}}\\[4pt]
&\le C|y+1|^{1/2}e^{-c\nu|y+1|^{3/2}}\\[4pt]
&\le C\nu^{-1/3},
\qquad 0<|y+1|\le\rho/2.
\end{aligned}
\end{equation}

Near $b_+$, the scattering estimates give
$r(z)=-i+O(e^{-2\pi\nu})$ and $s_1=-i+O(e^{-2\pi\nu})$.
Since $|\Re g_b(w(z))|\le C\nu|y-1|^{3/2}$,  we have

\begin{equation}
\label{eq:physical-lens-error-bplus}
\begin{aligned}
\bigl\|\mathcal J_l^{\mathrm{err}}(z)-I\bigr\|
&\le
\|\mathcal B_l\|\,\|\mathcal B_l^{-1}\|\,
\bigl\|\mathcal B_l^{-1}\mathcal J_l^{\mathrm{err}}
       \mathcal B_l-I\bigr\|\\[4pt]
&\le
\frac{Ce^{-2\pi\nu+C\nu|y-1|^{3/2}}}
     {\bigl(|y-1|+\nu^{-2/3}\bigr)^{1/2}}\\[4pt]
&\le C\nu^{1/3}e^{-[2\pi-C(\rho/2)^{3/2}]\nu}\\[4pt]
&\le Ce^{-c\nu},
\qquad 0<|y-1|\le\rho/2.
\end{aligned}
\end{equation}

On the nonreal lens in
$\mathcal U_l^+\setminus\operatorname{cl}(\mathcal U_0)$
away from both $b_-$ and $b_+$,
the phase and scattering estimates give
\begin{equation}
\label{eq:physical-lens-error-away}
\bigl\|\mathcal J_l^{\mathrm{err}}(z)-I\bigr\|
\le Ce^{-c\nu},
\qquad
\min\bigl\{|y(z)+1|,\,|y(z)-1|\bigr\}\ge \rho/2.
\end{equation}

On $(q_r,b_+)\setminus\operatorname{cl}(\mathcal U_0)$,
the identity $s_1+e^{-2\pi\nu}=-s_1^{-1}$ gives
\begin{equation}
\label{eq:error-jump-right-real-segment}
\begin{aligned}
\mathcal J_l^{\mathrm{err}}(z)
= P_-^{(r)}(z)\mathcal J_a(z)\bigl[P_+^{(r)}(z)\bigr]^{-1}
= \mathcal B_l(z)
   \begin{pmatrix}
   -s_1r(z) & 0 \\
   0 & \bigl(-s_1r(z)\bigr)^{-1}
   \end{pmatrix}
   \mathcal B_l(z)^{-1}.
\end{aligned}
\end{equation}
Since $-s_1r(z)=1+O(e^{-2\pi\nu})$, it follows that
\[
\bigl\|\mathcal J_l^{\mathrm{err}}(z)-I\bigr\|
\le C\|\mathcal B_l(z)\|\,\|\mathcal B_l(z)^{-1}\|e^{-2\pi\nu}
\le C\nu^{1/3}e^{-2\pi\nu}
\le Ce^{-c\nu}.
\]
By calculation,
we obtain
\begin{equation}
\label{eq:physical-error-inside-disks}
\begin{aligned}
\bigl\|\mathcal J_l^{\mathrm{err}}-I\bigr\|_{
  L^\infty(\Gamma_a\cap\mathcal U_l^\pm)}
&\le C\nu^{-1/3},\\[6pt]
\bigl\|\mathcal J_l^{\mathrm{err}}-I\bigr\|_{
  L^2(\Gamma_a\cap\mathcal U_l^\pm)}
&\le C\left(\frac{\nu}{t}\right)^{1/4}\nu^{-2/3}
 = \frac{C}{\nu^{5/12}t^{1/4}},\\[6pt]
\bigl\|\mathcal J_l^{\mathrm{err}}-I\bigr\|_{
  L^1(\Gamma_a\cap\mathcal U_l^\pm)}
&\le C\left(\frac{\nu}{t}\right)^{1/2}\nu^{-3/8}
 = C\frac{\nu^{1/8}}{\sqrt{t}}.
\end{aligned}
\end{equation}

\subsubsection{Error estimates on \(\partial \mathcal U_0\)
  and \(-\partial \mathcal U_0\)}\

On $\partial\mathcal U_0$, substituting the two
expressions for $P^{(r)}$ into
\eqref{eq:physical-error-jumps}, we obtain
\begin{equation}
\label{eq:physical-inner-circle-jump}
\begin{aligned}
\mathcal J_l^{\mathrm{err}}(z)
=\bigl(\mathcal E_l D_0^{\sigma_3}
        \mathcal Q_l\Phi^{(2)}\bigr)^{\mathrm{conj}}
  \left[
    \mathcal T_b(y(z))\,
    e^{it g_l\sigma_3}\mathcal G_l^{-1}
    e^{-it g_l\sigma_3}\mathcal C_l^{-1}
  \right].
\end{aligned}
\end{equation}
To estimate the matrix in square brackets in
\eqref{eq:physical-inner-circle-jump}, we first
establish the following estimates.

\begin{lem}
\label{lem:middle-circle-coefficients}
Fix $0\leq q_l<q_r$, $B>0$, and $0<\rho<1/4$. In the transition
window \(\left|x-(6q_l^2-12q_r^2)t\right|\le B\sqrt{t}\), the following estimates hold
uniformly for $z\in\partial \mathcal U_0$ as $t\to\infty$:
\begin{equation}
\label{eq:middle-circle-coefficients}
\begin{aligned}
s_1+i
  &=O\!\left(e^{-2\pi\nu}\right),&
r(z)+i
  &=O\!\left(e^{-2\pi\nu}\right),\\
r(z)^{-1}-i
  &=O\!\left(e^{-2\pi\nu}\right),&
\bigl(a_+(z)a_-^*(z)\bigr)^{-1}
  &=O\!\left(e^{-2\pi\nu}\right).
\end{aligned}
\end{equation}

\end{lem}

Using \eqref{eq:Tb-definition},
\eqref{eq:physical-Gl}, and
\eqref{eq:zc-physical-gauges},
together with the identity
$s_1+e^{-2\pi\nu}=-s_1^{-1}$, we obtain
\[
\begin{aligned}
&\mathcal T_b(y(z))\,
 e^{it g_l\sigma_3}\mathcal G_l^{-1}
 e^{-it g_l\sigma_3}\mathcal C_l^{-1}\\[4pt]
&\quad =
\begin{cases}
\begin{pmatrix}
  1 & 0\\
  -s_1^{-1}-r-(a_+a_-^*)^{-1} & 1
\end{pmatrix},
& z\in\Omega_a^{(2)},\\[9pt]
\begin{pmatrix}
  1 & 0\\
  s_1+r^{-1} & 1
\end{pmatrix},
& z\in\Omega_a^{(3)},\\[9pt]
\begin{pmatrix}
  1 & r+s_1^{-1}\\
  -s_1-r^{-1} & 1-(s_1+r^{-1})(r+s_1^{-1})
\end{pmatrix},
& z\in\overline{\Omega_a^{(3)}},\\[9pt]
\begin{pmatrix}
  1 & 0\\
  s_1-r & 1
\end{pmatrix},
& \begin{aligned}
  &\Im z>0,\quad z\text{ outside}\\
  &\text{the lenses},
  \end{aligned}\\[9pt]
\begin{pmatrix}
  1 & r+s_1^{-1}\\
  0 & 1
\end{pmatrix},
& \begin{aligned}
  &z\in\overline{\Omega_a^{(2)}}\\
  &\text{or }\Im z<0,\quad z\text{ outside}\\
  &\text{the lenses}.
  \end{aligned}
\end{cases}
\end{aligned}
\]
It follows from \eqref{eq:middle-circle-coefficients}
in Lemma~\ref{lem:middle-circle-coefficients} that
\[
    \mathcal T_b(y(z))
    e^{it g_l\sigma_3}\mathcal G_l^{-1}
    e^{-it g_l\sigma_3}\mathcal C_l^{-1}
    =I+O(e^{-2\pi\nu}),
\]
uniformly for $z\in\partial\mathcal U_0$.

Since $|y(z)-y_0|=\rho/2$ on $\partial\mathcal U_0$,
\eqref{eq:phi2-inner-circle-bound} in
Lemma~\ref{lem:piv-model-estimates} gives
\[
    \bigl\|\Phi^{(2)}\bigr\|
    +\bigl\|(\Phi^{(2)})^{-1}\bigr\|
    \leq C e^{|\Re g_b(w(z))|}
    \leq C e^{3\pi\nu/4}.
\]
Moreover, by \eqref{eq:physical-Ql-definition}
and the scalar estimates, we have
\[
    \bigl\|\mathcal E_l D_0^{\sigma_3}\mathcal Q_l\bigr\|
    +\bigl\|(\mathcal E_l D_0^{\sigma_3}
    \mathcal Q_l)^{-1}\bigr\|
    \leq C.
\]
Combining these estimates with
\eqref{eq:physical-inner-circle-jump}, we obtain
\[
\begin{aligned}
    \bigl\|\mathcal J_l^{\mathrm{err}}(z)-I\bigr\|
    &\leq C e^{-2\pi\nu}
    \bigl\|\Phi^{(2)}\bigr\|
    \bigl\|(\Phi^{(2)})^{-1}\bigr\| \\
    &\leq C e^{-2\pi\nu}e^{3\pi\nu/2}
    = C e^{-\pi\nu/2},
    \qquad z\in\partial\mathcal U_0.
\end{aligned}
\]
By symmetry, the same estimate holds on
$-\partial\mathcal U_0$.

Since $|dz|\leq C\sqrt{\nu/t}\,|dy|$ on
$\partial\mathcal U_0$, we have
\[
    |\partial\mathcal U_0|
    \leq C\sqrt{\frac{\nu}{t}}
    \int_{|y-y_0|=\rho/2}|dy|
    \leq C\sqrt{\frac{\nu}{t}}.
\]
Hence, for $p\in\{1,2,\infty\}$,
\begin{equation}
\label{eq:inner-circles-error-lp}
    \bigl\|\mathcal J_l^{\mathrm{err}}-I\bigr\|_{
    L^p(\partial\mathcal U_0\cup(-\partial\mathcal U_0))}
    \leq C\left(\frac{\nu}{t}\right)^{1/(2p)}
    e^{-\pi\nu/2}.
\end{equation}

\subsubsection{Error estimates on
  \(\Gamma_l^{\mathrm{err}} \setminus \operatorname{cl}\bigl(\mathcal U_l^+ \cup \mathcal U_l^-\bigr)\)}\
  
For
$z\in\Gamma_a\setminus
(\mathbb R\cup\mathcal U_l^+\cup\mathcal U_l^-)$,
the scalar factor satisfies
\begin{equation}
\begin{aligned}
\left|\mathcal D_l(z)\right|
+\left|\mathcal D_l(z)^{-1}\right|
\le C e^{C\nu^2}.
\end{aligned}
\label{eq:exterior-scalar-estimate}
\end{equation}
 Moreover, together with
\begin{equation}
e^{-2t|\operatorname{Im}g_l(z)|}
\le e^{-c\nu^{7/2}},
\label{eq:exterior-phase-estimate}
\end{equation}
 we obtain
\begin{equation}
\label{eq:exterior-error-lp}
\bigl\|\mathcal J_l^{\mathrm{err}} - I\bigr\|_{
  L^p\Bigl(\Gamma_a \setminus
  \operatorname{cl}\bigl(\mathcal U_l^+ \cup \mathcal U_l^-\bigr)\Bigr)}
\le C e^{-c\nu^{7/2}}.
\end{equation}

\subsubsection{Error estimates on \(\partial\mathcal U_l^+\)
  and \(\partial\mathcal U_l^-\)}\
  
  A simple calculation shows that
\[
  c\nu^{7/4}\le |w|\le C\nu^{7/4},
  \qquad
  c\nu^{5/4}\le |y|\le C\nu^{5/4},
\]
on $\partial\mathcal U_l^+$. By
\eqref{eq:phi3-far-field-bound} in
Lemma~\ref{lem:piv-model-estimates}, we have
\begin{equation}
\label{eq:right-circle-matching-factorization}
\begin{aligned}
\mathcal E_l(z)^{-1}P^{(r)}(z)
&= D_0^{\sigma_3}\mathcal Q_l\,\Phi^{(3)}(y)\,
   e^{(g_b+it g_l)\sigma_3}\mathcal D_l^{-\sigma_3}
\\[4pt]
&= \left(\frac{D_0}{\widetilde{\mathcal D}_{l,\infty}}\right)^{\sigma_3}
   \mathcal M_b^{(\infty)}(y)\,
   \widetilde{\mathcal D}_l^{\sigma_3}
     \bigl(\mathcal M_b^{(\infty)}(y)\bigr)^{-1}\Phi^{(3)}(y)
   e^{(g_b+it g_l)\sigma_3}\mathcal D_l^{-\sigma_3}
\\[4pt]
&= \left(\frac{D_0}{\widetilde{\mathcal D}_{l,\infty}}\right)^{\sigma_3}
   \mathcal M_b^{(\infty)}(y)
   \Bigl[
     \widetilde{\mathcal D}_l^{\sigma_3}
     \bigl(\mathcal M_b^{(\infty)}(y)\bigr)^{-1}\Phi^{(3)}(y)\,
     \widetilde{\mathcal D}_l^{-\sigma_3}
   \Bigr]
   \left(\frac{D_0}{\widetilde{\mathcal D}_{l,\infty}}\right)^{-\sigma_3}
   e^{\chi(z)\sigma_3}\\
   &=
\left(\frac{D_0}{\widetilde{\mathcal D}_{l,\infty}}\right)^{\sigma_3}
\mathcal M_b^{(\infty)}(y)
\left(\frac{D_0}{\widetilde{\mathcal D}_{l,\infty}}\right)^{-\sigma_3}
e^{\chi(z)\sigma_3}
+ O\!\left(\nu^{-13/8}\right)\\
&= e^{\chi(z)\sigma_3}
+
\frac{1}{y(z)}
\left(\frac{D_0(z)}{\widetilde{\mathcal D}_{l,\infty}}\right)^{\sigma_3}
\mathcal M_{b,1}^{(\infty)}
\left(\frac{D_0(z)}{\widetilde{\mathcal D}_{l,\infty}}\right)^{-\sigma_3}
+ O\!\left(\nu^{-13/8}\right)
\\
&= I + O\!\left(\nu^{-3/4}\right),
\qquad z\in\partial\mathcal U_l^+,\quad \nu\to\infty,
\end{aligned}
\end{equation}
where 
\[
e^{\chi(z)}
:=
\frac{D_0(z)\,\widetilde{\mathcal D}_l(z)}
     {\widetilde{\mathcal D}_{l,\infty}\,\mathcal D_l(z)}
\,e^{g_b+it g_l}.
\]

On $\partial\mathcal U_l^-$, the reflection relations give
\[
  \mathcal E_l(z)[P^{(l)}(z)]^{-1}
  =
  \sigma_1
  \bigl(\mathcal E_l(-z)[P^{(r)}(-z)]^{-1}\bigr)
  \sigma_1
  =I+O(\nu^{-3/4}).
\]
Finally, since $w'(q_r)\ge c\sqrt{t}$, the length of 
circle satisfies$|\partial\mathcal U_l^\pm|
  \le C\frac{\nu^{7/4}}{\sqrt{t}}.$
Taking norms with respect to $z$, we obtain
\begin{equation}
\label{eq:physical-outer-circle-estimates}
\begin{aligned}
    \bigl\|\mathcal J_l^{\mathrm{err}}-I\bigr\|_{L^\infty(\partial\mathcal U_l^\pm)}
    &\le C\nu^{-3/4}, \\
    \bigl\|\mathcal J_l^{\mathrm{err}}-I\bigr\|_{L^2(\partial\mathcal U_l^\pm)}
    &\le C\bigl|\partial\mathcal U_l^\pm\bigr|^{1/2}\nu^{-3/4}
     \le C\frac{\nu^{1/8}}{t^{1/4}}, \\
    \bigl\|\mathcal J_l^{\mathrm{err}}-I\bigr\|_{L^1(\partial\mathcal U_l^\pm)}
    &\le C\bigl|\partial\mathcal U_l^\pm\bigr|\nu^{-3/4}
     \le C\frac{\nu}{\sqrt{t}}.
\end{aligned}
\end{equation}
Combining the preceding estimates on each part of $\Gamma_l^{\mathrm{err}}$,
we obtain the following proposition.
\begin{prop}
\label{prop:physical-error-estimates}
Fix $0\le q_l<q_r$ and $B>0$.
Uniformly for $\left|x-(6q_l^2-12q_r^2)t\right|\le B\sqrt{t}$ as $t\to\infty$, we have
\begin{equation}
\label{eq:physical-error-global}
\begin{aligned}
\bigl\|\mathcal J_l^{\mathrm{err}}-I\bigr\|_{L^\infty(\Gamma_l^{\mathrm{err}})}
&\le C\nu^{-1/3},\\[4pt]
\bigl\|\mathcal J_l^{\mathrm{err}}-I\bigr\|_{L^2(\Gamma_l^{\mathrm{err}})}
&\le C\frac{\nu^{1/8}}{t^{1/4}},\\[4pt]
\bigl\|\mathcal J_l^{\mathrm{err}}-I\bigr\|_{L^1(\Gamma_l^{\mathrm{err}})}
&\le C\frac{\nu}{\sqrt{t}}.
\end{aligned}
\end{equation}
Moreover,
\begin{equation}
\label{eq:physical-error-away-from-outer-circles}
\bigl\|\mathcal J_l^{\mathrm{err}}-I\bigr\|_{
  L^1\bigl(\Gamma_l^{\mathrm{err}}
  \setminus(\partial\mathcal U_l^+\cup\partial\mathcal U_l^-)\bigr)}
\le C\frac{\nu^{1/8}}{\sqrt{t}}.
\end{equation}
\end{prop}

\subsection{Reconstruction of the solution}
\label{subsec:physical-reconstruction}\

The reconstruction formula becomes
\begin{equation}
\label{eq:physical-reconstruction}
q(x,t)
=2i\lim_{z\to\infty}z\,\mathcal M_{12}(x,t;z)
=q_l+2i\bigl(\mathcal M_{l,1}^{\mathrm{err}}\bigr)_{12}.
\end{equation}
To evaluate the correction ,
we use the Cauchy representation
\[
\mathcal M_{l,1}^{\mathrm{err}}
=-\frac{1}{2\pi i}
 \int_{\Gamma_l^{\mathrm{err}}}
 \mathcal M_{l,-}^{\mathrm{err}}(z)
 \bigl(\mathcal J_l^{\mathrm{err}}(z)-I\bigr)\,dz.
\]
 Proposition~\ref{prop:physical-error-estimates} gives
\[
\begin{aligned}
&\left\|
  \int_{\Gamma_l^{\mathrm{err}}}
  \bigl(\mathcal M_{l,-}^{\mathrm{err}}(z)-I\bigr)
  \bigl(\mathcal J_l^{\mathrm{err}}(z)-I\bigr)\,dz
 \right\|\\
&\qquad\le
 \bigl\|\mathcal M_{l,-}^{\mathrm{err}}-I\bigr\|_{
   L^2(\Gamma_l^{\mathrm{err}})}
 \bigl\|\mathcal J_l^{\mathrm{err}}-I\bigr\|_{
   L^2(\Gamma_l^{\mathrm{err}})}\\
&\qquad\le
 C\bigl\|\mathcal J_l^{\mathrm{err}}-I\bigr\|_{
   L^2(\Gamma_l^{\mathrm{err}})}^2
 \le C\frac{\nu^{1/4}}{\sqrt t}.
\end{aligned}
\]
By \eqref{eq:physical-error-away-from-outer-circles}, we have
\[
\mathcal M_{l,1}^{\mathrm{err}}
=-\frac{1}{2\pi i}
 \left(
   \int_{\partial\mathcal U_l^+}
   +\int_{\partial\mathcal U_l^-}
 \right)
 \bigl(\mathcal J_l^{\mathrm{err}}(z)-I\bigr)\,dz
 +O\!\left(\frac{\nu^{1/4}}{\sqrt t}\right).
\]
Both circles are oriented counterclockwise. By symmetry
$\mathcal J_l^{\mathrm{err}}(-z)
=\sigma_1\mathcal J_l^{\mathrm{err}}(z)\sigma_1,$
 we obtain
\begin{equation}
\label{eq:physical-reconstruction-right-circle}
\begin{aligned}
\bigl(\mathcal M_{l,1}^{\mathrm{err}}\bigr)_{12}
=-\frac{1}{2\pi i}
  \int_{\partial\mathcal U_l^+}
  \left[
    \bigl(\mathcal J_l^{\mathrm{err}}(z)\bigr)_{12}
    -\bigl(\mathcal J_l^{\mathrm{err}}(z)\bigr)_{21}
  \right]\,dz
\quad+O\!\left(\frac{\nu^{1/4}}{\sqrt t}\right).
\end{aligned}
\end{equation}

From \eqref{eq:right-circle-matching-factorization} and $\Phi_1^{(3)}=\mathcal M_{b,1}^{(\infty)}+O(\nu^{-1})$, it follows that
\[
\begin{aligned}
\bigl(\mathcal J_l^{\mathrm{err}}(z)\bigr)_{12}
 -\bigl(\mathcal J_l^{\mathrm{err}}(z)\bigr)_{21} &=
-\frac{1}{y(z)}
\left[
  \left(\frac{D_0(z)}{\widetilde{\mathcal D}_{l,\infty}}\right)^2
  \bigl(\mathcal M_{b,1}^{(\infty)}\bigr)_{12}
  -
  \left(\frac{D_0(z)}{\widetilde{\mathcal D}_{l,\infty}}\right)^{-2}
  \bigl(\mathcal M_{b,1}^{(\infty)}\bigr)_{21}
\right]
+O(\nu^{-13/8}).
\\[3pt]
&= -\frac{1}{y(z)}
   \left[
     \left(\frac{D_0(z)}{\widetilde{\mathcal D}_{l,\infty}}\right)^2
     \bigl(\Phi_1^{(3)}\bigr)_{12}
     -
     \left(\frac{D_0(z)}{\widetilde{\mathcal D}_{l,\infty}}\right)^{-2}
     \bigl(\Phi_1^{(3)}\bigr)_{21}
   \right]
   + O\!\left(\nu^{-13/8}\right).
\end{aligned}
\]
Substituting
\[
\frac{1}{2\pi i}
\int_{\partial\mathcal U_l^+}
\left(\frac{D_0(z)}{\widetilde{\mathcal D}_{l,\infty}}\right)^{\pm2}
\frac{dz}{w(z)}
=
\frac{1}{w'(q_r)}
\left(\frac{D_0(q_r)}{\widetilde{\mathcal D}_{l,\infty}}\right)^{\pm2}.
\]
 into \eqref{eq:physical-reconstruction-right-circle}
and using \eqref{eq:physical-reconstruction} ,
we obtain
\begin{equation}
\label{eq:q-reconstruction-delta}
q(x,t)
= q_l
+ \frac{4i\sqrt{\nu}}{w'(q_r)}
  \left[
    e^{i\delta_r(x,t)}\bigl(\Phi_1^{(3)}\bigr)_{12}
    - e^{-i\delta_r(x,t)}\bigl(\Phi_1^{(3)}\bigr)_{21}
  \right]
+ O\!\left(\frac{\nu^{1/4}}{\sqrt{t}}\right),
\end{equation}
where \(e^{i\delta_r(x,t)} := \bigl(D_0(q_r)/\widetilde{\mathcal D}_{l,\infty}\bigr)^2\).
Moreover, \citep{Dai2009} gives $
y_L(s;\nu)=-2\bigl(\Phi_1(s;\nu)\bigr)_{12}.$
Tracing back the transformations  introduced above , we obtain
\begin{equation}
\label{eq:phi3-12-yL}
\bigl(\Phi_1^{(3)}\bigr)_{12}
= \frac{e^{\pi i/4-\pi\nu/2}}{\sqrt{2\nu}}\,
  \bigl(\Phi_1(s;\nu)\bigr)_{12}
= -\frac{e^{\pi i/4-\pi\nu/2}}{2\sqrt{2\nu}}\,y_L(s;\nu).
\end{equation}
Since the off-diagonal entries of $\mathcal M_{b,1}^{(\infty)}$
are complex conjugates and
$\Phi_1^{(3)}=\mathcal M_{b,1}^{(\infty)}+O(\nu^{-1})$, it follows that
$\bigl(\Phi_1^{(3)}\bigr)_{21}
=\overline{\bigl(\Phi_1^{(3)}\bigr)_{12}}+O(\nu^{-1}).$
Substituting \eqref{eq:phi3-12-yL} into
\eqref{eq:q-reconstruction-delta} and using
$-ie^{\pi i/4}=e^{-\pi i/4}$, we conclude that
\begin{equation}
\begin{aligned}
q(x,t)
&= q_l
 + \frac{\sqrt{2}\,e^{-\pi\nu/2}}{w'(q_r)}
   \left[
     e^{i(\delta_r(x,t)-\pi/4)}\,y_L(s;\nu)
     + e^{-i(\delta_r(x,t)-\pi/4)}\,\overline{y_L(s;\nu)}
   \right]
 + O\!\left(\frac{\nu^{1/4}}{\sqrt{t}}\right) \\
&= q_l
 + \frac{2\sqrt{2}\,e^{-\pi\nu/2}\lvert y_L(s;\nu)\rvert}{w'(q_r)}
   \cos\!\left(\delta_r(x,t)-\frac{\pi}{4}+\arg y_L(s;\nu)\right)
 + O\!\left(\frac{\nu^{1/4}}{\sqrt{t}}\right).
\end{aligned}
\end{equation}
Thus we obtain the result of this section.

\section{Asymptotic analysis in region $\mathcal{T}_{\mathrm{II}}$}
\label{sec:transition-region-ii}

In this section, we study the long-time asymptotics of \(q(x,t)\)
near the line \(x=-(4q_l^2+2q_r^2)t\).
We introduce the \(g\)-function associated with the right background
\(q_r\),
\begin{equation}
\label{eq:tr23-right-phase}
    g_r(z)
    := \left(4z^2+\frac{x}{t}+2q_r^2\right)\mathcal R_r(z),
    \qquad
    \mathcal R_r(z):=\sqrt{z^2-q_r^2},
\end{equation}
where the branch of \(\mathcal R_r\) is analytic in
\(\mathbb C\setminus[-q_r,q_r]\) and satisfies
\(\mathcal R_r(z)\sim z\) as \(z\to\infty\).

\subsection{The opening of lenses}\

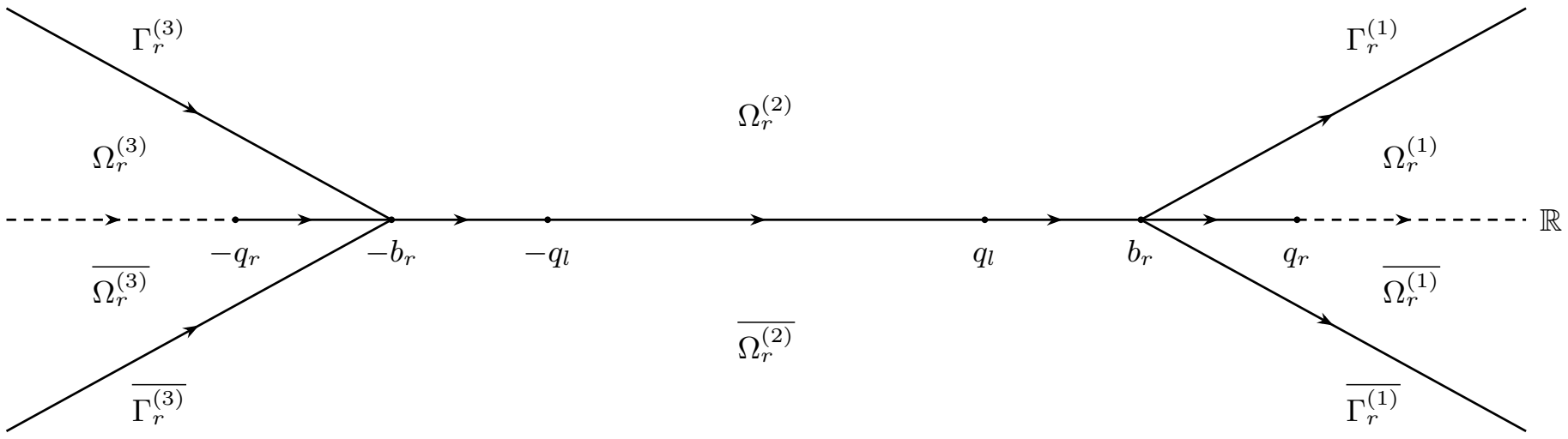
\begin{figure}[htbp]
\centering
\resizebox{0.75\linewidth}{!}{%
\begin{tikzpicture}[
    x=1bp,y=1bp,font=\small,
    every node/.style={inner sep=0pt,outer sep=0pt},
    jump/.style={
        line width=.67bp,
        decoration={markings,mark=at position .5 with
          {\arrow{Stealth[length=4.6bp,width=3.3bp]}}},
        postaction={decorate}
    },
    trivial/.style={jump,dash pattern=on 2.8bp off 2.2bp}
]
\def\qLeft{63}
\def\qRight{153}
\pgfmathsetmacro{\lensVertex}{(\qLeft+\qRight)/2}
\def\reach{219}
\def\lipHeight{61}

\draw[trivial] (-\reach,0) -- (-\qRight,0);
\draw[jump] (-\qRight,0) -- (-\lensVertex,0);
\draw[jump] (-\lensVertex,0) -- (-\qLeft,0);
\draw[jump] (-\qLeft,0) -- (\qLeft,0);
\draw[jump] (\qLeft,0) -- (\lensVertex,0);
\draw[jump] (\lensVertex,0) -- (\qRight,0);
\draw[trivial] (\qRight,0) -- (\reach,0);
\node[right=4bp] at (\reach,0) {$\mathbb R$};

\foreach \sgn in {-1,1}{
    \draw[jump] (-\reach,{\sgn*\lipHeight}) -- (-\lensVertex,0);
    \draw[jump] (\lensVertex,0) -- (\reach,{\sgn*\lipHeight});
}

\foreach \pos/\lab in {
    \qLeft/{q_l},\lensVertex/{b_r},\qRight/{q_r}}{
    \fill (-\pos,0) circle[radius=.95bp];
    \fill ( \pos,0) circle[radius=.95bp];
    \node[anchor=base] at (-\pos,-12) {$-\lab$};
    \node[anchor=base] at ( \pos,-12) {$\lab$};
}

\foreach \sgn/\idx in {-1/3,1/1}{
    \node at ({\sgn*175}, 53) {$\Gamma_r^{(\idx)}$};
    \node at ({\sgn*175},-53) {$\overline{\Gamma_r^{(\idx)}}$};
    \node at ({\sgn*186}, 19) {$\Omega_r^{(\idx)}$};
    \node at ({\sgn*186},-19) {$\overline{\Omega_r^{(\idx)}}$};
}
\node at (0, 31) {$\Omega_r^{(2)}$};
\node at (0,-35) {$\overline{\Omega_r^{(2)}}$};
\end{tikzpicture}%
}
\caption{Jump contour \(\Gamma_r\) and lens regions for \(\mathcal M_r\)
in the \(z\)-plane, with openings at \(\pm b_r\).}
\label{fig:tr23-jump-contour}
\end{figure}

Let $b_r:=(q_l+q_r)/2$. We open the lenses at
$\pm b_r$ as shown in Figure~\ref{fig:tr23-jump-contour}.
For $j\in\{1,3\}$, let $\Gamma_r^{(j)}$ denote
the upper lip of $\Omega_r^{(j)}$.
The lips $\Gamma_r^{(1)}$ and $\Gamma_r^{(3)}$
meet the real axis at $b_r$ and $-b_r$, respectively.
We orient the real axis and all lens lips
from left to right.

We now define
\begin{equation}
\label{eq:tr23-lens-transformation}
    \mathcal M_r(x,t;z)
    := \mathcal M(x,t;z)\,
    e^{it(g_r(z)-\theta(z))\sigma_3}\,
    G_r(x,t;z),
\end{equation}
where the matrix function $G_r(x,t;z)$ is defined by
\begin{equation}
\label{eq:tr23-lens-factor}
    G_r(x,t;z)
    :=
    \begin{cases}
        \begin{pmatrix}
            1 & 0 \\
            -r(z)e^{2it g_{r,+}(z)} & 1
        \end{pmatrix},
        & z\in\Omega_r^{(1)}\cup\Omega_r^{(3)}, \\[8pt]
        \begin{pmatrix}
            1 & -r^*(z)e^{-2it g_{r,-}(z)} \\
            0 & 1
        \end{pmatrix},
        & z\in\overline{\Omega_r^{(1)}}\cup
              \overline{\Omega_r^{(3)}}, \\[8pt]
        I, & \text{elsewhere}.
    \end{cases}
\end{equation}

we now obtain the following RH problem.

\begin{rhp}
\label{rhp:tr23-mr}
Find a \(2\times2\) matrix-valued function \(\mathcal M_r(z)\)
satisfying the following conditions.

\begin{enumerate}[label=\textup{(\arabic*)},leftmargin=*]

\item
\(\mathcal M_r(z)\) is holomorphic in \(\mathbb C\setminus\Gamma_r\),
where
\begin{equation}
\label{eq:tr23-mr-contour}
    \Gamma_r
    := \mathbb R
    \cup \bigcup_{j\in\{1,3\}}
    \left(\Gamma_r^{(j)}\cup\overline{\Gamma_r^{(j)}}\right).
\end{equation}

\item
For \(z\in\Gamma_r\setminus\{\pm q_l,\pm b_r,\pm q_r\}\),
$\mathcal M_r$ satisfies the jump condition
\begin{equation}
\label{eq:tr23-mr-jump}
    \mathcal M_{r,+}(z)
    = \mathcal M_{r,-}(z)\mathcal J_r(z),
\end{equation}
where
\begin{equation}
\label{eq:tr23-mr-jumps}
    \mathcal J_r(z)
    =
    \begin{cases}
        I,
        & z\in\mathbb R,\quad |z|>q_r, \\[8pt]
        \begin{pmatrix}
            0 & -1 \\
            1 & 0
        \end{pmatrix},
        & z\in\mathbb R,\quad |z|<q_l
          \ \text{or}\ b_r<|z|<q_r, \\[12pt]
        \begin{pmatrix}
            \dfrac{e^{2it g_{r,+}(z)}}{a_+(z)a_-^*(z)} & -1 \\[4pt]
            1 & 0
        \end{pmatrix},
        & z\in\mathbb R,\quad q_l<|z|<b_r, \\[12pt]
        \begin{pmatrix}
            1 & 0 \\
            r(z)e^{2it g_r(z)} & 1
        \end{pmatrix},
        & z\in\Gamma_r^{(1)}\cup\Gamma_r^{(3)}, \\[12pt]
        \begin{pmatrix}
            1 & -r^*(z)e^{-2it g_r(z)} \\
            0 & 1
        \end{pmatrix},
        & z\in\overline{\Gamma_r^{(1)}}
              \cup\overline{\Gamma_r^{(3)}}.
    \end{cases}
\end{equation}

\item
As \(z\to\infty\) away from \(\Gamma_r\),
\begin{equation}
\label{eq:tr23-mr-infinity}
    \mathcal M_r(z)
    = I+\frac{\mathcal M_{r,1}(x,t)}{z}+O(z^{-2}).
\end{equation}

\item
 \(\mathcal M_r(z)\) remains bounded as
\(z\to\pm q_l\) or \(z\to\pm b_r\). 

\end{enumerate}

For \(z\in\mathbb C\setminus\Gamma_r\), the solution satisfies
the symmetries
\begin{equation}
\label{eq:tr23-mr-symmetries}
    \mathcal M_r(z)
    = \overline{\mathcal M_r(-\bar z)}
    = \sigma_1\mathcal M_r(-z)\sigma_1
    = \sigma_1\overline{\mathcal M_r(\bar z)}\sigma_1 .
\end{equation}
\end{rhp}

For \(j=1,2,3,4\), we denote the error matrix in the \(j\)th
subregion by \(\mathcal M_{r_j}^{\mathrm{err}}\) and its jump
matrix by \(\mathcal J_{r_j}^{\mathrm{err}}\).

\subsection{Right background transition subregion}
\label{subsec:transition-ii-logarithmic-strip}\

We first consider the subregion of
$\mathcal{T}_{\mathrm{II}}$ defined by
\[
    -4\varepsilon_0(2q_l-\varepsilon_0)t
    < -x-(4q_l^2+2q_r^2)t
    \leq
    \left(
        \frac{1}{4\sqrt{q_r^2-q_l^2}}
        -\varepsilon
    \right)\log t.
\]
In this region, we define the error matrix by
\begin{equation}
\label{eq:tr23-r1-error-matrix}
    \mathcal M_{r_1}^{\mathrm{err}}(x,t;z)
    := \mathcal M_r(x,t;z)\,\mathcal E_r(z)^{-1},
    \qquad z\in\mathbb C\setminus\Gamma_r.
\end{equation}
Then $\mathcal M_{r_1}^{\mathrm{err}}$ satisfies
the jump condition
\[
    \mathcal M_{r_1,+}^{\mathrm{err}}(x,t;z)
    =
    \mathcal M_{r_1,-}^{\mathrm{err}}(x,t;z)\,
    \mathcal J_{r_1}^{\mathrm{err}}(x,t;z),
    \qquad z\in\Gamma_r.
\]
where
\begin{equation}
\label{eq:tr23-r1-error-jumps}
\mathcal J_{r_1}^{\mathrm{err}}(x,t;z)
=
\begin{cases}
    \mathcal E_r(z)\,\mathcal J_r(x,t;z)\,\mathcal E_r(z)^{-1},
    & z\in\Gamma_r\setminus\mathbb R, \\[8pt]
    \mathcal E_{r,-}(z)
    \begin{pmatrix}
        \dfrac{e^{2it g_{r,+}(z)}}{a_+(z)a_-^*(z)} & -1 \\[6pt]
        1 & 0
    \end{pmatrix}
    \mathcal E_{r,+}(z)^{-1},
    & z\in(-b_r,-q_l)\cup(q_l,b_r), \\[10pt]
    I,
    & otherwise.
\end{cases}
\end{equation}

\ifdefined\figure
  \let\finishRightErrorContour\relax
\else
  \documentclass{amsart}
  \usepackage{amssymb,graphicx,tikz}
  \usetikzlibrary{arrows.meta,decorations.markings}
  \def\finishRightErrorContour{\end{document}}
  \begin{document}
\fi
\begin{figure}[htbp]
\centering
\resizebox{0.75\linewidth}{!}{%
\begin{tikzpicture}[
    x=1bp,y=1bp,font=\small,
    every node/.style={inner sep=0pt,outer sep=0pt},
    jump/.style={
        line width=.67bp,
        decoration={markings,mark=at position .5 with
          {\arrow{Stealth[length=4.6bp,width=3.3bp]}}},
        postaction={decorate}
    },
    identity/.style={draw=black!55,line width=.52bp,
                     dash pattern=on 2.8bp off 2.2bp}
]
\def\qLeft{63}
\def\qRight{153}
\pgfmathsetmacro{\lensVertex}{(\qLeft+\qRight)/2}
\def\reach{219}
\def\lipHeight{61}

\draw[identity] (-\reach,0) -- (-\lensVertex,0);
\draw[jump] (-\lensVertex,0) -- (-\qLeft,0);
\draw[identity] (-\qLeft,0) -- (\qLeft,0);
\draw[jump] (\qLeft,0) -- (\lensVertex,0);
\draw[identity] (\lensVertex,0) -- (\reach,0);
\node[right=4bp] at (\reach,0) {$\mathbb R$};

\foreach \sgn in {-1,1}{
    \draw[jump] (-\reach,{\sgn*\lipHeight}) -- (-\lensVertex,0);
    \draw[jump] (\lensVertex,0) -- (\reach,{\sgn*\lipHeight});
}
\foreach \pos/\lab in {\qLeft/{q_l},\lensVertex/{b_r}}{
    \fill (-\pos,0) circle[radius=1bp];
    \fill ( \pos,0) circle[radius=1bp];
    \node[anchor=base] at (-\pos,-12) {$-\lab$};
    \node[anchor=base] at ( \pos,-12) {$\lab$};
}
\foreach \sgn/\lab in {-1/{-q_r},1/{q_r}}{
    \draw[black!60,line width=.52bp] ({\sgn*\qRight},-1.8)
                                      -- ({\sgn*\qRight},1.8);
    \node[anchor=base] at ({\sgn*\qRight},-12) {$\lab$};
}
\foreach \sgn/\idx in {-1/3,1/1}{
    \node at ({\sgn*175}, 53) {$\Gamma_r^{(\idx)}$};
    \node at ({\sgn*175},-53) {$\overline{\Gamma_r^{(\idx)}}$};
}
\end{tikzpicture}%
}
\caption{Jump contour for the error matrix \(\mathcal M_{r_1}^{\mathrm{err}}\)
in the \(z\)-plane.}
\label{fig:tr23-r1-error-contour}
\end{figure}
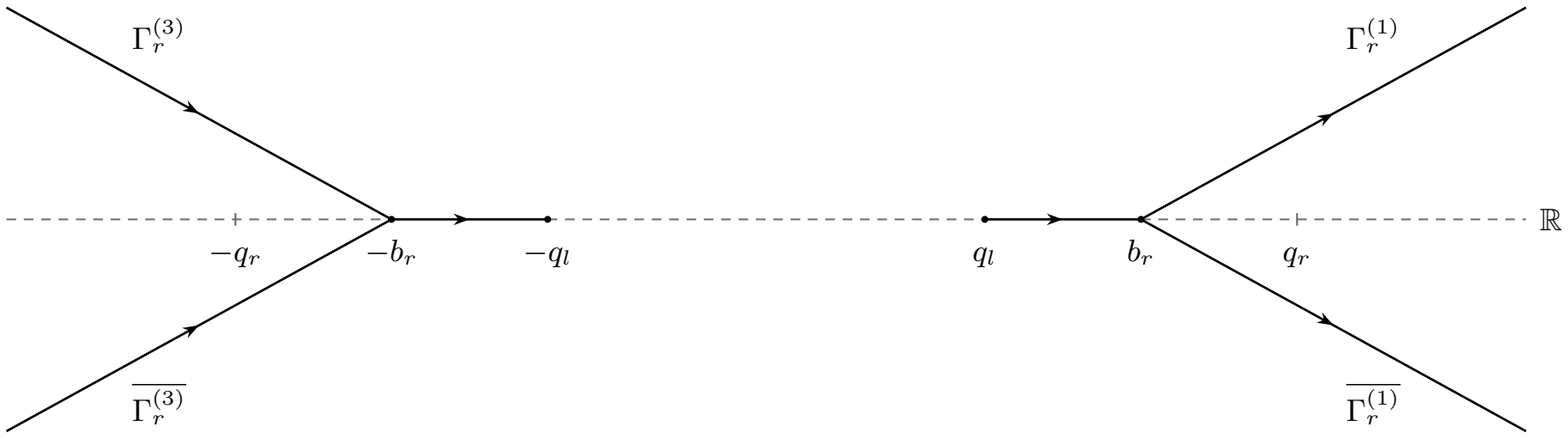
\finishRightErrorContour

A direct calculation also gives
\[
\begin{aligned}
g_{r,+}(z)
={}&
4i(q_l^2-z_r^2)\sqrt{q_r^2-q_l^2}+
\frac{
4iq_l(2q_r^2-3q_l^2+z_r^2)
}{
\sqrt{q_r^2-q_l^2}
}
(z-q_l)+
O\bigl((z-q_l)^2\bigr),\qquad
 z\to q_l^+.
\end{aligned}
\]
Therefore, there exist constants \(C>0\), independent of \(t\) and
\(z_r\), such that
\[
\left|
e^{2it g_{r,+}(z)}
\right|
\le
C
e^{8t(z_r^2-q_l^2)\sqrt{q_r^2-q_l^2}}
e^{-ct(z-q_l)},
\qquad
z\in(q_l,q_l+\varepsilon).
\]
For \(z\in(q_l,q_l+\delta)\), we have

\[
\bigl(a_+(z) a_-^*(z)\bigr)^{-1}e^{2itg_{r+}}\leq c\sqrt{z - q_l} \cdot e^{-ct(z-q_l)}
e^{8t(z_r^2-q_l^2)\sqrt{q_r^2-q_l^2}}
\]
Hence
\[
\bigl\|\mathcal J_{r_1}^{err}(x,t;z)-I\bigr\|
\le
C(z-q_l)^{1/2}
e^{-ct(z-q_l)}
e^{8t(z_r^2-q_l^2)\sqrt{q_r^2-q_l^2}}.
\]
It follows that,
for \(p=1,2\),

\begin{equation}
\label{eq:r1-endpoint-jump-lp}
\begin{aligned}
\bigl\|\mathcal J_{r_1}^{\mathrm{err}}-I\bigr\|_{L^p(q_l,q_l+\delta)}
&\le
C e^{8t(z_r^2-q_l^2)\sqrt{q_r^2-q_l^2}}
\left(
    \int_{q_l}^{q_l+\delta}
    (z-q_l)^{p/2} e^{-cpt(z-q_l)}\,dz
\right)^{1/p} \\
&=
C t^{-1/2-1/p} e^{8t(z_r^2-q_l^2)\sqrt{q_r^2-q_l^2}}
\left(
    \int_0^{t\delta} u^{p/2} e^{-cpu}\,du
\right)^{1/p} \\
&\le
C t^{-1/2-1/p} e^{8t(z_r^2-q_l^2)\sqrt{q_r^2-q_l^2}}.
\end{aligned}
\end{equation}
For \(p=\infty\), the bound
\(\sup_{u\ge0} u^{1/2}e^{-cu}<\infty\) gives
\begin{equation}
\label{eq:r1-endpoint-jump-linfty}
\bigl\|\mathcal J_{r_1}^{\mathrm{err}}-I\bigr\|_{L^\infty(q_l,q_l+\delta)}
\le C t^{-1/2} e^{8t(z_r^2-q_l^2)\sqrt{q_r^2-q_l^2}}.
\end{equation}

In this transition region, we have
\[
4t(z_r^2-q_l^2)
=-x-(4q_l^2+2q_r^2)t
\leq
\left(
\frac{1}{4\sqrt{q_r^2-q_l^2}}-\varepsilon
\right)\log t,
\]
which implies that
\begin{equation}
\label{eq:r1-log-strip-factor}
    t^{-1/2} e^{8t(z_r^2-q_l^2)\sqrt{q_r^2-q_l^2}}
    \le t^{-2\varepsilon\sqrt{q_r^2-q_l^2}}.
\end{equation}
By symmetry, the same endpoint estimates hold near \(-q_l\).
Combining them with the exponentially small contributions from
the remaining lenses, we obtain
\begin{equation}
\label{eq:r1-global-jump-estimates}
\begin{aligned}
\bigl\|\mathcal J_{r_1}^{\mathrm{err}}-I\bigr\|_{
    L^\infty(\Gamma_{r_1}^{\mathrm{err}})}
&\le C t^{-2\varepsilon\sqrt{q_r^2-q_l^2}}, \\
\bigl\|\mathcal J_{r_1}^{\mathrm{err}}-I\bigr\|_{
    L^2(\Gamma_{r_1}^{\mathrm{err}})}
&\le C t^{-1/2-2\varepsilon\sqrt{q_r^2-q_l^2}}, \\
\bigl\|\mathcal J_{r_1}^{\mathrm{err}}-I\bigr\|_{
    L^1(\Gamma_{r_1}^{\mathrm{err}})}
&\le C t^{-1-2\varepsilon\sqrt{q_r^2-q_l^2}}.
\end{aligned}
\end{equation}
The small-norm RH estimate and the reconstruction formula then give
\begin{equation}
\label{eq:r1-log-strip-asymptotics}
    q(x,t)
    = q_r
    + O\!\left(t^{-1-2\varepsilon\sqrt{q_r^2-q_l^2}}\right),
    \qquad t\to\infty,
\end{equation}
uniformly throughout the logarithmic strip.

\subsection{Asymptotic soliton transition subregion}
\label{subsec:transition-ii-finite-laguerre}\

We next consider the subregion of
$\mathcal{T}_{\mathrm{II}}$ defined by
\[
    \left(
        \frac{1}{4\sqrt{q_r^2-q_l^2}}
        -\varepsilon
    \right)\log t
    < -x-(4q_l^2+2q_r^2)t
    \leq B_1\log t.
\]
In this region, the error jump near $q_l$
is no longer uniformly small.
The square-root behavior of the jump coefficient
$(a_+(z)a_-^*(z))^{-1}$ near $q_l$,
together with the fact that $g_{r,+}'(q_l)\neq0$,
motivates the use of the Laguerre model with
parameter $\alpha=\tfrac12$.

To transform the exponential factor in the jump
matrix into the standard Laguerre weight,
we introduce the local conformal coordinate
\begin{equation}
\label{eq:laguerre-conformal-map}
    \zeta_r(z):=
    -2it\bigl(g_{r,+}(z)-g_{r,+}(q_l)\bigr).
\end{equation}
Since $g_{r,+}'(q_l)\neq0$, the map
$z\mapsto\zeta_r(z)$ is conformal near $q_l$,
with $\zeta_r(q_l)=0$.

\subsubsection{local parametrix }\

For \(z\in(q_l,q_r)\cap\mathcal U_r\), define
\begin{equation}
\label{eq:hr-definition}
h_r(z):=
e^{-2it g_{r,+}(q_l)}
a_+(z)a_-^*(z)\sqrt{\zeta_r(z)},
\end{equation}
where the square root is chosen to be positive.
By the endpoint behavior of the scattering coefficients,
\(h_r(z)\) extends analytically to \(\mathcal U_r\)
with \(h_r(q_l)>0\).

We introduce the parameter
\begin{equation}
\label{eq:gamma-r-definition}
\gamma_r(x,t):=
-\frac{\log h_r(q_l)}{2\log t},
\end{equation}
so that \(h_r(q_l)=t^{-2\gamma_r(x,t)}\).
A straightforward calculation gives
\begin{equation}
\label{eq:gamma-r-asymptotics}
\gamma_r(x,t)
=
\frac{\sqrt{q_r^2-q_l^2}
\bigl[-x-(4q_l^2+2q_r^2)t\bigr]}{\log t}
-\frac14
+O\left(\frac{1}{\log t}\right),
\qquad t\to\infty.
\end{equation}

For \(n\in\mathbb N_0\), we define
\begin{equation}
\label{eq:laguerre-degree-selection}
(m,j)=
\begin{cases}
(n,1),
& n\leq\gamma_r(x,t)\leq n+\dfrac12,\\[6pt]
(n+1,2),
& n+\dfrac12<\gamma_r(x,t)<n+1.
\end{cases}
\end{equation}

For \(z\in\mathcal U_r\setminus\mathbb R\), we seek
the right local parametrix in the following form,
where the outer parametrix
\(\mathcal M_{r_2}^{(\infty,n)}(z)\)
will be determined below.
\begin{equation}
\label{eq:laguerre-right-local}
Q_n^{(r)}(z)
=\mathcal M_{r_2}^{(\infty,n)}(z)
\left[
\begin{aligned}
&\zeta_r(z)^{m\sigma_3}
h_r(z)^{\widehat{\sigma}_3/2}
\left[
T_j(\zeta_r(z))
\mathcal M^{(\mathrm{Lag},m)}(\zeta_r(z))
\right],
&& \Im z>0,\\[6pt]
&(-i\sigma_2)
\zeta_r(z)^{m\sigma_3}
h_r(z)^{\widehat{\sigma}_3/2}
\left[
T_j(\zeta_r(z))
\mathcal M^{(\mathrm{Lag},m)}(\zeta_r(z))
\right](i\sigma_2),
&& \Im z<0,
\end{aligned}
\right.
\end{equation}
where
\[
T_j(\zeta):=
\begin{cases}
I-\dfrac{c_n}{\zeta}E_{21},
& j=1,\\[6pt]
I-\dfrac{1}{c_n\zeta}E_{12},
& j=2,
\end{cases}
\qquad
c_n=\frac{n!\,\Gamma(n+\tfrac32)}{2\pi i}.
\]
By construction, \(Q_n^{(r)}(z)\) satisfies the same jump
conditions as \(\mathcal M_r(z)\) in \(\mathcal U_r\).
By symmetry, we define the left local parametrix by
\begin{equation}
\label{eq:laguerre-left-local}
Q_n^{(l)}(z):=\sigma_1Q_n^{(r)}(-z)\sigma_1,
\qquad z\in-\mathcal U_r\setminus\mathbb R.
\end{equation}

\begin{rmk}

The factor $\zeta_r(z)^{m\sigma_3}$ compensates for
the leading power $\zeta_r(z)^{-m\sigma_3}$ in the
asymptotic expansion of the Laguerre model at infinity.
Furthermore, $T_1(\zeta)$ and $T_2(\zeta)$ eliminate
the $1/\zeta$ terms in the $(2,1)$ and $(1,2)$ entries
of the normalized Laguerre expansion, respectively,
ensuring uniform $O(t^{-1})$ matching for fixed $n$,
even when $\gamma_r(x,t)=n+\tfrac12$.

The outer parametrix $\mathcal M_{r_2}^{(\infty,n)}(z)$
is chosen to supply the constant jump $-i\sigma_2$
and to compensate for the singularities introduced by
$\zeta_r(z)^{m\sigma_3}$ and $T_j(\zeta_r(z))$ at $q_l$,
thereby ensuring that $Q_n^{(r)}(z)$ remains bounded
as $z\to q_l$.
\end{rmk}

\subsubsection{The outer parametrix for
\(\mathcal M_{r_2}^{(\infty,n)}(z)\)}
\label{subsubsec:laguerre-outer-parametrix}\

To construct the outer parametrix, we introduce
the scalar function
\begin{equation}
\label{eq:laguerre-eta-r}
\eta_r(z):=
\frac{R_r(z)+i\sqrt{q_r^2-q_l^2}}
     {R_r(z)-i\sqrt{q_r^2-q_l^2}}.
\end{equation}

\begin{rhp}
\label{rhp:laguerre-outer}
Find a \(2\times2\) matrix-valued function
\(\mathcal M_{r_2}^{(\infty,n)}(z)\)
satisfying the following conditions.
\begin{enumerate}[label=\textup{(\arabic*)},leftmargin=*]

\item
\(\mathcal M_{r_2}^{(\infty,n)}(z)\) is holomorphic in
\(\mathbb C\setminus[-q_r,q_r]\).

\item
For \(z\in(-q_r,q_r)\setminus\{\pm q_l\}\),
the boundary values satisfy
\begin{equation}
\label{eq:laguerre-outer-jump}
\mathcal M_{r_2,+}^{(\infty,n)}(z)
=
\mathcal M_{r_2,-}^{(\infty,n)}(z)
\begin{pmatrix}
0 & -1\\
1 & 0
\end{pmatrix}.
\end{equation}

\item
As \(z\to\infty\),
\[
\mathcal M_{r_2}^{(\infty,n)}(z)
=I+O(z^{-1}).
\]

\item
As \(z\to\pm q_r\),
\[
\mathcal M_{r_2}^{(\infty,n)}(z)
=O\bigl(|z\mp q_r|^{-1/4}\bigr).
\]
\end{enumerate}
\end{rhp}

We seek a solution of RH Problem~\ref{rhp:laguerre-outer} in the form
\begin{equation}
\label{eq:laguerre-outer-parametrix}
\mathcal M_{r_2}^{(\infty,n)}(z)
=
G_{r,n}^{(j)}(z)\mathcal E_r(z)
\eta_r(z)^{m\sigma_3},
\end{equation}
where
\begin{equation}
\label{eq:laguerre-rational-prefactor}
G_{r,n}^{(j)}(z)
=
I+\frac{A_{r,n}^{(j)}}{z-q_l}
-\frac{\sigma_1A_{r,n}^{(j)}\sigma_1}{z+q_l}.
\end{equation}
The residue matrices $A_{r,n}^{(j)}$, $j=1,2$,
will be determined in the error analysis below.

\subsubsection{The small-norm RHP  }\

In this subregion, we define the error matrix by
\begin{equation}
\label{eq:tr23-r2-error-matrix}
\mathcal M_{r_2}^{\mathrm{err}}(x,t;z)
:=
\begin{cases}
    \mathcal M_r(x,t;z)\bigl[Q_n^{(r)}(z)\bigr]^{-1},
    & z\in\mathcal U_r, \\[6pt]
    \mathcal M_r(x,t;z)\bigl[Q_n^{(l)}(z)\bigr]^{-1},
    & z\in-\mathcal U_r, \\[6pt]
    \mathcal M_r(x,t;z)
    \bigl[\mathcal M_{r_2}^{(\infty,n)}(z)\bigr]^{-1},
    & z\in\mathbb C\setminus
      \operatorname{cl}\bigl(\mathcal U_r\cup(-\mathcal U_r)\bigr),
\end{cases}
\end{equation}
where $\mathcal U_r$ is a sufficiently small fixed disk
centered at $q_l$. Since the local parametrices satisfy the same jumps as \(\mathcal M_r\)
inside the two disks, the jumps of \(\mathcal M_{r_2}^{\mathrm{err}}\)
on those arcs cancel. The resulting error matrix satisfies the
following RH problem.

\begin{rhp}
\label{rhp:tr23-r2-error}
Find a \(2\times2\) matrix-valued function
\(\mathcal M_{r_2}^{\mathrm{err}}(x,t;z)\) satisfying the following
conditions.
\begin{enumerate}[label=\textup{(\arabic*)},leftmargin=*]
    \item
    \(\mathcal M_{r_2}^{\mathrm{err}}(x,t;z)\) is holomorphic for
    \(z\in\mathbb C\setminus\Gamma_{r_2}^{\mathrm{err}}\), where
    \begin{equation}
    \label{eq:tr23-r2-error-contour}
        \Gamma_{r_2}^{\mathrm{err}}
        :=
        \partial\mathcal U_r \cup \partial(-\mathcal U_r)
        \cup
        \Bigl(
            \Gamma_r\setminus
            \operatorname{cl}\bigl(\mathcal U_r\cup(-\mathcal U_r)\bigr)
        \Bigr).
    \end{equation}

    \item
    \(\mathcal M_{r_2}^{\mathrm{err}}(x,t;z)\) satisfies the jump condition
    \[
        \mathcal M_{r_2,+}^{\mathrm{err}}(x,t;z)
        =
        \mathcal M_{r_2,-}^{\mathrm{err}}(x,t;z)\,
        \mathcal J_{r_2}^{\mathrm{err}}(x,t;z),
    \]
    where
    \begin{equation}
    \label{eq:tr23-r2-error-jumps}
    \mathcal J_{r_2}^{\mathrm{err}}(x,t;z)
    =
    \begin{cases}
        \mathcal M_{r_2}^{(\infty,n)}(z)
        \bigl[Q_n^{(r)}(z)\bigr]^{-1},
        & z\in\partial\mathcal U_r, \\[8pt]
        \mathcal M_{r_2}^{(\infty,n)}(z)
        \bigl[Q_n^{(l)}(z)\bigr]^{-1},
        & z\in\partial(-\mathcal U_r), \\[8pt]
        \mathcal M_{r_2,-}^{(\infty,n)}(z)\,
        \mathcal J_r(x,t;z)\,
        \bigl[\mathcal M_{r_2,+}^{(\infty,n)}(z)\bigr]^{-1},
        & z\in\Gamma_r\setminus
          \operatorname{cl}\bigl(\mathcal U_r\cup(-\mathcal U_r)\bigr).
    \end{cases}
    \end{equation}

    \item
    As \(z\to\infty\) ,
    \begin{equation}
    \label{eq:tr23-r2-error-at-infinity}
        \mathcal M_{r_2}^{\mathrm{err}}(x,t;z)
        =
        I+\frac{\mathcal M_{r_2,1}^{\mathrm{err}}(x,t)}{z}
        +O(z^{-2}).
    \end{equation}
\end{enumerate}
\end{rhp}

\ifdefined\figure
  \let\finishLaguerreErrorContour\relax
\else
  \documentclass{amsart}
  \usepackage{amssymb,graphicx,tikz}
  \usetikzlibrary{arrows.meta,decorations.markings}
  \def\finishLaguerreErrorContour{\end{document}}
  \begin{document}
\fi
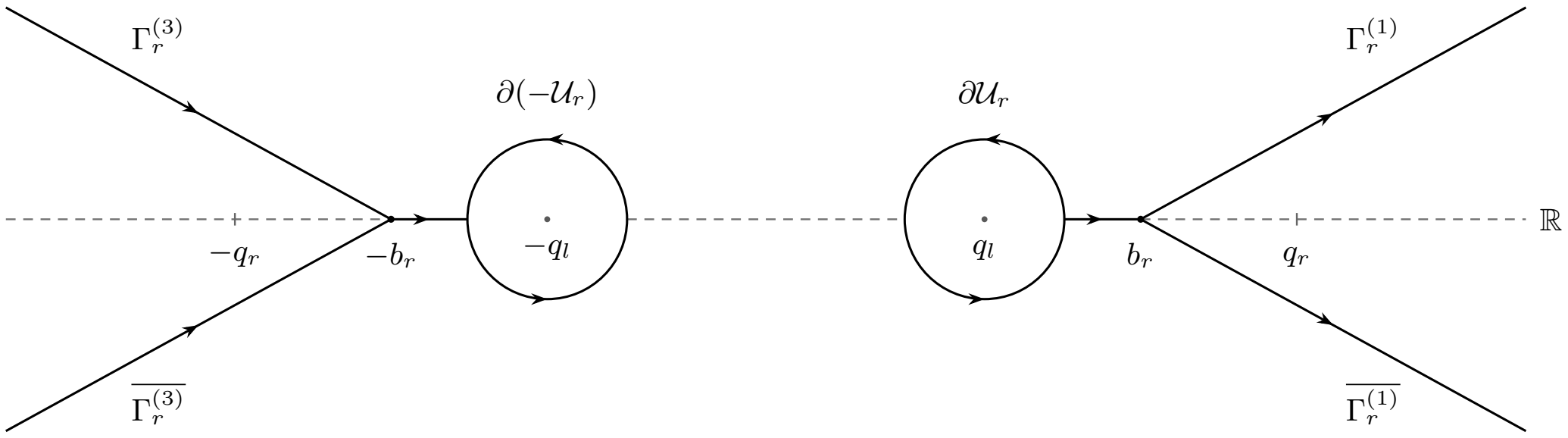
\begin{figure}[htbp]
\centering
\resizebox{0.85\linewidth}{!}{%
\begin{tikzpicture}[
    x=1bp,y=1bp,font=\small,
    every node/.style={inner sep=0pt,outer sep=0pt},
    mid arrow/.style={decoration={markings,mark=at position .5 with
      {\arrow{Stealth[length=4.6bp,width=3.3bp]}}},postaction={decorate}},
    jump/.style={line width=.67bp,mid arrow},
    matching circle/.style={line width=.67bp,decoration={markings,
      mark=at position .25 with {\arrow{Stealth[length=4.6bp,width=3.3bp]}},
      mark=at position .75 with {\arrow{Stealth[length=4.6bp,width=3.3bp]}}},
      postaction={decorate}},
    identity/.style={draw=black!55,line width=.52bp,
                     dash pattern=on 2.8bp off 2.2bp}
]
\def\qLeft{63}
\def\qRight{153}
\pgfmathsetmacro{\lensVertex}{(\qLeft+\qRight)/2}
\def\diskRadius{23}
\def\reach{219}
\def\lipHeight{61}

\draw[identity] (-\reach,0) -- (-\lensVertex,0);
\draw[jump] (-\lensVertex,0) -- ({-\qLeft-\diskRadius},0);
\draw[identity] ({-\qLeft+\diskRadius},0) -- ({\qLeft-\diskRadius},0);
\draw[jump] ({\qLeft+\diskRadius},0) -- (\lensVertex,0);
\draw[identity] (\lensVertex,0) -- (\reach,0);
\node[right=4bp] at (\reach,0) {$\mathbb R$};

\foreach \sgn in {-1,1}{
    \draw[jump] (-\reach,{\sgn*\lipHeight}) -- (-\lensVertex,0);
    \draw[jump] (\lensVertex,0) -- (\reach,{\sgn*\lipHeight});
}

\foreach \sgn/\centerLabel/\boundaryLabel in {
    -1/{-q_l}/{\partial(-\mathcal U_r)},1/{q_l}/{\partial\mathcal U_r}}{
    \draw[matching circle] ({\sgn*\qLeft+\diskRadius},0)
      arc[start angle=0,end angle=360,radius=\diskRadius bp];
    \fill[black!65] ({\sgn*\qLeft},0) circle[radius=.85bp];
    \node[anchor=base] at ({\sgn*\qLeft},-10) {$\centerLabel$};
    \node at ({\sgn*\qLeft},36) {$\boundaryLabel$};
}
\foreach \sgn/\vertexLabel/\rightLabel in {
    -1/{-b_r}/{-q_r},1/{b_r}/{q_r}}{
    \fill ({\sgn*\lensVertex},0) circle[radius=1bp];
    \node[anchor=base] at ({\sgn*\lensVertex},-13) {$\vertexLabel$};
    \draw[black!60,line width=.52bp] ({\sgn*\qRight},-1.8)
      -- ({\sgn*\qRight},1.8);
    \node[anchor=base] at ({\sgn*\qRight},-12) {$\rightLabel$};
}
\foreach \sgn/\idx in {-1/3,1/1}{
    \node at ({\sgn*175}, 53) {$\Gamma_r^{(\idx)}$};
    \node at ({\sgn*175},-53) {$\overline{\Gamma_r^{(\idx)}}$};
}
\end{tikzpicture}%
}
\caption{Jump contour \(\Gamma_{r_2}^{\mathrm{err}}\) for the error matrix
\(\mathcal M_{r_2}^{\mathrm{err}}\) in the \(z\)-plane.}
\label{fig:tr23-r2-error-contour}
\end{figure}
\finishLaguerreErrorContour

\subsubsection{Error estimates for \(n\leq\gamma_r(x,t)<n+1\)}
\label{subsubsec:laguerre-error-estimates}\

Fix \(n\in\mathbb N_0\) and write \(\gamma_r=\gamma_r(x,t)\).
Recall that \((m,j)=(n,1)\) for \(n\leq\gamma_r\leq n+\tfrac12\)
and \((m,j)=(n+1,2)\) for \(n+\tfrac12<\gamma_r<n+1\).
We first determine \(A_{r,n}^{(j)}\) by requiring the upper-half-plane
branch of
\[
 G_{r,n}^{(j)}(z)\mathcal E_r(z)
 \bigl(\eta_r(z)\zeta_r(z)\bigr)^{m\sigma_3}
 h_r(z)^{\sigma_3/2}T_j\bigl(\zeta_r(z)\bigr)
\]
to extend holomorphically to \(q_l\).
Setting the coefficients of \((z-q_l)^{-2}\) and \((z-q_l)^{-1}\)
in its Laurent expansion equal to zero gives
\begin{equation}
\label{eq:laguerre-residues}
\begin{aligned}
 A_{r,n}^{(1)}
 &=
 \frac{-2i(q_r^2-q_l^2)u_n}{1+2q_ru_n+q_l^2u_n^2}
 \Bigl[(1+q_ru_n)I+u_n\sqrt{q_r^2-q_l^2}\,\sigma_1\Bigr]
 \mathcal E_{r,+}(q_l)E_{21}
 \bigl[\mathcal E_{r,+}(q_l)\bigr]^{-1},\\[5pt]
 A_{r,n}^{(2)}
 &=
 \frac{2i(q_r^2-q_l^2)}{q_l^2(1+2q_ru_n+q_l^2u_n^2)}
 \Bigl[(q_l^2u_n+q_r)I-\sqrt{q_r^2-q_l^2}\,\sigma_1\Bigr]
 \mathcal E_{r,+}(q_l)E_{12}
 \bigl[\mathcal E_{r,+}(q_l)\bigr]^{-1},
\end{aligned}
\end{equation}
where
\[
 u_n:=
 \frac{ic_n}{2(q_r^2-q_l^2)\zeta_r'(q_l)h_r(q_l)}
 \left(\frac{q_l}{2(q_r^2-q_l^2)\zeta_r'(q_l)}\right)^{2n}.
\]
Since \(u_n>0\), both residue matrices are uniformly bounded.
The pole cancellation at \(\pm q_l\) and the normalization at infinity
imply that \(\det G_{r,n}^{(j)}\equiv1\).
Thus the outer parametrix and its inverse are uniformly bounded on
both matching circles.

We now estimate the matching error. By \eqref{eq:laguerre-model-first-coefficients},
we have
\[
 \bigl(\mathcal M_1^{(\mathrm{Lag},n)}\bigr)_{21}=c_n,
 \qquad
 \bigl(\mathcal M_1^{(\mathrm{Lag},n+1)}\bigr)_{12}=c_n^{-1}.
\]
Thus, $T_1$ and $T_2$ cancel the $\zeta^{-1}$ terms
in the $(2,1)$ and $(1,2)$ entries of the normalized
Laguerre expansions, respectively.
It follows that
\begin{equation}
\label{eq:laguerre-corrected-expansion}
 T_j(\zeta)\mathcal M^{(\mathrm{Lag},m)}(\zeta)\zeta^{m\sigma_3}
 = I+
 \begin{pmatrix}
   O(\zeta^{-1}) & O(\zeta^{-j})\\
   O(\zeta^{j-3}) & O(\zeta^{-1})
 \end{pmatrix},
 \qquad \zeta\to\infty.
\end{equation}
On the fixed circle \(\partial\mathcal U_r\), we have
\[
 |\zeta_r(z)|^{\pm1}=O(t^{\pm1}),\qquad
 |h_r(z)|^{\pm1}=O(t^{\mp2\gamma_r}).
\]
For \(z\in\partial\mathcal U_r\cap\mathbb C_+\),
diagonal conjugation in \eqref{eq:laguerre-corrected-expansion} gives
\begin{equation}
\label{eq:laguerre-matching-uniform}
\begin{aligned}
 \bigl[\mathcal M_{r_2}^{(\infty,n)}(z)\bigr]^{-1}Q_n^{(r)}(z)
 &=
 \zeta_r(z)^{m\sigma_3}h_r(z)^{\sigma_3/2}
 T_j\bigl(\zeta_r(z)\bigr)
 \mathcal M^{(\mathrm{Lag},m)}\bigl(\zeta_r(z)\bigr)
 h_r(z)^{-\sigma_3/2}\\
 &=I+
 \begin{pmatrix}
   O(t^{-1}) & O(t^{2(m-\gamma_r)-j})\\
   O(t^{j-3-2(m-\gamma_r)}) & O(t^{-1})
 \end{pmatrix}
 =I+O(t^{-1}).
\end{aligned}
\end{equation}
Conjugation by \(-i\sigma_2\) gives the same estimate on the lower
semicircle. By symmetry, the estimate also holds for \(Q_n^{(l)}\)
on \(\partial(-\mathcal U_r)\setminus\mathbb R\).

Since both circles have fixed length and the remaining jumps are
exponentially close to \(I\) in \(L^p\), we obtain
\begin{equation}
\label{eq:laguerre-error-jump-lp}
 \bigl\|\mathcal J_{r_2}^{\mathrm{err}}-I\bigr\|_{
 L^p(\Gamma_{r_2}^{\mathrm{err}})}
 \leq C_n t^{-1},
 \qquad p=1,2,\infty,
\end{equation}
uniformly for \(n\leq\gamma_r(x,t)<n+1\) as \(t\to\infty\).

\subsubsection{Reconstruction of the solution}
\label{subsubsec:r2-reconstruction}\

Fix \(0<q_l<q_r\) and \(n\in\mathbb N_0\).
We reconstruct \(q(x,t)\) throughout the range
\(n\leq\gamma_r(x,t)<n+1\).
By the small-norm RH theorem and the jump estimates in the
preceding two subsubsections, the coefficient at infinity satisfies
\[
\mathcal M_{r_2,1}^{\mathrm{err}}(x,t)=O(t^{-1}).
\]

Let \(j=1\) for \(n\leq\gamma_r(x,t)\leq n+\tfrac12\) and
\(j=2\) for \(n+\tfrac12<\gamma_r(x,t)<n+1\).
Expanding \(G_{r,n}^{(j)}\) at infinity gives
\[
G_{r,n}^{(j)}(z)
=I+\frac{A_{r,n}^{(j)}-\sigma_1A_{r,n}^{(j)}\sigma_1}{z}
+O(z^{-2}).
\]
Thus the reconstruction formula gives
\begin{equation}
\label{eq:r2-reconstruction-residue}
q(x,t)
=q_r+2i\left[
  \bigl(A_{r,n}^{(j)}\bigr)_{12}
  -\bigl(A_{r,n}^{(j)}\bigr)_{21}
\right]+O(t^{-1}).
\end{equation}

Substituting the explicit residue matrices, we obtain in both cases
\[
2i\left[
  \bigl(A_{r,n}^{(j)}\bigr)_{12}
  -\bigl(A_{r,n}^{(j)}\bigr)_{21}
\right]
=-\frac{4(q_r^2-q_l^2)u_n}
        {1+2q_r u_n+q_l^2u_n^2},
\qquad j=1,2.
\]
Since \(u_n>0\) and
\(u_n^{-1}+q_l^2u_n=2q_l\cosh\!\bigl(\log(q_lu_n)\bigr)\),
it follows that
\begin{equation}
\label{eq:r2-reconstructed-solution}
q(x,t)
=q_r-\frac{2(q_r^2-q_l^2)}
          {q_r+q_l\cosh\!\bigl(\log(q_lu_n)\bigr)}
+O(t^{-1}),
\qquad t\to\infty,
\end{equation}
uniformly for \(n\leq\gamma_r(x,t)<n+1\), where
\[
q_lu_n
=\frac{i c_n}{h_r(q_l)}
 \left(
   \frac{q_l}{2(q_r^2-q_l^2)\zeta_r'(q_l)}
 \right)^{2n+1}.
\]
We now derive the finite-sum representation
\eqref{eq:transition-ii-soliton-train}.
Let \(N\) be a fixed nonnegative integer satisfying
\[
    N>B_1\sqrt{q_r^2-q_l^2}-\frac54.
\]
By \eqref{eq:gamma-r-asymptotics}, we have
\[
    -\frac14\leq\gamma_r(x,t)<N+1
\]
uniformly in the region considered in
Subsection~\ref{subsec:transition-ii-finite-laguerre}
for all sufficiently large \(t\).
Set \(k=\max\{0,\lfloor\gamma_r(x,t)\rfloor\}\).
Then \(0\leq k\leq N\).
By \eqref{eq:gamma-r-definition},
\(h_r(q_l)=t^{-2\gamma_r(x,t)}\).
Since \(\zeta_r'(q_l)/t\) is uniformly bounded above
and away from zero, the formula for \(u_n\) following
\eqref{eq:r2-reconstructed-solution} gives
\[
    (q_lu_n)^{\pm1}
    =O\!\left(t^{\pm(2\gamma_r(x,t)-2n-1)}\right),
    \qquad 0\leq n\leq N.
\]
In particular, \(q_lu_n=O(t^{-1})\) for \(n>k\)
and \((q_lu_n)^{-1}=O(t^{-1})\) for \(n<k\)
. It follows that 
\[
    \sum_{\substack{0\leq n\leq N\\ n\neq k}}
    \frac{2(q_r^2-q_l^2)}
         {q_r+q_l\cosh\!\bigl(\log(q_lu_n)\bigr)}
    =O(t^{-1}).
\]
Combining this estimate with
\eqref{eq:r2-reconstructed-solution} at \(n=k\)
,
we conclude that
\[
    q(x,t)=q_r-
    \sum_{n=0}^{N}
    \frac{2(q_r^2-q_l^2)}
         {q_r+q_l\cosh\!\bigl(\log(q_lu_n)\bigr)}
    +O(t^{-1}),\qquad t\to\infty,
\]
uniformly throughout this subregion.
This proves \eqref{eq:transition-ii-soliton-train}
in Theorem~\ref{thm:intro-mkdv-transition-ii}.
\begin{rmk}
For \(n=0\), the reconstruction formula above extends uniformly
to \(-\tfrac14\leq\gamma_r(x,t)<1\).
\end{rmk}

\subsection{Mesoscopic transition subregion}
\label{subsec:transition-ii-mesoscopic-laguerre}\

We now consider the subregion of
$\mathcal{T}_{\mathrm{II}}$ defined by
\[
    B_1\log t
    < -x-(4q_l^2+2q_r^2)t
    \leq 12\beta_+ t^{\sigma_0}\log t,
\]
where $\beta_+>0$ and $\tfrac23<\sigma_0<\tfrac34$
are fixed, and
$B_1>5/(4\sqrt{q_r^2-q_l^2})$
is the same constant as in
Subsection~\ref{subsec:transition-ii-finite-laguerre}.

\subsubsection{The corrected local coordinate and the choice of degree $n$}
\label{subsubsec:trii-meso-degree}\

Since both the coefficients and the remainder in the
large-\(\zeta\) expansion of
\(\mathcal M^{(\mathrm{Lag},n)}(\zeta)\) depend on \(n\),
the matching estimates obtained in Subsection~\ref{subsec:transition-ii-finite-laguerre}
are no longer uniform in \(n\).
To overcome this difficulty, we seek a modified local conformal coordinate
\(\widehat\zeta_r(z)\) satisfying
\begin{equation}
\label{eq:modified-local-coordinate}
\begin{aligned}
    \widehat\zeta_r(z)
    =
    \zeta_r(z)+2n\Bigg[
        \log\left(
            -\frac{\eta_{r,+}(z)\widehat\zeta_r(z)}{t}
        \right)
        +\mathcal A_{r,+}(z)-Q_r
        -\frac{n}{\widehat\zeta_r(z)}
        -\frac{n^2}{\widehat\zeta_r(z)^2}
    \Bigg],
\end{aligned}
\end{equation}
where
\begin{equation}
\label{eq:modified-scalar-correction}
    \mathcal A_r(z)
    :=
    \frac{R_r(z)}{i\sqrt{q_r^2-q_l^2}}
    \left(
        \frac{a_{r,1}}{z^2-q_l^2}
        +\frac{a_{r,2}}{(z^2-q_l^2)^2}
    \right).
\end{equation}
The existence of the modified local conformal
coordinate $\widehat{\zeta}_r(z)$ follows from
the same normal form construction as in
Bertola and Minakov~\citep[Lemma~5.2]{Minakov2019}.
The coefficients \(a_{r,2}\), \(a_{r,1}\), and \(Q_r\)
are uniquely determined by requiring the coefficients
of \((z-q_l)^{-2}\), \((z-q_l)^{-1}\), and the
constant term in the Laurent expansion of the
bracketed expression in
\eqref{eq:modified-local-coordinate}
at \(q_l\) to vanish. Moreover
\[
\begin{aligned}
    \widehat\zeta_r(z)
    &=
    \zeta_r(z)
    \left(1+O\!\left(\frac nt\right)\right),\quad
    a_{r,1}
    =O\!\left(\frac nt\right),
    \qquad
    a_{r,2}=O\!\left(\frac{n^2}{t^2}\right),
    \\
    Q_r
    &=
    \log\left(
        \frac{2(q_r^2-q_l^2)\zeta_r'(q_l)}
        {q_lt}
    \right)
    +O\!\left(\frac nt\right).
\end{aligned}
\]

To preserve the original jump conditions under the
modified conformal coordinate, we introduce the scalar
function
\begin{equation}
\label{eq:modified-H-r}
    H_r(z):=
    \frac{1}{h_r(z)}
    \left(
        \frac{\zeta_r(z)}
             {\widehat{\zeta}_r(z)}
    \right)^{1/2},
\end{equation}
where the square root is chosen to be positive at $q_l$.
Since both $\zeta_r(z)$ and $\widehat{\zeta}_r(z)$
have a simple zero at $q_l$, $H_r(z)$ extends
analytically to $\mathcal U_r$.
For a sufficiently large fixed $C>0$ and each integer
$1\leq n\leq\lceil Ct^{\sigma_0}\rceil$, define
\begin{equation}
\label{eq:mesoscopic-Sn}
    S_n:=
    H_r(q_l)
    \frac{n^{2n+1/2}}
    {t^{2n}\exp\{2n(Q_r+1)\}}.
\end{equation}
The following lemma determines the degree of the
Laguerre model and provides the estimates needed
for the subsequent error analysis.

\begin{lem}
\label{lem:mesoscopic-degree}
For sufficiently large $t$, uniformly in the region
\[
    B_1\log t<-x-(4q_l^2+2q_r^2)t
    \leq 12\beta_+t^{\sigma_0}\log t,
\]
there exists a unique integer
$1\leq n<\lceil Ct^{\sigma_0}\rceil$ such that
\begin{equation}
\label{eq:mesoscopic-degree}
    S_n\geq 1>S_{n+1}.
\end{equation}
Moreover,
\begin{equation}
\label{eq:mesoscopic-degree-estimates}
    n=O\left(
    \frac{-x-(4q_l^2+2q_r^2)t}{\log t}
    \right),
    \qquad
    1\leq S_n\leq C_1\left(\frac{t}{n}\right)^2,
\end{equation}
where $C_1>0$ is independent of $x$ and $t$.
\end{lem}

\begin{proof}
By the endpoint behavior of $h_r(q_l)$ and the
definition of $H_r(q_l)$, we have
\[
\begin{aligned}
    \log S_n
    =
    2\sqrt{q_r^2-q_l^2}
    \bigl[-x-(4q_l^2+2q_r^2)t\bigr]
    -\left(2n+\frac12\right)\log\frac{t}{n}
    -2n(Q_r+1)+O(1).
\end{aligned}
\]
Since $B_1>5/(4\sqrt{q_r^2-q_l^2})$ and $Q_r=O(1)$,
it follows that
\[
    S_1>1,\qquad
    S_{\lceil Ct^{\sigma_0}\rceil}<1
\]
for sufficiently large $C$ and $t$.

Moreover, the analytic dependence of the modified
coordinate and the associated scalar coefficients
on $n/t$, with uniformly bounded first derivatives,
implies that
\[
    Q_r(n+1)-Q_r(n)=O(t^{-1}).
\]
Consequently,
\[
    \log\frac{S_{n+1}}{S_n}
    =-2\log\frac{t}{n}+O(1),
\]
and hence
\[
    \frac{S_{n+1}}{S_n}
    =O\left(\frac{n^2}{t^2}\right)=o(1),
    \qquad
    \frac{S_n}{S_{n+1}}
    =O\left(\frac{t^2}{n^2}\right),
\]or $1\leq n<\lceil Ct^{\sigma_0}\rceil$.
Thus, $S_n$ is strictly decreasing in $n$ for
sufficiently large $t$, which proves the existence
and uniqueness of the integer $n$ satisfying
\eqref{eq:mesoscopic-degree}.

Combining the above estimate with
\eqref{eq:mesoscopic-degree}, we obtain
\[
    1\leq S_n\leq C_1\left(\frac{t}{n}\right)^2.
\]
In particular, $\log S_n=O(\log(t/n))$.
Substituting this bound into the expression for
$\log S_n$ and using
$\log t=O(\log(t/n))$, we conclude that
\[
    n=O\left(
    \frac{-x-(4q_l^2+2q_r^2)t}{\log t}
    \right).
\]
This completes the proof.
\end{proof}
\begin{rmk}
Throughout the remainder of Subsection~\ref{subsec:transition-ii-mesoscopic-laguerre},
\(n=n(x,t)\) denotes the unique integer determined by
Lemma~\ref{lem:mesoscopic-degree}.
All quantities depending on \(n\) are evaluated at this value.
\end{rmk}

\subsubsection{Local parametrices and the error matrix}
\label{subsubsec:mesoscopic-local-parametrices}\

To obtain a uniform matching estimate throughout
this region, we introduce the modified triangular factor
\begin{equation}
\label{eq:mesoscopic-triangular-factor}
    \widehat T_n(\zeta)
    :=
    \left(I-\frac{c_n}{\zeta}E_{21}\right)
    \left(I+\tau_n\frac{2n+\tfrac32}{c_n}E_{12}\right),
\end{equation}
where
\[
    \tau_n:=\frac{nS_n}{t+nS_n},
    \qquad
    c_n:=\frac{n!\,\Gamma(n+\tfrac32)}{2\pi i}.
\]

For $z\in\mathcal U_r\setminus\mathbb R$, define
the right local parametrix by
\begin{equation}
\label{eq:mesoscopic-right-local}
\begin{aligned}
    \widehat Q_n^{(r)}(z)
    ={}&
    \widehat G_{r,n}(z)\mathcal E_{r,+}(z)
    \left[
        \frac{(-t)^n e^{nQ_r}}{\sqrt{H_r(z)}}
    \right]^{\sigma_3}\\
    &\times
    \widehat T_n\bigl(\widehat\zeta_r(z)\bigr)
    \mathcal M^{(\mathrm{Lag},n)}
    \bigl(\widehat\zeta_r(z)\bigr)
    \left[
        \sqrt{H_r(z)}
        e^{(\widehat\zeta_r(z)-\zeta_r(z))/2}
    \right]^{\sigma_3}
    \begin{cases}
        I, & \Im z>0,\\[4pt]
        i\sigma_2, & \Im z<0.
    \end{cases}
\end{aligned}
\end{equation}
where
\begin{equation}
\label{eq:mesoscopic-rational-correction}
    \widehat G_{r,n}(z)
    :=
    I+\frac{\widehat A_{r,n}}{z-q_l}
    -\frac{\sigma_1\widehat A_{r,n}\sigma_1}{z+q_l}.
\end{equation}
To ensure that $\widehat Q_n^{(r)}(z)$ remains bounded
as $z\to q_l$, we determine $\widehat A_{r,n}$ by
requiring the matrix-valued function
\[
    \widehat G_{r,n}(z)\mathcal E_{r,+}(z)
    \left[
        \frac{(-t)^n e^{nQ_r}}{\sqrt{H_r(z)}}
    \right]^{\sigma_3}
    \widehat T_n\bigl(\widehat\zeta_r(z)\bigr)
\]
to extend holomorphically to $q_l$. Following the same pole cancellation procedure as in
Subsection~\ref{subsubsec:laguerre-error-estimates} for \(j=1\), we obtain
\begin{equation}
\label{eq:mesoscopic-residue}
    \widehat A_{r,n}
    =
    \left.A_{r,n}^{(1)}\right|_{\displaystyle
    u_n=\frac{ic_nH_r(q_l)}
    {2(q_r^2-q_l^2)\widehat\zeta_r'(q_l)
    t^{2n}e^{2nQ_r}}},
\end{equation}
where \(A_{r,n}^{(1)}\) is given by \eqref{eq:laguerre-residues}.
By symmetry, we define the left local parametrix by
\begin{equation}
\label{eq:mesoscopic-left-local}
    \widehat Q_n^{(l)}(z)
    :=\sigma_1\widehat Q_n^{(r)}(-z)\sigma_1,
    \qquad
    z\in(-\mathcal U_r)\setminus\mathbb R.
\end{equation}

We define the outer parametrix by
\begin{equation}
\label{eq:mesoscopic-outer-parametrix}
    \mathcal M_{r_3}^{(\infty,n)}(z)
    :=
    \widehat G_{r,n}(z)
    \mathcal E_r(z)
    \eta_r(z)^{n\sigma_3}
    e^{n\mathcal A_r(z)\sigma_3}
\end{equation}
and error
matrix by
\begin{equation}
\label{eq:mesoscopic-error-matrix}
    \mathcal M_{r_3}^{\mathrm{err}}(x,t;z)
    :=
    \mathcal M_r(x,t;z)
    \begin{cases}
        \bigl[\widehat Q_n^{(r)}(z)\bigr]^{-1},
        & z\in\mathcal U_r,\\[8pt]
        \bigl[\widehat Q_n^{(l)}(z)\bigr]^{-1},
        & z\in-\mathcal U_r,\\[8pt]
        \bigl[\mathcal M_{r_3}^{(\infty,n)}(z)\bigr]^{-1},
        & z\in\mathbb C\setminus
        \operatorname{cl}\bigl(
            \mathcal U_r\cup(-\mathcal U_r)
        \bigr).
    \end{cases}
\end{equation}

The resulting error matrix satisfies the following RH problem.

\begin{rhp}
\label{rhp:mesoscopic-error}
The matrix $\mathcal M_{r_3}^{\mathrm{err}}(x,t;z)$
satisfies the following conditions.
\begin{enumerate}[label=\textup{(\arabic*)},leftmargin=*]

    \item
    $\mathcal M_{r_3}^{\mathrm{err}}$ is holomorphic in
    $\mathbb C\setminus\Gamma_{r_3}^{\mathrm{err}}$, where
    \begin{equation}
    \label{eq:mesoscopic-error-contour}
        \Gamma_{r_3}^{\mathrm{err}}
        :=
        \partial\mathcal U_r
        \cup\partial(-\mathcal U_r)
        \cup
        \Bigl(
            \Gamma_r\setminus
            \operatorname{cl}\bigl(
                \mathcal U_r\cup(-\mathcal U_r)
            \bigr)
        \Bigr).
    \end{equation}

    \item
    At each regular point of $\Gamma_{r_3}^{\mathrm{err}}$,
    the boundary values satisfy
    \[
        \mathcal M_{r_3,+}^{\mathrm{err}}(x,t;z)
        =
        \mathcal M_{r_3,-}^{\mathrm{err}}(x,t;z)
        \mathcal J_{r_3}^{\mathrm{err}}(x,t;z),
    \]
    where
    \begin{equation}
    \label{eq:mesoscopic-error-jumps}
        \mathcal J_{r_3}^{\mathrm{err}}(x,t;z)
        =
        \begin{cases}
            \mathcal M_{r_3}^{(\infty,n)}(z)
            \bigl[\widehat Q_n^{(r)}(z)\bigr]^{-1},
            & z\in\partial\mathcal U_r,\\[8pt]
            \mathcal M_{r_3}^{(\infty,n)}(z)
            \bigl[\widehat Q_n^{(l)}(z)\bigr]^{-1},
            & z\in\partial(-\mathcal U_r),\\[8pt]
            \mathcal M_{r_3,-}^{(\infty,n)}(z)
            \mathcal J_r(x,t;z)
            \bigl[\mathcal M_{r_3,+}^{(\infty,n)}(z)\bigr]^{-1},
            & z\in\Gamma_r\setminus
            \operatorname{cl}\bigl(
                \mathcal U_r\cup(-\mathcal U_r)
            \bigr).
        \end{cases}
    \end{equation}

    \item
    As $z\to\infty$ away from $\Gamma_{r_3}^{\mathrm{err}}$,
    \begin{equation}
    \label{eq:mesoscopic-error-infinity}
        \mathcal M_{r_3}^{\mathrm{err}}(x,t;z)
        =
        I+\frac{\mathcal M_{r_3,1}^{\mathrm{err}}(x,t)}{z}
        +O(z^{-2}).
    \end{equation}

\end{enumerate}
\end{rhp}

\subsubsection{Error estimates}
\label{subsubsec:mesoscopic-error-estimates}\

We now estimate the matching error on
\(\partial\mathcal U_r\).
By \eqref{eq:hr-definition} and \eqref{eq:modified-H-r},
together with the estimate
$\widehat\zeta_r(z)/\zeta_r(z)=1+O(n/t)$,
we have
\[
    \left|
    \frac{H_r(z)}{H_r(q_l)}
    \right|^{\pm1}=O(1),
    \qquad z\in\partial\mathcal U_r.
\]
Using Stirling's formula,
\eqref{eq:mesoscopic-Sn} and
Lemma~\ref{lem:mesoscopic-degree}, we obtain
\begin{equation}
\label{eq:mesoscopic-scaling}
\begin{gathered}
    |c_n|^{\pm1}
    =O\left(
        \left(n^{2n+3/2}e^{-2n}\right)^{\pm1}
    \right),
    \qquad
    1\leq S_n\leq C\left(\frac{t}{n}\right)^2,\qquad
    \left(
        \frac{t^{2n}e^{2nQ_r}}{|H_r(z)|}
    \right)^{\pm1}
    =O\left(
        \left(\frac{|c_n|}{nS_n}\right)^{\pm1}
    \right).
\end{gathered}
\end{equation}
Moreover, exponentiating \eqref{eq:modified-local-coordinate} gives
\begin{equation}
\label{eq:mesoscopic-scalar-matching}
    \frac{
        (-t)^ne^{nQ_r}
        e^{(\widehat\zeta_r(z)-\zeta_r(z))/2}
    }{
        \bigl(\eta_{r,+}(z)\widehat\zeta_r(z)\bigr)^n
        e^{n\mathcal A_{r,+}(z)}
    }
    =
    \exp\!\left(
        -\frac{n^2}{\widehat\zeta_r(z)}
        -\frac{n^3}{\widehat\zeta_r(z)^2}
    \right).
\end{equation}
Thus \eqref{eq:mesoscopic-scalar-matching} cancels the
first two terms.
Since \(n^4/t^3=o(1)\), the diagonal entries satisfy
\begin{equation}
\label{eq:mesoscopic-uniform-model}
\begin{aligned}
    &\operatorname{diag}\bigl(
        \mathcal M_{11}^{(\mathrm{Lag},n)},
        \mathcal M_{22}^{(\mathrm{Lag},n)}
    \bigr)
    \widehat\zeta_r(z)^{n\sigma_3}
    \exp\!\left[
        -\left(
            \frac{n^2}{\widehat\zeta_r(z)}
            +\frac{n^3}{\widehat\zeta_r(z)^2}
        \right)\sigma_3
    \right]
    \\
    &\qquad=
    \bigl(I+O(n/t)\bigr)
    \bigl(I+O(n^4/t^3)\bigr)
    \\
    &\qquad=
    I+O\!\left(\frac nt+\frac{n^4}{t^3}\right).
\end{aligned}
\end{equation}
Moreover, a direct calculation using
\eqref{eq:mesoscopic-triangular-factor}
and the same uniform expansion gives
\begin{equation}
\label{eq:mesoscopic-laguerre-factorization}
\begin{aligned}
    &\widehat T_n\mathcal M^{(\mathrm{Lag},n)}
    \\
    &\quad=
    \begin{pmatrix}
        \displaystyle
        \frac{[\widehat T_n\mathcal M^{(\mathrm{Lag},n)}]_{11}}
             {\mathcal M_{11}^{(\mathrm{Lag},n)}}
        &
        \displaystyle
        \frac{[\widehat T_n\mathcal M^{(\mathrm{Lag},n)}]_{12}}
             {\mathcal M_{22}^{(\mathrm{Lag},n)}}
        \\[12pt]
        \displaystyle
        \frac{[\widehat T_n\mathcal M^{(\mathrm{Lag},n)}]_{21}}
             {\mathcal M_{11}^{(\mathrm{Lag},n)}}
        &
        \displaystyle
        \frac{[\widehat T_n\mathcal M^{(\mathrm{Lag},n)}]_{22}}
             {\mathcal M_{22}^{(\mathrm{Lag},n)}}
    \end{pmatrix}
    \operatorname{diag}\left(
        \mathcal M_{11}^{(\mathrm{Lag},n)},
        \mathcal M_{22}^{(\mathrm{Lag},n)}
    \right)
    \\
    &\quad=
    \begin{pmatrix}
        1+O(n/t)
        &
        \displaystyle
        O\!\left(
            \frac{n}{|c_n|}
            \left(\tau_n+\frac nt\right)
        \right)
        \\[10pt]
        \displaystyle
        O\!\left(
            |c_n|\left[
                (1-\tau_n)\frac n{t^2}
                +\frac{n^2}{t^3}
            \right]
        \right)
        &
        1+O(n/t)
    \end{pmatrix}
    \operatorname{diag}\left(
        \mathcal M_{11}^{(\mathrm{Lag},n)},
        \mathcal M_{22}^{(\mathrm{Lag},n)}
    \right).
\end{aligned}
\end{equation}
By \eqref{eq:mesoscopic-scaling} and the definition
of $\tau_n$, we obtain
\[
    \frac{\tau_n}{S_n}
    =\frac{n}{t+nS_n}
    \leq\frac nt,
    \qquad
    S_n(1-\tau_n)\frac{n^2}{t^2}
    =\tau_n\frac nt
    \leq\frac nt,
    \qquad
    S_n\frac{n^3}{t^3}
    \leq C\frac nt.
\]
Combining \eqref{eq:mesoscopic-right-local} and
\eqref{eq:mesoscopic-outer-parametrix} with
\eqref{eq:mesoscopic-scalar-matching}--%
\eqref{eq:mesoscopic-laguerre-factorization},
we obtain, for \(z\in\partial\mathcal U_r\cap\mathbb C_+\),
\begin{equation}
\label{eq:mesoscopic-exact-matching}
\begin{aligned}
    &\widehat Q_n^{(r)}(z)
    \bigl[\mathcal M_{r_3}^{(\infty,n)}(z)\bigr]^{-1}
    \\
    &\quad=
    \widehat G_{r,n}(z)\mathcal E_{r,+}(z)
    \left(
        \frac{(-t)^ne^{nQ_r}}{\sqrt{H_r(z)}}
    \right)^{\widehat\sigma_3}
    \bigl[
        \widehat T_n\mathcal M^{(\mathrm{Lag},n)}
    \bigr]
    \\
    &\qquad{}\times
    \widehat\zeta_r(z)^{n\sigma_3}
    \exp\!\left[
        -\left(
            \frac{n^2}{\widehat\zeta_r(z)}
            +\frac{n^3}{\widehat\zeta_r(z)^2}
        \right)\sigma_3
    \right]
    \bigl[
        \widehat G_{r,n}(z)\mathcal E_{r,+}(z)
    \bigr]^{-1}
    \\
    &\quad=
    I+\widehat G_{r,n}(z)\mathcal E_{r,+}(z)
    \\
    &\qquad{}\times
    \begin{pmatrix}
        O(n/t+n^4/t^3)
        &
        O\bigl((\tau_n+n/t)/S_n\bigr)
        \\[4pt]
        O\bigl(S_n[(1-\tau_n)n^2/t^2+n^3/t^3]\bigr)
        &
        O(n/t+n^4/t^3)
    \end{pmatrix}
    \bigl[
        \widehat G_{r,n}(z)\mathcal E_{r,+}(z)
    \bigr]^{-1}
    \\
    &\quad=
    I+O\!\left(\frac nt+\frac{n^4}{t^3}\right).
\end{aligned}
\end{equation}
By symmetry, the same matching estimate holds
on the lower semicircle and on the left circle.
Since inversion preserves the order of the
matching error, combining these estimates with
the exponentially small jumps on the remaining
contours yields
\begin{equation}
\label{eq:mesoscopic-error-jump-lp}
    \bigl\|\mathcal J_{r_3}^{\mathrm{err}}-I\bigr\|_{
        L^p(\Gamma_{r_3}^{\mathrm{err}})}
    \leq C\left(\frac nt+\frac{n^4}{t^3}\right),
    \qquad p=1,2,\infty,
\end{equation}
Finally, we obtain from \eqref{eq:mesoscopic-error-jump-lp} that
\begin{equation}
\label{eq:mesoscopic-error-coefficient}
    \mathcal M_{r_3,1}^{\mathrm{err}}(x,t)
    =
    O\!\left(\frac nt+\frac{n^4}{t^3}\right)
    =
    O\bigl(t^{4\sigma_0-3}\bigr)
    =o(1),
    \qquad t\to\infty.
\end{equation}

\subsubsection{Reconstruction of the solution}
\label{subsubsec:mesoscopic-reconstruction}\

Let \(n\) be determined by \eqref{eq:mesoscopic-degree}.
 The reconstruction
formula gives
\begin{equation}
\label{eq:mesoscopic-reconstruction-residue}
\begin{aligned}
    q(x,t)
    &=
    q_r+2i\left[
        \bigl(\widehat A_{r,n}\bigr)_{12}
        -\bigl(\widehat A_{r,n}\bigr)_{21}
    \right]
    +2i\bigl(\mathcal M_{r_3,1}^{\mathrm{err}}\bigr)_{12}
    \\
    &=
    q_r+2i\left[
        \bigl(\widehat A_{r,n}\bigr)_{12}
        -\bigl(\widehat A_{r,n}\bigr)_{21}
    \right]
    +O\!\left(\frac nt+\frac{n^4}{t^3}\right).
\end{aligned}
\end{equation}
 Proceeding as in
Subsection~\ref{subsubsec:r2-reconstruction}, we obtain
\[
    2i\left[
        \bigl(\widehat A_{r,n}\bigr)_{12}
        -\bigl(\widehat A_{r,n}\bigr)_{21}
    \right]
    =
    -\frac{4(q_r^2-q_l^2)\widehat u_n}
    {1+2q_r\widehat u_n+q_l^2\widehat u_n^2},
\]
where
\[
    \widehat u_n
    :=
    \frac{ic_nH_r(q_l)}
    {2(q_r^2-q_l^2)\widehat\zeta_r'(q_l)
    t^{2n}e^{2nQ_r}}.
\]
Since \(\widehat u_n>0\) and
\[
    \widehat u_n^{-1}+q_l^2\widehat u_n
    =2q_l\cosh\bigl(\log(q_l\widehat u_n)\bigr),
\]
it follows that
\begin{equation}
\label{eq:mesoscopic-reconstruction}
    q(x,t)
    =
    q_r-
    \frac{2(q_r^2-q_l^2)}
    {q_r+q_l\cosh\bigl(\log(q_l\widehat u_n)\bigr)}
    +O\!\left(\frac nt+\frac{n^4}{t^3}\right),
    \qquad t\to\infty,
\end{equation}
uniformly for
\[
    B_1\log t
    <-x-(4q_l^2+2q_r^2)t
    \leq12\beta_+t^{\sigma_0}\log t.
\]

\subsection{Elliptic wave transition subregion}
\label{subsec:transition-ii-airy}\

Finally, we consider the subregion of
$\mathcal{T}_{\mathrm{II}}$ defined by
\[
    12\beta_-t^{\sigma_0}
    \leq -x-(4q_l^2+2q_r^2)t
    <4\varepsilon_0(2q_l+\varepsilon_0)t,
\]
where $0<\beta_-<\beta_+$ is fixed and
$\beta_+$ and $\sigma_0$ are as in
Subsection~\ref{subsec:transition-ii-mesoscopic-laguerre}.

Following Wang and Wen~\citep[Section~5]{Wen2026},
we determine the moving branch point $z_d$
from the Whitham equation and use their Airy
parametrices near $\pm z_d$.
Set $s_d:=z_d^2-q_l^2$.
By \eqref{eq:dsw-parameters}, we have
\[
    1-m^2=\frac{s_d}{q_r^2-q_l^2}.
\]
Substituting the standard asymptotic expansions
of the complete elliptic integrals as $m\to1$
into the Whitham equation
\citep[eqs.~(3.22) and~(5.3)]{Wen2026} yields
\[
    \frac{-x-(4q_l^2+2q_r^2)t}{t}
    =2s_d\log\frac{1}{s_d}+O(s_d),
    \qquad s_d\to0^+.
\]
Since $s_d\log(1/s_d)$ is increasing for sufficiently
small $s_d>0$, the lower bound on
$-x-(4q_l^2+2q_r^2)t$ implies that
$    s_d^{-1}=O\!\left(t^{1-\sigma_0}\log t\right)$
uniformly in this subregion.

We choose the Airy disks
\[
    \mathcal U_d^\pm
    =\{z\in\mathbb C:|z\mp z_d|<\rho s_d\},
\]
where $\rho>0$ is fixed and sufficiently small
so that the disks exclude the endpoints $\pm q_l$.

Using the Airy expansion
and the local parametrices constructed in
\citep[Section~5.3]{Wen2026},
a direct calculation gives the following
matching estimate on both circles:
\[
    O\!\left(\frac{1}{ts_d^2}\right)
    =O\!\left(t^{1-2\sigma_0}(\log t)^2\right)
    =o(1).
\]
\[
    O\!\left(\frac{1}{t s_d^2}\right)
    =O\!\left(t^{1-2\sigma_0}(\log t)^2\right)
    =o(1).
\]
Each circle has length $2\pi\rho s_d$, so the
corresponding $L^1$ error is $O(1/(t s_d))$.
Using this bound and the estimates for the remaining
jumps, we apply the small-norm argument to obtain, uniformly in this subregion,
\begin{equation}\label{eq:front-airy-result}
    q(x,t)=q_{\mathrm{dsw}}(x,t)
       +O\!\left(\frac{1}{t s_d}\right)
       =q_{\mathrm{dsw}}(x,t)
       +O\!\left(t^{-\sigma_0}\log t\right),
    \qquad t\to\infty,
\end{equation}
where $q_{\mathrm{dsw}}$ is given by
\eqref{eq:dsw-profile}.

\appendix
\section{The Airy and Laguerre model RH problems}
\label{sec:appendix}

\begin{rhp}
\label{rhp:airy-model}
The \(2\times2\) matrix-valued function \(\mathcal M^{(\mathrm{Ai})}(\zeta)\)
satisfies the following conditions.
\begin{enumerate}[label=\textup{(\arabic*)},leftmargin=*]
    \item
    \(\mathcal M^{(\mathrm{Ai})}\) is holomorphic in
    \(\mathbb C\setminus\Gamma^{(\mathrm{Ai})}\), where
    \begin{equation}
\label{eq:phi3-airy-contour}
    \Gamma^{(\mathrm{Ai})}
    = e^{7\pi i/12}\mathbb R
      \cup e^{\pi i/12}\mathbb R_+
      \cup e^{4\pi i/3}\mathbb R_+.
\end{equation}

    \item
    For \(\zeta\in\Gamma^{(\mathrm{Ai})}\setminus\{0\}\), the boundary
    values satisfy
    \[
        \mathcal M^{(\mathrm{Ai})}_+(\zeta)
        = \mathcal M^{(\mathrm{Ai})}_-(\zeta)\,
          \mathcal J^{(\mathrm{Ai})}(\zeta),
    \]
    where
    \begin{equation}
    \label{eq:airy-jumps}
    \mathcal J^{(\mathrm{Ai})}(\zeta)
    =
    \begin{cases}
        \begin{pmatrix}
            1 & e^{-\frac{4}{3}\zeta^{3/2}} \\
            0 & 1
        \end{pmatrix},
        & \zeta\in(0,e^{\pi i/12}\infty), \\[8pt]
        \begin{pmatrix}
            1 & 0 \\
            e^{\frac{4}{3}\zeta^{3/2}} & 1
        \end{pmatrix},
        & \zeta\in(0,e^{7\pi i/12}\infty)
             \cup(0,e^{-5\pi i/12}\infty), \\[8pt]
        \begin{pmatrix}
             0 & 1 \\
            -1 & 0
        \end{pmatrix},
        & \zeta\in(0,e^{4\pi i/3}\infty).
    \end{cases}
    \end{equation}
    Here all fractional powers of $\zeta$ are taken
with $-2\pi/3<\arg\zeta<4\pi/3$.
    \item
    As \(\zeta\to\infty\) ,
    \[
        \mathcal M^{(\mathrm{Ai})}(\zeta)
        = \zeta^{-\sigma_3/4}C_A
          \bigl(I+O(\zeta^{-3/2})\bigr),
        \qquad
        C_A=\frac{e^{-i\pi/6}}{2\sqrt{\pi}}
        \begin{pmatrix}
             1 & i \\
            -1 & i
        \end{pmatrix}.
    \]

\end{enumerate}
\end{rhp}

The solution of RHP~\ref{rhp:airy-model} is expressed in terms
of the Airy function and its derivative as follows:
\begin{equation}
\label{eq:airy-sector-solution}
\mathcal M^{(\mathrm{Ai})}(\zeta)
=
\begin{cases}
  \begin{pmatrix}
    \operatorname{Ai}(\zeta)
      & \operatorname{Ai}(\omega^2\zeta)\\
    \operatorname{Ai}'(\zeta)
      & \omega^2\operatorname{Ai}'(\omega^2\zeta)
  \end{pmatrix}
  e^{-\pi i\sigma_3/6}
  e^{\frac23\zeta^{3/2}\sigma_3},
  & \zeta\in D_1,\\[9pt]
  \begin{pmatrix}
    \operatorname{Ai}(\zeta)
      & \operatorname{Ai}(\omega^2\zeta)\\
    \operatorname{Ai}'(\zeta)
      & \omega^2\operatorname{Ai}'(\omega^2\zeta)
  \end{pmatrix}
  e^{-\pi i\sigma_3/6}
  \begin{pmatrix}1&0\\-1&1\end{pmatrix}
  e^{\frac23\zeta^{3/2}\sigma_3},
  & \zeta\in D_2,\\[9pt]
  \begin{pmatrix}
    \operatorname{Ai}(\zeta)
      & -\omega^2\operatorname{Ai}(\omega\zeta)\\
    \operatorname{Ai}'(\zeta)
      & -\operatorname{Ai}'(\omega\zeta)
  \end{pmatrix}
  e^{-\pi i\sigma_3/6}
  \begin{pmatrix}1&0\\1&1\end{pmatrix}
  e^{\frac23\zeta^{3/2}\sigma_3},
  & \zeta\in D_3,\\[9pt]
  \begin{pmatrix}
    \operatorname{Ai}(\zeta)
      & -\omega^2\operatorname{Ai}(\omega\zeta)\\
    \operatorname{Ai}'(\zeta)
      & -\operatorname{Ai}'(\omega\zeta)
  \end{pmatrix}
  e^{-\pi i\sigma_3/6}
  e^{\frac23\zeta^{3/2}\sigma_3},
  & \zeta\in D_4.
\end{cases}
\end{equation}
where
\[
\begin{aligned}
 D_1&=\{\zeta:\ \pi/12<\arg\zeta<7\pi/12\},&
 D_2&=\{\zeta:\ 7\pi/12<\arg\zeta<4\pi/3\},\\
 D_3&=\{\zeta:\ -2\pi/3<\arg\zeta<-5\pi/12\},&
 D_4&=\{\zeta:\ -5\pi/12<\arg\zeta<\pi/12\}.
\end{aligned}
\]

As \(\zeta\to\infty\), the full asymptotic expansion is
\begin{equation}
\label{eq:airy-full-expansion}
\mathcal M^{(\mathrm{Ai})}(\zeta)
\sim
\frac{e^{i\pi/12}}{2\sqrt{\pi}}\,
\zeta^{-\sigma_3/4}
\left[
  \begin{pmatrix}
     1 & 1\\
    -1 & 1
  \end{pmatrix}
  +\sum_{n=1}^{\infty}
   \begin{pmatrix}
     (-1)^n s_n     & s_n\\
     (-1)^{n+1}t_n  & t_n
   \end{pmatrix}
   \left(\frac{2}{3}\zeta^{3/2}\right)^{-n}
\right]
e^{-\pi i\sigma_3/4},
\end{equation}
where the Airy coefficients \(s_n\) and \(t_n\) are given by
\begin{equation}
\label{eq:airy-coefficients}
  s_n=
  \frac{\Gamma(3n+\tfrac12)}
       {54^n n!\,\Gamma(n+\tfrac12)},
  \qquad
  t_n=-\frac{6n+1}{6n-1}\,s_n,
  \qquad n\ge0.
\end{equation}

\begin{rhp}
\label{rhp:laguerre-model}
For each \(n\in\mathbb N_0\), the \(2\times2\) matrix-valued function
\(\mathcal M^{(\mathrm{Lag},n)}(\zeta)\) satisfies the following conditions.
\begin{enumerate}[label=\textup{(\arabic*)},leftmargin=*]

    \item
    \(\mathcal M^{(\mathrm{Lag},n)}\) is holomorphic in
    \(\mathbb C\setminus\Gamma^{(\mathrm{Lag})}\), where
    \begin{equation}
    \label{eq:laguerre-model-contour}
        \Gamma^{(\mathrm{Lag})}=[0,\infty).
    \end{equation}
    The ray is oriented from \(0\) to \(+\infty\), with the
    \(+\) side in the upper half-plane.

    \item
    For \(\zeta\in(0,\infty)\), the boundary values satisfy
    \[
        \mathcal M^{(\mathrm{Lag},n)}_+(\zeta)
        =
        \mathcal M^{(\mathrm{Lag},n)}_-(\zeta)\,
        \mathcal J^{(\mathrm{Lag})}(\zeta),
    \]
    where
    \begin{equation}
    \label{eq:laguerre-model-jump}
        \mathcal J^{(\mathrm{Lag})}(\zeta)
        =
        \begin{pmatrix}
            1 & 0 \\
            -\sqrt{\zeta}\,e^{-\zeta} & 1
        \end{pmatrix},
        \qquad \sqrt{\zeta}>0.
    \end{equation}

    \item
    As \(\zeta\to\infty\) away from the jump ray,
    \begin{equation}
    \label{eq:laguerre-model-normalization}
        \mathcal M^{(\mathrm{Lag},n)}(\zeta)
        =
        \left(
            I+\frac{\mathcal M_1^{(\mathrm{Lag},n)}}{\zeta}
             +O(\zeta^{-2})
        \right)\zeta^{-n\sigma_3}.
    \end{equation}

    \item
    \(\mathcal M^{(\mathrm{Lag},n)}(\zeta)\) remains bounded as
    \(\zeta\to0\) off the jump ray.

\end{enumerate}
\end{rhp}

Let \(\pi_k(\zeta)=(-1)^k k!\,L_k^{(1/2)}(\zeta)\) denote the monic
Laguerre polynomial of degree \(k\). For \(n\geq1\), the solution of
RH Problem~\ref{rhp:laguerre-model} is given by
\begin{equation}
\label{eq:laguerre-model-solution}
    \mathcal M^{(\mathrm{Lag},n)}(\zeta)
    =
    \begin{pmatrix}
        -\dfrac{1}{(n-1)!\,\Gamma(n+\tfrac12)}
         \displaystyle\int_0^\infty
         \frac{\pi_{n-1}(u)\sqrt{u}\,e^{-u}}{u-\zeta}\,du
        &
        \dfrac{2\pi i\,\pi_{n-1}(\zeta)}
              {(n-1)!\,\Gamma(n+\tfrac12)}
        \\[10pt]
        -\dfrac{1}{2\pi i}
         \displaystyle\int_0^\infty
         \frac{\pi_n(u)\sqrt{u}\,e^{-u}}{u-\zeta}\,du
        &
        \pi_n(\zeta)
    \end{pmatrix}.
\end{equation}
For \(n=0\), the solution is
\begin{equation}
\label{eq:laguerre-model-solution-zero}
    \mathcal M^{(\mathrm{Lag},0)}(\zeta)
    =
    \begin{pmatrix}
        1 & 0 \\[4pt]
        -\dfrac{1}{2\pi i}
         \displaystyle\int_0^\infty
         \frac{\sqrt{u}\,e^{-u}}{u-\zeta}\,du
        & 1
    \end{pmatrix}.
\end{equation}

The jump relation follows from the Plemelj formula. Expanding at
infinity and using Laguerre orthogonality, we obtain
\begin{equation}
\label{eq:laguerre-model-first-coefficients}
    \bigl(\mathcal M_1^{(\mathrm{Lag},n)}\bigr)_{21}
    =
    \frac{n!\,\Gamma(n+\tfrac32)}{2\pi i},
    \qquad
    \bigl(\mathcal M_1^{(\mathrm{Lag},n+1)}\bigr)_{12}
    =
    \frac{2\pi i}{n!\,\Gamma(n+\tfrac32)},
    \qquad n\geq0.
\end{equation}

\section*{Acknowledgements}

The authors acknowledge financial support from the National Natural Science Foundation of China,
Grant Nos. 12431008, 12371247, 12371257 and 11971492, the Beijing Natural Science Foundation, Grant No. 1262012, and the Key Project of the Natural Science Foundation of Inner Mongolia Autonomous Region, Grant No. 2026ZD036. 
\par

The authors acknowledge the use of generative artificial intelligence (AI) tools for manuscript auditing,
language refinement, and assisting with intermediate calculations. All mathematical statements, proofs,
and bibliographic references were independently scrutinized and verified by the authors, who assume full
responsibility for the entirety of this work.

\section*{Data Availability Statement}

 Data sharing is not applicable to this paper as no new data were created or analyzed in this study.

\section*{Conflict of interest}

The authors declare that they have no conflict of interest.

\par

\bibliographystyle{plain}

\end{document}